\pdfoutput=1
\documentclass{amsart}

\usepackage{amscd}
\usepackage{bbm}
\usepackage{mathrsfs}
\usepackage{eucal}
\usepackage{faktor}
\usepackage{xfrac}
\usepackage{braket}
\usepackage{relsize} 
\usepackage{nccmath}
\usepackage{mathtools}
\usepackage{comment}
\usepackage{verbatim}
\usepackage{wasysym}
\usepackage{graphicx}
\usepackage{caption}
\usepackage{import}
\usepackage{latexsym}
\usepackage{amsfonts}
\usepackage{amssymb}
\usepackage{amsmath}
\usepackage{mathtext}
\usepackage{cite}
\usepackage{enumerate}
\usepackage{float}
\usepackage{amsthm}
\usepackage{upgreek}
\usepackage{nicefrac}
\usepackage{multicol}
\usepackage{rotating}
\usepackage{array}
\usepackage{microtype}
\usepackage{vwcol} 

\usepackage{etoolbox}
\makeatletter
\pretocmd{\chapter}{\addtocontents{toc}{\protect\addvspace{15\p@}}}{}{}
\pretocmd{\section}{\addtocontents{toc}{\protect\addvspace{5\p@}}}{}{}
\makeatother
\let\oldtocsection=\tocsection
\let\oldtocsubsection=\tocsubsection
\let\oldtocsubsubsection=\tocsubsubsection
\renewcommand{\tocsection}[2]{\hspace{0em}\oldtocsection{#1}{#2}}
\renewcommand{\tocsubsection}[2]{\hspace{1.8em}\oldtocsubsection{#1}{#2}}
\renewcommand{\tocsubsubsection}[2]{\hspace{4.4em}\oldtocsubsubsection{#1}{#2}}

\usepackage[svgnames]{xcolor}
\definecolor{linkcolor}{HTML}{e88d67} 
\definecolor{citecolor}{HTML}{e88d67} 
\definecolor{urlcolor}{HTML}{e88d67} 
\definecolor{myNewColorA}{HTML}{fec3a6}
\definecolor{myNewColorB}{HTML}{ffaf80}
\definecolor{myNewColorC}{HTML}{fb8f67}
\definecolor{seagreen}{HTML}{337180}
\definecolor{mseagreen}{HTML}{369673}
\definecolor{darksalmon}{HTML}{e88d67}
\definecolor{silver}{HTML}{bbbbbb}
\definecolor{flowerblue}{HTML}{4e77fc}
\definecolor{tomato}{HTML}{ff6347}
\definecolor{orange}{HTML}{f2b13d}
\definecolor{darkgray}{HTML}{939393}

\usepackage[
  bookmarks = true,
  bookmarksopen = true,
  colorlinks = , 
  urlcolor = urlcolor, 
  linkcolor = linkcolor, 
  citecolor = citecolor, 
  linktoc = all,
  pagebackref = true
]{hyperref} 
\mathtoolsset{showonlyrefs,showmanualtags}

\DeclareMathOperator{\GL}{GL}
\DeclareMathOperator{\SL}{SL}
\DeclareMathOperator{\CC}{\mathbb{C}}

\DeclareMathOperator{\Mat}{Mat}

\DeclareMathOperator{\tr}{tr}

\newcommand{\br}[1]{\left( #1 \right)}
\newcommand{\pbr}[1]{\left\{ #1 \right\}}
\newcommand{\dpbr}[1]{\left\{\!\left\{ #1 \right\}\!\right\}}
\newcommand{\lbr}[1]{\left[ #1 \right]}
\newcommand{\abr}[1]{\langle #1 \rangle}

\theoremstyle{plain}
\newtheorem{thm}{Theorem}[]

\newtheorem{lem}{Lemma}[]

\newtheorem{prop}{Proposition}[]

\newtheorem{corl}{Corollary}[]

\theoremstyle{definition}

\theoremstyle{remark}
\newtheorem{rem}{Remark}

\usepackage{chngcntr}
\counterwithin*{thm}{section} 
\counterwithin*{lem}{section} 
\counterwithin*{claim}{section} 
\counterwithin*{prop}{section} 
\counterwithin*{corl}{section} 
\counterwithin*{defn}{section} 
\counterwithin*{exmp}{section} 
\counterwithin*{ex}{section} 
\counterwithin*{rem}{section} 

\usepackage{apptools}
\AtAppendix{\counterwithin{thm}{section}}
\AtAppendix{\counterwithin{lem}{section}}
\AtAppendix{\counterwithin{claim}{section}}
\AtAppendix{\counterwithin{prop}{section}}
\AtAppendix{\counterwithin{corl}{section}}
\AtAppendix{\counterwithin{defn}{section}}
\AtAppendix{\counterwithin{exmp}{section}}
\AtAppendix{\counterwithin{ex}{section}}
\AtAppendix{\counterwithin{rem}{section}}

\allowdisplaybreaks

\usepackage{tikz}

\begin{document}

    \title[Goldman brackets revisited: a local-to-global construction via double brackets]{Goldman brackets revisited: \\
    a local-to-global construction via double brackets}

    \author{Irina Bobrova}
    \noindent\address{\noindent 
    Technische Universität Berlin, Institut für Mathematik, MA 7-1, Str. des 17. Juni 136, 10623 Berlin, Germany
    }
    \email{irrrina.bobrova@gmail.com}

    \author{Eugen Rogozinnikov}
    \noindent\address{\noindent 
    School of Mathematics, Korea Institute for Advanced Study, 85 Hoegi-ro, Dongdaemun-gu, Seoul 02455
    \\
    \newline
    \phantom{re}
    Republic of Korea
    }
    \email{erogozinnikov@gmail.com}

    
    \begin{abstract}
    We study the Poisson geometry of character varieties of compact oriented surfaces $S$ with non-empty boundary using double brackets on non-commutative surface algebras. Our main result establishes a local-to-global reduction procedure for computing the induced Goldman brackets associated with arbitrary closed curves. We show that these brackets are determined by the double-bracket computations in two complexity-one cases: the one-holed torus $\Sigma_{1,1}$ and the four-holed sphere $\Sigma_{0,4}$, which provide the elementary building blocks for computing Goldman brackets on $S$. Starting from an ideal triangulation of $S$ and the associated spectral network, we express the holonomies of closed curves in terms of rank-one holonomies on a ramified double covering $\widehat S$ and compute the induced Poisson brackets between trace and determinant functions. We make this construction explicit for $\GL_2(\mathbb C)$-character varieties of the one-holed torus and the four-holed sphere and derive the corresponding $\GL_2$ analogues of the Markov and Fricke cubic relations.
    \end{abstract}
    
    \maketitle
    
    \tableofcontents
    
    \section{Introduction}

Character varieties of surfaces provide a natural setting for the study of Poisson geometry, integrable systems, and mapping class group actions. Their algebraic structure is closely related to matrix identities, trace algebras, and skein relations. For $\mathrm{SL}_2(\mathbb C)$, the Cayley--Hamilton identity gives rise to the classical trace identities underlying the Markov \cite{Markov1879} and Fricke cubic surfaces \cite{Fricke1896}.  {Their level sets describe the relative $\mathrm{SL}_2(\mathbb C)$-character varieties of the one-holed torus and the four-holed sphere, respectively (see, e.g. \cite{GoldmanToledo2011}).} More generally, character varieties of surfaces with boundary admit algebraic descriptions in terms of invariant functions and trace coordinates; see, for example, \cite{LubotzkyMagid85}, \cite{Sikora12}.

The Poisson geometry of character varieties is governed by the Goldman bracket \cite{Goldman86}, which is defined by summing local contributions at intersection points of curves. Its relation to the algebra of curves is reflected in the theory of skein algebras, where matrix trace identities are encoded by local relations between curves \cite{Bullock97}, \cite{PrzytyckiSikora00}. The resulting structures have also been studied from the perspectives of cluster algebras and higher Teichmüller theory 
{Related developments include Poisson structures on bordered cusped Teichmüller spaces and the associated decorated character varieties~\cite{chekhov2018colliding}, \cite{chekhov2017painleve}, as well as the quasi-Hamiltonian construction of wild character varieties~\cite{boalch2014geometry}.}
{The passage from the classical Poisson structure to its quantum counterpart has led to the development of quantum skein algebras and quantum Teichmüller theory, in which the commutative algebra of trace functions is replaced by a non-commutative deformation whose semiclassical limit recovers the Goldman bracket \cite{Turaev91}, \cite{ChekhovFock99}.
{A related question is how to recover the Goldman bracket from algebraic operations on paths that retain the local intersection data and respect the order of path multiplication.}}

\medskip
{Double brackets provide such a framework, allowing one to work with associative algebras of paths before passing to cyclic classes and trace functions.} Introduced by M. Van den Bergh \cite{van2008double}, double Poisson brackets are operations on associative algebras that induce Poisson brackets on their representation spaces. Their quasi-Poisson analogues are particularly useful in the study of moduli spaces of flat connections and their reductions. G. Massuyeau and V. Turaev developed a related approach to representation spaces of surfaces using Fox pairings and quasi-Poisson structures \cite{massuyeau2014quasi}. In their construction, it is essential that a boundary of a surface has a marked point. Later, S. Arthamonov generalized this idea to the case of multiple marked points on the boundary and developed a categorical approach to double brackets \cite{artamonov2018generalized}. More recently, M. Gekhtman and E. Rogozinnikov constructed double quasi-Poisson brackets on {surface} algebras associated with twisted fundamental groups of marked surfaces, established their relation to the Goldman bracket {and studied their compatibility with partial non-abelianization} \cite{gekhtman2026double}. 
{{Spectral-network descriptions of the one-punctured torus and the four-punctured sphere in the commutative $\mathrm{SL}_2(\mathbb C)$ setting were obtained by L.~Hollands and A.~Neitzke~\cite[Sections~9.2.1--9.2.2]{HollandsNeitzke2016}.}}

\medskip
Our use of the ramified double cover is motivated by the coordinate description of parallel transport. For a fixed ideal triangulation, the partial abelianization of~\cite{kineider2025partial} describes transverse decorated rank-two twisted local systems in terms of rank-one holonomies on the cover. The spectral-network lift expresses the entries of the parallel-transport matrices as finite sums of ordered products of lifted arc holonomies and their inverses. These holonomies provide a common set of variables for the matrices associated with different curves. Once their local double brackets have been computed, the double Leibniz rules can be applied to the corresponding matrix expressions. This makes it possible to retain the order of multiplication throughout the calculation and then compare the result with the Goldman bracket after specializing to commuting scalar variables and taking traces and determinants.

In this paper, we carry out these computations for the $\mathrm{GL}_2(\mathbb C)$-character varieties of the one-holed torus and the four-holed sphere. For each surface, we give the lifted arc variables, their relations and double brackets, and the parallel-transport matrices used in the calculation. We express the resulting Poisson brackets in trace and determinant coordinates and derive the corresponding $\mathrm{GL}_2$ analogues of the Markov and Fricke cubic relations. In the torus case, we also show that adjoining square roots of the determinants separates the Poisson structure into the normalized $\mathrm{SL}_2$ part and a two-dimensional symplectic torus.

The significance of these two examples extends beyond the individual calculations: they provide the elementary building blocks for determining the induced Goldman brackets associated with arbitrary closed curves. {Our second main result, Theorem~\ref{thm:reduction-complexity-one}, establishes a local-to-global reduction procedure showing that the brackets between trace and determinant functions associated with arbitrary closed curves are completely determined by the double-bracket computations in these two complexity-one cases.}

{More precisely, the reduction procedure can be formulated
as follows.} Let $S$ be a connected, oriented, compact surface with non-empty boundary, and let $(\alpha,\beta)$ be closed curves on $S$. We show that the brackets between the trace $T_\alpha$, $T_\beta$ and determinant $D_\alpha$, $D_\beta$ functions associated with the holonomy matrices $\mathcal P_\alpha$, $\mathcal P_\beta$,
\begin{align}
    &&
    \pbr{T_\alpha,T_\beta},&&
    \pbr{T_\alpha,D_\beta},&&
    \pbr{D_\alpha,D_\beta}
    ,
    &&
\end{align}
can be computed from the double-bracket rules on the surface algebra by factoring the curves into simple closed curves and applying the double Leibniz rule together with the trace identities. The resulting elementary contributions reduce to two configurations: pairs of simple closed curves intersecting once in a one-holed torus, and pairs intersecting twice in a four-holed sphere. Consequently, the double-bracket computations in these two complexity-one cases, together with the general Leibniz and trace identities, {provide a local-to-global procedure for computing the induced Goldman brackets on arbitrary compact oriented surfaces with boundary and} suffice to determine the induced brackets for arbitrary closed curves on $S$.

\medskip
The paper is organized as follows. In Section~\ref{sec:character-varieties}, we recall the algebraic description of character varieties, trace algebras, and the Markov--Fricke cubics, together with their relation to the Goldman bracket. Section~\ref{sec:algebraic-framework} introduces the surface algebra, the double-bracket conventions, and the passage to representations and trace functions. In Section~\ref{sec:non-commutative-A-coordinates}, {we use spectral-network lifts and double brackets on the covering surfaces to compute the induced Poisson brackets for the one-holed torus and the four-holed sphere.} Section~\ref{sec:cubics} derives the corresponding {$\mathrm{GL_2}$-}cubic relations and {discusses their compatibility with the computed Poisson structures}. Finally, Section~\ref{sec:reduction-complexity-one} proves the reduction theorem, showing that the brackets between trace and determinant functions for arbitrary closed curves are determined by the double brackets in the two complexity-one cases. In the appendices, we list the double brackets on the double covers of $\Sigma_{1,1}$ and $\Sigma_{0,4}$, together with some well-known matrix trace identities related to the $\SL_2(\mathbb{C})$ Markov and Fricke cubics.

\subsection*{Acknowledgements}
The authors are deeply grateful to the Max Planck Institute for Mathematics in the Sciences, where this project was initiated, and, in particular, to Anna Wienhard for bringing the authors together. E.R. gratefully acknowledges the warm hospitality of the Institute. The authors would also like to thank Leonid Chekhov, Michael Gekhtman, Clarence Kineider, Vladimir Rubtsov, Michael Shapiro, and Anna Wienhard for fruitful discussions and valuable remarks. E.R was supported by the KIAS Individual Grant (MG100901) at Korea Institute for Advanced Study.

\subsection*{Declaration of AI assistance}
During the preparation of this manuscript, the authors used \href{https://chatgpt.com}{ChatGPT} (OpenAI) to improve the language and readability of the text. All mathematical results were obtained by the authors, who take full responsibility for the content of the manuscript.

\section{Character varieties, trace algebras, and cubic presentations}
\label{sec:character-varieties}

We recall here the part of the algebraic theory of character varieties that is relevant for the constructions below. The main points are the following. For a surface $S$ with non-empty boundary, the representation variety into a reductive algebraic group is affine and its character variety is an affine geometric invariant theory (GIT) quotient. Regular invariant functions therefore give affine embeddings once a finite generating family has been chosen. In rank one, the Cayley--Hamilton identity turns trace functions into a skein algebra. For $\SL_2(\mathbb C)$, a pants decomposition associates Markov and Fricke cubic relations with subsurfaces of types $\Sigma_{1,1}$ and $\Sigma_{0,4}$. These give polynomial identities for trace functions on the character variety of $S$. The same two types of subsurfaces will appear below in the computation and reduction of the double bracket.

\subsection{Character varieties of surfaces with boundary}
\label{subsec:character-varieties-boundary}

We briefly recall the algebraic description of representation and character varieties that will be used below. For general background on representation varieties of finitely generated groups and affine character varieties, we refer to \cite{LubotzkyMagid85},\cite{Sikora12}.

Let $S=\Sigma_{g,n}$ be a connected oriented surface of genus $g$ with $n>0$ boundary components. Punctures may equivalently be replaced by small boundary circles for the purposes of the discussion below. We assume $2g-2+n>0$. Its fundamental group is free of rank
\[
r:=2g+n-1.
\]
After choosing a free basis of $\pi_1(S)$ one therefore obtains an algebraic identification
\[
\operatorname{Hom}(\pi_1(S),G)\cong G^r,
\]
where $G$ is a complex reductive affine algebraic group. This particular identification depends on the chosen basis, but the representation variety $\mathrm{Hom}(\pi_1(S),G)$ is intrinsic.

The group $G$ acts on $\mathrm{Hom}(\pi_1(S),G)$ by conjugation: for $\rho\in\mathrm{Hom}(\pi_1(S),G)$ and $g\in G$,
\[
(g\cdot\rho)(\gamma)=g\rho(\gamma)g^{-1}.
\]
The ordinary orbit space is in general not an algebraic variety. The appropriate algebraic quotient is the affine GIT quotient
\begin{equation}
\mathcal X_G(S):= \mathrm{Hom}(\pi_1(S),G)/\!\!/G=\mathrm{Spec}\left(\mathbb C[\mathrm{Hom}(\pi_1(S),G)]^G\right).
\label{eq:character-variety-GIT}
\end{equation}
This is the $G$-character variety of $S$ (cf.~\cite[Section~11]{Sikora12}). Since $G$ is reductive, the invariant algebra in \eqref{eq:character-variety-GIT} is finitely generated. Every point of $\mathcal X_G(S)$ is represented by a unique closed $G$-orbit. By \cite[Theorem~29]{Sikora12}, a representation has closed orbit if and only if it is completely reducible.

Finite generation has an important consequence for what follows. If
\[
f_1,\ldots,f_N\in \mathbb C[\mathcal X_G(S)]
\]
generate the coordinate algebra, then
\begin{equation}
\Phi_f:\mathcal X_G(S)\longrightarrow\mathbb A^N,
\qquad
[\rho]\longmapsto
\bigl(f_1([\rho]),\ldots,f_N([\rho])\bigr)
\label{eq:affine-embedding-character-variety}
\end{equation}
is a closed affine embedding. Indeed, the homomorphism
\[
\mathbb C[x_1,\ldots,x_N]
\longrightarrow
\mathbb C[\mathcal X_G(S)],
\qquad
x_i\longmapsto f_i,
\]
is surjective, and hence
\[
\mathbb C[\mathcal X_G(S)]
\cong
\mathbb C[x_1,\ldots,x_N]/I_f,
\]
where $I_f$ is the ideal of all polynomial relations among the chosen invariant functions.

Thus the affine algebraic structure of $\mathcal X_G(S)$ is canonical, whereas a particular embedding \eqref{eq:affine-embedding-character-variety} depends on the chosen generators. The trace-coordinate embeddings discussed below are examples of this general construction.

\subsection{Invariant functions and trace functions}
\label{subsec:invariant-trace-functions}

Let $F\in\mathbb C[G]^G$ be a regular conjugation-invariant function and let $\gamma\in\pi_1(S)$. Then
\begin{equation}
F_\gamma(\rho):=F\bigl(\rho(\gamma)\bigr)
\label{eq:loop-invariant-function}
\end{equation}
is $G$-invariant and therefore defines a regular function on $\mathcal X_G(S)$. Since conjugating $\gamma$ does not change~\eqref{eq:loop-invariant-function}, the function $F_\gamma$ only depends on the free homotopy class of the corresponding oriented closed curve. Consequently, in the general reductive setting the intrinsic object is always
\[
\mathbb C[\mathcal X_G(S)]
=
\mathbb C[\operatorname{Hom}(\pi_1(S),G)]^G.
\]
Explicit finite generating systems for character varieties of the classical groups are studied in \cite{Sikora13}.

For $\mathrm{GL}_N(\mathbb C)$ and $\mathrm{SL}_N(\mathbb C)$, matrix invariant theory gives a particularly simple description: the invariant algebra is generated by traces of words in the holonomy matrices (cf.~\cite{Procesi76}). Since $\pi_1(S)$ is free, these are precisely trace functions $T_\gamma$ associated with finitely many elements $\gamma\in\pi_1(S)$. In the $\mathrm{SL}_2(\mathbb C)$ case finite trace-generating systems go back to Fricke--Vogt and Horowitz (cf.~\cite{Horowitz72},\cite{Gol09}).

This is the situation most directly related to the present paper: the invariant functions obtained from the double bracket are trace functions of closed curves.

\subsection{Boundary invariants and relative character varieties}
\label{subsec:relative-character-varieties}

Let $\partial^1,\ldots,\partial^n\in\pi_1(S)$ denote the peripheral conjugacy classes determined by the boundary components. Evaluation on their conjugacy invariants defines a morphism
\begin{equation}
\boldsymbol{\partial}\colon\mathcal X_G(S)\to (G/\!\!/G)^n,
\qquad
[\rho]\mapsto\bigl([\rho(\partial^1)],\dots,[\rho(\partial^n)]\bigr),
\label{eq:boundary-character-map}
\end{equation}
where
\[G/\!\!/G= \mathrm{Spec}\left(\mathbb C[G]^G\right)
\]
is the adjoint quotient.

For $\mathbf c\in(G/\!\!/G)^n$ denote the corresponding relative character variety by
\begin{equation}
\mathcal X^{rel}_G(S;\mathbf c):=
\boldsymbol{\partial}^{-1}(\mathbf c).
\label{eq:relative-character-variety}
\end{equation}
Thus the absolute character variety may be regarded as an algebraic family of relative character varieties parametrized by the boundary invariants.

For $G=\mathrm{SL}_2(\mathbb C)$ one has $G/\!\!/G\cong\mathbb A^1$, with coordinate given by the trace. Hence a relative $\mathrm{SL}_2(\mathbb C)$-character variety is obtained by fixing
\[
T_{\partial^1},\ldots,T_{\partial^n}.
\]

For $G=\mathrm{GL}_2(\mathbb C)$ one has $G/\!\!/G\cong\mathbb A^1\times\mathbb C^\times$, with coordinates given by trace and determinant. Accordingly, the natural peripheral invariants in the $\mathrm{GL}_2(\mathbb C)$ case are
\[
T_{\partial^i}=\operatorname{tr}\rho(\partial^i),
\qquad
D_{\partial^i}=\det\rho(\partial^i).
\]

The boundary invariants are Casimir functions for the Goldman Poisson structure. On the appropriate smooth locus, fixing the boundary conjugacy data gives the symplectic leaves of the character variety (cf.~\cite{Goldman86}). This is the reason why boundary traces and determinants appear as parameters in the cubic equations considered below rather than as dynamical variables.

\subsection{The two complexity-one cubic surfaces}
\label{subsec:complexity-one-cubics}

The two basic relative $\mathrm{SL}_2(\mathbb C)$-character varieties are associated with the one-holed torus and the four-holed sphere. They are exactly the two complexity-one surfaces that occur in the reduction arguments later in the paper.

Fix $\rho \in \mathrm{Hom}(\pi_1(\Sigma_{1,1}),\mathrm{SL}_2(\mathbb C))$.
For $\Sigma_{1,1}$, we choose generators $\alpha$, $\beta$ of its fundamental group and set $\rho\br{\alpha} = A$, $\rho\br{\beta} = B$. 
A boundary element $\partial$ is given by the group commutator, and thus 
\[K := \rho\br{\partial} =[A,B].\]
We put
\[
x=T_\alpha,\qquad
y=T_\beta,\qquad
z=T_{\alpha \beta}=T_{(\alpha \beta)^{-1}}.
\]
Then
\begin{equation}
T_\partial=x^2+y^2+z^2-xyz-2.
\label{eq:SL2-markov-map}
\end{equation}
Thus the absolute character variety is
\[
\mathcal X_{\mathrm{SL}_2}(\Sigma_{1,1})\cong\mathbb A^3,
\]
whereas fixing the boundary trace $T_\partial=:k$ gives the Markov cubic (see Corollary \ref{thm:markov_sl2})
\begin{equation}
x^2+y^2+z^2-xyz=k+2.
\label{eq:relative-markov-cubic}
\end{equation}

For $\Sigma_{0,4}$, we fix again $\rho \in \mathrm{Hom}(\pi_1(\Sigma_{0,4}),\mathrm{SL}_2(\mathbb C))$ and choose peripheral elements $\partial^1$, $\partial^2$, $\partial^3$, $\partial^4$ such that
\[\partial^1\partial^2\partial^3\partial^4=1.\]
We set $K_i := \rho\br{\partial^i}$, $i = 1, 2, 3, 4$. Therefore, 
\[
K_1K_2K_3K_4=\mathbb{I}.
\]
Define $k_i := T_{\partial^i}$, $i = 1, 2, 3, 4$
together with
\[
x_1=T_{\partial^1 \partial^2},\qquad
x_2=T_{\partial^2 \partial^3},\qquad
x_3=T_{\partial^3 \partial^1}.
\]
These seven trace functions satisfy the Fricke relation
\begin{equation}
\begin{aligned}
0=
x_1^2&+\,x_2^2+x_3^2+x_1x_2x_3
-(k_1k_2+k_3k_4)x_1-(k_2k_3+k_1k_4)x_2-(k_3k_1+k_2k_4)x_3\\
&+\,k_1^2+k_2^2+k_3^2+k_4^2+k_1k_2k_3k_4-4.
\end{aligned}
\label{eq:SL2-Fricke-cubic}
\end{equation}
Consequently,
\[
\mathcal X_{\mathrm{SL}_2}(\Sigma_{0,4})
\hookrightarrow
\mathbb A^7
\]
is the hypersurface defined by \eqref{eq:SL2-Fricke-cubic}, while after fixing $k_i$, $i = 1, 2, 3, 4$ the relative character variety is a cubic surface in the affine space with coordinates $(x_1,x_2,x_3)$. We refer to \cite{Gol09} for a detailed derivation and discussion of these trace coordinates.

Equations \eqref{eq:relative-markov-cubic} and \eqref{eq:SL2-Fricke-cubic} should therefore be understood as defining equations of relative character varieties, rather than merely as identities satisfied by a special class of representations.

\subsection{Pants decompositions and a local system of cubics}\label{subsec:pants-cubic-presentation}

We now recall the construction that is especially relevant for the local-to-global viewpoint of this paper. We follow J. Teschner \cite[Section~2.3]{Teschner14}.

Let $m=3g-3+n$. Choose a pants decomposition
\[
\Delta=\{\delta_1,\ldots,\delta_m\}
\]
of $\Sigma_{g,n}$. J. Teschner supplements the system of cutting curves by a trivalent graph $\Gamma$ recording how the pairs of pants are glued, and denotes the resulting data by
\[\sigma=(\Delta,\Gamma).\]
The choice of $\sigma$ is auxiliary and, in particular, is not canonical.

Each internal edge $e$ of $\Gamma$ determines an embedded complexity-one subsurface
\[S_e\subset S.\]
It is obtained by looking at the pair or pairs of pants adjacent to the corresponding cutting curve. There are only two possibilities:
\begin{equation}
S_e\cong\Sigma_{0,4}
\qquad\text{or}\qquad
S_e\cong\Sigma_{1,1}.
\label{eq:complexity-one-subsurfaces}
\end{equation}
The first case occurs when two distinct pairs of pants meet along the cutting curve, while the second occurs when two boundary circles of one pair of pants are glued to form a handle.

We now associate three simple closed curves $\gamma_s^e,\;\gamma_t^e,\;\gamma_u^e$ with the subsurface $S_e$. The curve $\gamma_s^e$ is the cutting curve of the original pants decomposition corresponding to the edge $e$.

Suppose first that $S_e\cong\Sigma_{0,4}$. Label its four boundary components by $1,2,3,4$ so that $\gamma_s^e$ separates the first two from the last two. Up to the action of the pure mapping class group, there are three orbits of isotopy classes of essential simple closed curves, corresponding to the three partitions
\[
\{1,2\}\mid\{3,4\},\qquad
\{2,3\}\mid\{1,4\},\qquad
\{1,3\}\mid\{2,4\}.
\]
Keeping $\gamma_s^e$ fixed, we choose representatives $\gamma_t^e$ and $\gamma_u^e$ of the other two types such that the three curves have pairwise geometric intersection number two. Clearly, the resulting character variety and its Poisson structure are intrinsic, however, the trace coordinates depend on the chosen curves.
Replacing $\gamma_s^e$ by $\gamma_t^e$ is the elementary $F$-move (fusion move) on the pants decomposition. The terminology comes from the corresponding fusion
transformation between the $s$- and $t$-channels in conformal field
theory (cf.~\cite[Section~2.3.3, Figure~2]{Teschner14}).

Suppose now that $S_e\cong\Sigma_{1,1}$. Choose $\gamma_t^e$ to be a simple closed curve such that $\gamma_t^e$ and $\gamma_s^e$ have geometric intersection number one. Replacing $\gamma_s^e$ by $\gamma_t^e$ is the elementary {$S$-move}. Its name refers to the modular {$S$-transformation} of the one-holed torus (cf.~\cite[Section~2.3.3, Figure~3]{Teschner14}). After choosing orientations so that the algebraic intersection number is positive, define $\gamma_u^e$ to be the simple closed curve represented by the product of the corresponding generators of $\pi_1(S_e)$. Equivalently, $\gamma_u^e$ is obtained from $\gamma_t^e$ by one Dehn twist about $\gamma_s^e$, with the sign fixed by the chosen orientation. Thus the three curves $\gamma_s^e,\gamma_t^e,\gamma_u^e$ have pairwise geometric intersection number one.

We denote their trace functions by
\begin{equation}
L_s^e=T_{\gamma_s^e},
\qquad
L_t^e=T_{\gamma_t^e},
\qquad
L_u^e=T_{\gamma_u^e}.
\label{eq:Teschner-trace-functions}
\end{equation}
This is the topological content of the $s$-, $t$-, and $u$-channel notation used in \cite[Section~2.3.3]{Teschner14}.

For every internal edge $e$, the three functions in \eqref{eq:Teschner-trace-functions} satisfy one cubic relation
\begin{equation}
Q_e(L_s^e,L_t^e,L_u^e)=0.
\label{eq:local-Teschner-cubic}
\end{equation}
If $S_e\cong\Sigma_{1,1}$, this is the Markov relation \eqref{eq:relative-markov-cubic}. If $S_e\cong\Sigma_{0,4}$, it is the Fricke relation \eqref{eq:SL2-Fricke-cubic}. The coefficients of $Q_e$ are the trace functions associated with the boundary components of $S_e$. Some of these are actual boundary traces of $S$, while the others are traces of cutting curves and hence also occur among the global trace data.

Restriction of representations to each subsurface $S_e$ pulls the corresponding Markov or Fricke relation back to a relation among trace functions on the character variety of $S$. These identities remain valid after fixing the traces of the boundary components of $S$. They form a coupled system: a cutting-curve trace may occur as a coordinate for one subsurface and as a boundary parameter for another. The pants decomposition and the auxiliary curves determine the trace functions involved in this system.

For the purposes of this paper, we use these relations as local trace identities. They explain the role of $\Sigma_{1,1}$ and $\Sigma_{0,4}$ as elementary models for the calculations below. The double bracket is defined independently of a pants decomposition, and the reduction procedure in Section~\ref{sec:reduction-complexity-one} is formulated using factorizations of curves and the double Leibniz rule.

\subsection{The cubic equation and the Goldman bracket}
\label{subsec:cubic-Goldman-bracket}

For the one-holed torus and the four-holed sphere, the Goldman bracket on the relative $\mathrm{SL}_2(\mathbb{C})$-character variety has a Jacobian description in terms of its defining cubic polynomial.

Let $Q_e$ be the Markov or Fricke polynomial of Section~\ref{subsec:complexity-one-cubics}, normalized so that the coefficient of each squared coordinate is $1$. For the ordered triples fixed in Section~\ref{subsec:pants-cubic-presentation}, one has
\[
\{L_s^e,L_t^e\}=c_e\frac{\partial Q_e}{\partial L_u^e},\qquad
\{L_t^e,L_u^e\}=c_e\frac{\partial Q_e}{\partial L_s^e},\qquad
\{L_u^e,L_s^e\}=c_e\frac{\partial Q_e}{\partial L_t^e},
\]
where
\[
c_e=
\begin{cases}
\frac12,& S_e\cong\Sigma_{1,1},\\
-1,& S_e\cong\Sigma_{0,4}.
\end{cases}
\]
The signs refer to the ordered triples chosen above. These formulas give the Jacobian Poisson structure associated with the polynomial $c_eQ_e$. In particular, $Q_e$ is a Casimir for the corresponding ambient Poisson structure, with the boundary traces of $S_e$ treated as parameters. When these identities are viewed on the character variety of the full surface $S$, the trace of a boundary component of $S_e$ commutes with trace functions supported in $S_e$. If that boundary component is an internal cutting curve of $S$, its trace need not be a Casimir of the full Goldman bracket.

These formulas describe the Goldman bracket within each complexity-one subsurface. Brackets between trace functions associated with different subsurfaces also depend on their intersections in $S$. Our aim is to obtain the local cubic Poisson structures from the double-bracket construction on surface algebras and to compute the corresponding brackets of trace and determinant functions.

\section{Algebraic framework and conventions}
\label{sec:algebraic-framework}

In this section, we briefly recall the algebraic framework in which the double brackets used below are defined. We follow the conventions of \cite{gekhtman2026double}. The purpose of this section is to distinguish explicitly between elements of the surface algebra, their cyclic classes, and the corresponding trace functions on character varieties.

\subsection{The relative and twisted fundamental groups}

Let $S$ be a connected oriented compact surface with non-empty boundary, and let $P\subset\partial S$ be a finite set such that every boundary component contains at least one point of $P$. {For every $p\in P$, fix a peripheral decoration curve $\beta_p$ surrounding $p$, and choose a point $p'\in\beta_p$.} We denote the resulting set of points by $P'$.

Let $\Gamma(S,P')$ be the fundamental groupoid of $S$ with object set $P'$. Following \cite{gekhtman2026double}, we denote by $\pi_1(S,P')$ the group generated by all morphisms of $\Gamma(S,P')$, subject to the relations coming from composition in the groupoid and the relations $e_{p'}=1$ for all $p'\in P'$. Thus, when $|P'|>1$, the group $\pi_1(S,P')$ is not an ordinary fundamental group based at a single point. It contains, in particular, classes of paths joining different elements of $P'$.

Let $T'S$ be the unit tangent bundle of $S$. The twisted relative fundamental group $\pi_1^s(S,P')$ fits into {a central extension}
\begin{equation}\label{eq:twisted-relative-fundamental-group}
1\longrightarrow\langle\delta\rangle\cong\mathbb Z/2\mathbb Z\longrightarrow\pi_1^s(S,P')\longrightarrow\pi_1(S,P')\longrightarrow 1,
\end{equation}
where $\delta$ is represented by a positive turn around a fiber of $T'S\to S$. {Since $S$ has non-empty boundary, this extension admits a splitting. We fix one such splitting throughout the paper.} Accordingly, whenever ordinary holonomy matrices on $S$ are used below, they are understood with respect to this fixed identification, while a twisted representation satisfies $\rho(\delta)=-1$.

\subsection{The surface algebra and its double bracket}

The surface algebra associated with the decorated marked surface $(S,P)$ is
\begin{equation}
\mathcal A(S,P):=\mathbb Q[\pi_1^s(S,P')]/(\delta+1).
\label{eq:surface-algebra}
\end{equation}
The algebra $\mathcal A(S,P)$ is a quotient of the group algebra
$\mathbb Q[\pi_1^s(S,P')]$ by the central relation $\delta=-1$.
Its multiplication is {inherited from the ordered multiplication in
$\pi_1^s(S,P')$}. It should not be confused with an algebra freely generated by free homotopy classes of loops.

The algebra $\mathcal A(S,P)$ carries the double quasi-Poisson bracket constructed in \cite{gekhtman2026double},
$$
\dpbr{\cdot,\cdot}\colon\mathcal A(S,P)\times\mathcal A(S,P)\longrightarrow\mathcal A(S,P)\otimes\mathcal A(S,P).
$$
It satisfies the double Leibniz rules
\begin{equation}
\dpbr{\alpha,\beta \gamma}=(\beta\otimes 1)\dpbr{\alpha,\gamma}+\dpbr{\alpha,\beta}(1\otimes \gamma)
\label{eq:double-Leibniz-second}
\end{equation}
and
\begin{equation}
\dpbr{\alpha \beta,\gamma}=(1\otimes \alpha)\dpbr{\beta,\gamma}+\dpbr{\alpha,\gamma}(\beta\otimes 1).
\label{eq:double-Leibniz-first}
\end{equation}
Consequently, every factorization used together with these formulas is an ordered product of elements of $\pi_1^s(S,P')$, interpreted in $\mathcal A(S,P)$.

The algebra $\mathcal{A}(S, P)$ is a finitely generated algebra. Let $\alpha_1$, \dots, $\alpha_k$ be its generators. Then, according to \cite{gekhtman2026double}, the double bracket between two elements of the algebra $\mathcal{A}(S, P)$ is defined as follows
\begin{figure}[H]
    \centering
    \begin{minipage}{.45\textwidth}
    \centering
    \tikzset{every picture/.style={line width=0.75pt}} 

\begin{tikzpicture}[x=0.75pt,y=0.75pt,yscale=-1,xscale=1]

\draw    (90.65,49.52) -- (86.32,51) ;
\draw [shift={(83.48,51.98)}, rotate = 341.09] [fill={rgb, 255:red, 0; green, 0; blue, 0 }  ][line width=0.08]  [draw opacity=0] (8.93,-4.29) -- (0,0) -- (8.93,4.29) -- (5.93,0) -- cycle    ;
\draw  [draw opacity=0] (29.55,72.32) .. controls (37.02,61.13) and (55.91,53.14) .. (78.1,52.99) -- (78.74,82.98) -- cycle ; \draw    (29.55,72.32) .. controls (37.02,61.13) and (55.91,53.14) .. (78.1,52.99) ;  
\draw  [draw opacity=0] (78.86,52.98) .. controls (102.9,53.01) and (123.36,61.25) .. (131.1,72.77) -- (78.77,82.98) -- cycle ; \draw    (78.86,52.98) .. controls (102.9,53.01) and (123.36,61.25) .. (131.1,72.77) ;  
\draw  [fill={rgb, 255:red, 0; green, 0; blue, 0 }  ,fill opacity=1 ] (78.48,49.36) .. controls (80.46,49.35) and (82.07,50.95) .. (82.08,52.94) .. controls (82.09,54.92) and (80.48,56.53) .. (78.5,56.54) .. controls (76.52,56.55) and (74.91,54.94) .. (74.9,52.96) .. controls (74.89,50.98) and (76.49,49.37) .. (78.48,49.36) -- cycle ;
\draw    (34.46,32.2) .. controls (72.92,58.99) and (82.57,60.54) .. (121.78,29.46) ;
\draw [shift={(31.44,30.09)}, rotate = 35.08] [fill={rgb, 255:red, 0; green, 0; blue, 0 }  ][line width=0.08]  [draw opacity=0] (8.93,-4.29) -- (0,0) -- (8.93,4.29) -- (5.93,0) -- cycle    ;

\draw (13.01,14.61) node [anchor=north west][inner sep=0.75pt]  [font=\large,rotate=-359.81]  {$\alpha _{2}$};
\draw (121.34,14.61) node [anchor=north west][inner sep=0.75pt]  [font=\large,rotate=-359.81]  {$\alpha _{1}$};
\draw (72.53,61.42) node [anchor=north west][inner sep=0.75pt]  [font=\large,rotate=-359.81]  {$\beta _{p}$};

\end{tikzpicture}
    \begin{align}
    \label{eq:dpbr1}
    \dpbr{\alpha_1, \alpha_2}
    &= - \tfrac12 \br{\alpha_2 \alpha_1 \otimes 1},
    \end{align}
    \end{minipage}
    \begin{minipage}{.45\textwidth}
    \centering
    \tikzset{every picture/.style={line width=0.75pt}} 

\begin{tikzpicture}[x=0.75pt,y=0.75pt,yscale=-1,xscale=1]

\draw  [draw opacity=0] (186.95,69.12) .. controls (194.42,57.93) and (213.31,49.94) .. (235.5,49.79) -- (236.14,79.78) -- cycle ; \draw    (186.95,69.12) .. controls (194.42,57.93) and (213.31,49.94) .. (235.5,49.79) ;  
\draw  [draw opacity=0] (236.26,49.78) .. controls (260.3,49.81) and (280.76,58.05) .. (288.5,69.57) -- (236.17,79.78) -- cycle ; \draw    (236.26,49.78) .. controls (260.3,49.81) and (280.76,58.05) .. (288.5,69.57) ;  
\draw  [fill={rgb, 255:red, 0; green, 0; blue, 0 }  ,fill opacity=1 ] (235.88,46.16) .. controls (237.86,46.15) and (239.47,47.75) .. (239.48,49.74) .. controls (239.49,51.72) and (237.88,53.33) .. (235.9,53.34) .. controls (233.92,53.35) and (232.31,51.74) .. (232.3,49.76) .. controls (232.29,47.78) and (233.89,46.17) .. (235.88,46.16) -- cycle ;
\draw    (192.78,28.89) .. controls (230.48,55.14) and (240.5,57.15) .. (277.79,27.97) ;
\draw [shift={(280.11,26.15)}, rotate = 141.61] [fill={rgb, 255:red, 0; green, 0; blue, 0 }  ][line width=0.08]  [draw opacity=0] (8.93,-4.29) -- (0,0) -- (8.93,4.29) -- (5.93,0) -- cycle    ;
\draw [shift={(189.77,26.78)}, rotate = 35.08] [fill={rgb, 255:red, 0; green, 0; blue, 0 }  ][line width=0.08]  [draw opacity=0] (8.93,-4.29) -- (0,0) -- (8.93,4.29) -- (5.93,0) -- cycle    ;

\draw (170.41,11.41) node [anchor=north west][inner sep=0.75pt]  [font=\large,rotate=-359.81]  {$\alpha _{2}$};
\draw (278.74,11.41) node [anchor=north west][inner sep=0.75pt]  [font=\large,rotate=-359.81]  {$\alpha _{1}$};
\draw (229.93,58.22) node [anchor=north west][inner sep=0.75pt]  [font=\large,rotate=-359.81]  {$\beta _{p}$};

\end{tikzpicture}
    \begin{align}
    \label{eq:dpbr1_b}
    \dpbr{\alpha_1, \alpha_2}
    &= \tfrac12 \alpha_2 \otimes \alpha_1
    ,
    \end{align}
    \end{minipage}
    \\[5mm]
    \begin{minipage}{.45\textwidth}
    \centering
    \tikzset{every picture/.style={line width=0.75pt}} 

\begin{tikzpicture}[x=0.75pt,y=0.75pt,yscale=-1,xscale=1]

\draw    (64.37,45.85) -- (61.38,44.95) ;
\draw [shift={(67.25,46.7)}, rotate = 196.59] [fill={rgb, 255:red, 0; green, 0; blue, 0 }  ][line width=0.08]  [draw opacity=0] (8.93,-4.29) -- (0,0) -- (8.93,4.29) -- (5.93,0) -- cycle    ;
\draw    (85.25,44.2) -- (80.91,45.69) ;
\draw [shift={(78.08,46.66)}, rotate = 341.09] [fill={rgb, 255:red, 0; green, 0; blue, 0 }  ][line width=0.08]  [draw opacity=0] (8.93,-4.29) -- (0,0) -- (8.93,4.29) -- (5.93,0) -- cycle    ;
\draw  [draw opacity=0] (24.15,67.01) .. controls (31.62,55.81) and (50.5,47.82) .. (72.7,47.67) -- (73.33,77.67) -- cycle ; \draw    (24.15,67.01) .. controls (31.62,55.81) and (50.5,47.82) .. (72.7,47.67) ;  
\draw  [draw opacity=0] (73.46,47.67) .. controls (97.5,47.69) and (117.96,55.93) .. (125.69,67.46) -- (73.36,77.67) -- cycle ; \draw    (73.46,47.67) .. controls (97.5,47.69) and (117.96,55.93) .. (125.69,67.46) ;  
\draw  [fill={rgb, 255:red, 0; green, 0; blue, 0 }  ,fill opacity=1 ] (73.07,44.04) .. controls (75.06,44.04) and (76.67,45.64) .. (76.68,47.62) .. controls (76.68,49.61) and (75.08,51.22) .. (73.1,51.23) .. controls (71.11,51.23) and (69.5,49.63) .. (69.5,47.65) .. controls (69.49,45.66) and (71.09,44.05) .. (73.07,44.04) -- cycle ;
\draw    (26.04,24.78) .. controls (67.05,53.57) and (76.16,56.02) .. (116.38,24.15) ;

\draw (7.61,9.29) node [anchor=north west][inner sep=0.75pt]  [font=\large,rotate=-359.81]  {$\alpha _{2}$};
\draw (115.94,9.29) node [anchor=north west][inner sep=0.75pt]  [font=\large,rotate=-359.81]  {$\alpha _{1}$};
\draw (67.13,56.11) node [anchor=north west][inner sep=0.75pt]  [font=\large,rotate=-359.81]  {$\beta _{p}$};

\end{tikzpicture}
    \begin{align}
    \label{eq:dpbr2}
    \dpbr{\alpha_1, \alpha_2}
    &= \tfrac12 \alpha_1 \otimes \alpha_2
    ,
    \end{align}
    \end{minipage}
    \begin{minipage}{.45\textwidth}
    \centering
    \tikzset{every picture/.style={line width=0.75pt}} 

\begin{tikzpicture}[x=0.75pt,y=0.75pt,yscale=-1,xscale=1]

\draw    (66.78,49.16) -- (63.78,48.27) ;
\draw [shift={(69.65,50.02)}, rotate = 196.59] [fill={rgb, 255:red, 0; green, 0; blue, 0 }  ][line width=0.08]  [draw opacity=0] (8.93,-4.29) -- (0,0) -- (8.93,4.29) -- (5.93,0) -- cycle    ;
\draw  [draw opacity=0] (26.55,70.32) .. controls (34.02,59.13) and (52.91,51.14) .. (75.1,50.99) -- (75.74,80.98) -- cycle ; \draw    (26.55,70.32) .. controls (34.02,59.13) and (52.91,51.14) .. (75.1,50.99) ;  
\draw  [draw opacity=0] (75.86,50.98) .. controls (99.9,51.01) and (120.36,59.25) .. (128.1,70.77) -- (75.77,80.98) -- cycle ; \draw    (75.86,50.98) .. controls (99.9,51.01) and (120.36,59.25) .. (128.1,70.77) ;  
\draw  [fill={rgb, 255:red, 0; green, 0; blue, 0 }  ,fill opacity=1 ] (75.48,47.36) .. controls (77.46,47.35) and (79.07,48.95) .. (79.08,50.94) .. controls (79.09,52.92) and (77.48,54.53) .. (75.5,54.54) .. controls (73.52,54.55) and (71.91,52.94) .. (71.9,50.96) .. controls (71.89,48.98) and (73.49,47.37) .. (75.48,47.36) -- cycle ;
\draw    (28.44,28.09) .. controls (68.83,56.46) and (78.28,59.25) .. (116.99,28.87) ;
\draw [shift={(118.78,27.46)}, rotate = 141.61] [fill={rgb, 255:red, 0; green, 0; blue, 0 }  ][line width=0.08]  [draw opacity=0] (8.93,-4.29) -- (0,0) -- (8.93,4.29) -- (5.93,0) -- cycle    ;

\draw (10.01,12.61) node [anchor=north west][inner sep=0.75pt]  [font=\large,rotate=-359.81]  {$\alpha _{2}$};
\draw (118.34,12.61) node [anchor=north west][inner sep=0.75pt]  [font=\large,rotate=-359.81]  {$\alpha _{1}$};
\draw (69.53,59.42) node [anchor=north west][inner sep=0.75pt]  [font=\large,rotate=-359.81]  {$\beta _{p}$};

\end{tikzpicture}
    \begin{align}
    \label{eq:dpbr2_d}
    \dpbr{\alpha_1, \alpha_2}
    &= - \tfrac12 \br{1 \otimes \alpha_1 \alpha_2}
    .
    \end{align}
    \end{minipage}
    \caption{Double brackets on a system of open arcs}
    \label{fig:dpbr}
\end{figure}
{These formulas describe the contributions at a single decoration curve. The full double bracket is obtained by summing the local contributions and extending by the double Leibniz rules. Note that the order of the arcs is determined by the surface orientation and does not depend on the orientation of the boundary components.}

Let
\begin{equation}
\mathcal A(S,P)^\natural:=\mathcal A(S,P)/[\mathcal A(S,P),\mathcal A(S,P)]
\label{eq:cyclic-space}
\end{equation}
be the cyclic space of $\mathcal A(S,P)$. Here $[\mathcal A,\mathcal A]$ denotes the vector subspace spanned by commutators. In general, $\mathcal A(S,P)^\natural$ is only a vector space and does not carry a natural associative product. The double bracket induces a skew-symmetric bilinear pairing on this cyclic space by
\begin{equation}
\langle[\alpha],[\beta]\rangle=\left[\mu\bigl(\dpbr{\alpha,\beta}\bigr)\right],
\label{eq:cyclic-bracket}
\end{equation}
where $\mu\colon\mathcal A(S,P)\otimes\mathcal A(S,P)\to\mathcal A(S,P)$ is the multiplication map. In the untwisted one-object case, the cyclic space is the vector space generated by free homotopy classes of loops, and the induced bracket agrees with the Goldman bracket.

\subsection{Representations and trace functions}\label{sec:rep_and_trace}

For a unital associative algebra $\mathcal A$, let
$$
\operatorname{Rep}_n(\mathcal A):=\operatorname{Hom}\bigl(\mathcal A,\operatorname{Mat}_n(\mathbb C)\bigr)
$$
be its representation scheme, and let $\mathcal A_n:=\mathcal O(\operatorname{Rep}_n(\mathcal A))$ be its commutative coordinate algebra. The representation scheme itself is not an algebra. The coordinate algebra is generated by the matrix-entry functions $a_{ij}$, $a\in\mathcal A$, subject to the relations
$$
1_{ij}=\delta_{ij},\qquad (a+b)_{ij}=a_{ij}+b_{ij},\qquad (ab)_{ij}=\sum_k a_{ik}b_{kj}.
$$
A double bracket on the algebra $\mathcal A$ induces a bracket on these coordinate functions by the formula of M.~Van~den~Bergh~\cite[Proposition~7.5.1]{van2008double},
\begin{equation}
\pbr{a_{ij},b_{uv}}=\dpbr{a,b}'_{uj}\dpbr{a,b}''_{iv},
\label{eq:matrix-entry-bracket}
\end{equation}
where Sweedler notation is used.

For $a\in\mathcal A(S,P)$, define the trace function
\begin{equation}
T_a(\rho):=\tr\rho(a).
\label{eq:trace-function}
\end{equation}
Since the trace is invariant under conjugation, $T_a$ depends only on the cyclic class $[a]\in\mathcal A(S,P)^\natural$. The induced bracket of trace functions is
\begin{equation}
\pbr{T_a,T_b}(\rho)=\tr\rho\left(\mu\bigl(\dpbr{a,b}\bigr)\right).
\label{eq:induced-trace-bracket}
\end{equation}
Formula \eqref{eq:induced-trace-bracket} is the bracket used throughout the remainder of the paper.

The preceding construction can be summarized in the following proposition, which expresses the induced bracket directly in terms of the double bracket.

The following proposition recalls the operation induced by a double bracket on the cyclic quotient (cf.~\cite[Lemma~2.4.1]{van2008double}). We also record the product formula used below.

\begin{prop}
    Let $q\colon \mathcal A(S,P)\to \mathcal A(S,P)^\natural$ be the cyclic space projection. The formula
    \[
    \abr{q(a),q(b)}
    = q(\mu(\dpbr{a,b}))
    \]
    defines a skew-symmetric bilinear pairing on $\mathcal A(S,P)^\natural$. Moreover,
    \begin{equation}\label{eq:q-product} 
    \abr{q(a_1a_2),q(b)}
    = q\bigl(\dpbr{a_2,b}'a_1\dpbr{a_2,b}''\bigr)
    +q\bigl(\dpbr{a_1,b}'a_2\dpbr{a_1,b}''\bigr),   
    \end{equation}
    where summation over the Sweedler components is understood.
\end{prop}

\begin{proof}
Write $\beta(a,b)=\mu(\dpbr{a,b})$. The double Leibniz identities imply $\beta(ab,c)=\beta(ba,c)$ and $\beta(a,[b,c])=[\beta(a,b),c]+[b,\beta(a,c)]$. Hence the operation descends to the cyclic quotient in both arguments. Double skew-symmetry implies skew-symmetry after applying $q$. The formula~\eqref{eq:q-product} follows by applying $\mu$ and then $q$ to the double Leibniz rule in the first argument.
\end{proof}

The operation restricts to the Goldman Lie bracket on the subspace $\mathcal C(S)\subset A^\natural$ spanned by cyclic classes of closed paths, with the conventions fixed above. We do not assert the Jacobi identity on the whole cyclic space when several marked points are present. For a related result in the setting of non-commutative networks, see \cite{ovenhouse2020non} (Theorem 7 therein).

\begin{corl}\label{cor:trace_double_bracket}
Let $\rho\colon\mathcal A(S,P)\to\operatorname{Mat}_n(\mathbb C)$
be an algebra representation and let $\alpha,\beta\in\mathcal A(S,P)$.
Then
$$
\{T_\alpha,T_\beta\}(\rho)
=
\tr\rho\left(\mu\bigl(\dpbr{\alpha,\beta}\bigr)\right).
$$
\end{corl}
\begin{proof}
Summing the diagonal matrix entries in \eqref{eq:matrix-entry-bracket}, we obtain
\[
\{T_\alpha,T_\beta\}(\rho)=\sum_{i,j}\rho\bigl(\dpbr{\alpha,\beta}'\bigr)_{ji}\rho\bigl(\dpbr{\alpha,\beta}''\bigr)_{ij}=\tr\rho\left(\mu\bigl(\dpbr{\alpha,\beta}\bigr)\right).\qedhere
\]
\end{proof}
\begin{rem}
By \eqref{eq:double-Leibniz-first} and Corollary~\ref{cor:trace_double_bracket},
\[
\begin{aligned}
\{T_{\alpha_1\alpha_2},T_\beta\}
=T_{\dpbr{\alpha_2,\beta}'\alpha_1\dpbr{\alpha_2,\beta}''}
+T_{\dpbr{\alpha_1,\beta}'\alpha_2\dpbr{\alpha_1,\beta}''},
\end{aligned}
\]
where summation over the Sweedler components is used. Thus the full double brackets must be retained inside products, even when the corresponding brackets of trace functions vanish.
\end{rem}

\subsection{Convention concerning curves and factorizations}

A geometric path whose endpoints lie on decoration curves determines an element of $\pi_1^s(S,P')$ after the endpoint data and the lift to $T'S$ have been fixed. A closed geometric curve may be transported to an element based at a chosen object of $P'$. A different transport path generally gives a conjugate element of $\pi_1^s(S,P')$.

Throughout the paper, an expression
\begin{equation}
    \gamma=\gamma_1\cdots\gamma_m
    \label{eq:ordered-factorization}
\end{equation}
always denotes {an ordered equality in $\pi_1^s(S,P')$ or in the surface algebra $\mathcal A(S,P)$}. It never denotes a product of free homotopy classes. If a geometric construction produces equality only up to conjugation, this will be stated explicitly and will be used only after passing to the cyclic space or to trace functions. In particular, changing a transport path does not affect $T_\gamma$, but it may affect the tensor-valued double bracket before cyclic reduction.

\subsection{Comparison with the construction of Massuyeau--Turaev}
\label{subsec:comparison-MT}

Let $S$ be an oriented surface with non-empty boundary and let $*\in\partial S$ be a distinguished base point. In \cite{massuyeau2014quasi}, G.~Massuyeau and V.~Turaev construct a canonical double quasi-Poisson bracket on the group algebra
$$
\mathbb K[\pi_1(S,*)].
$$
Thus, their construction is defined on the algebra of based loops with the ordered multiplication induced by concatenation. It is not defined on the vector space generated by free homotopy classes of loops. Free homotopy classes appear only after passing to the cyclic quotient
$$
\mathbb K[\pi_1(S,*)]^\natural
=
\mathbb K[\pi_1(S,*)]\big/\big[\mathbb K[\pi_1(S,*)],\mathbb K[\pi_1(S,*)]\big],
$$
on which the double bracket induces twice the Goldman bracket.
{In \cite{artamonov2018generalized}, S.~Arthamonov generalized the Massuyeau-Turaev construction to the case of multiple marked points on the boundary and developed a categorical approach to double brackets.}

The construction used in the present paper is a marked and twisted extension of this framework. Instead of a single base point, we allow a finite set $P$ of marked points on the boundary and work with the group $\pi_1(S,P')$ obtained from the fundamental groupoid relative to the chosen decoration points $P'$ by identifying all identity morphisms with the unit. Consequently, the algebra contains not only based loops but also classes of paths joining different objects. Their multiplication is the ordered multiplication inherited from the groupification of the fundamental groupoid and should not be confused with a product of free homotopy classes.

We furthermore replace $\pi_1(S,P')$ by its twisted central extension $\pi_1^s(S,P')$, obtained from the unit tangent bundle, and impose the relation $\delta=-1$. This gives the surface algebra
$$
\mathcal A(S,P)
=
\mathbb Q[\pi_1^s(S,P')]/(\delta+1).
$$
The twisting records the tangent direction of paths and is natural for twisted local systems and for the partial non-abelianization construction. The peripheral decoration provides distinguished endpoint data along the marked boundary and makes it possible to treat paths with different initial and terminal objects in a uniform way.

The corresponding untwisted algebra, in the notation of
\cite{gekhtman2026double}, is
$\mathcal A_0(S,P)=\mathbb Q[\pi_1(S,P)]$.
When $P={*}$ consists of one boundary point, one has
$$
\mathcal A_0(S,*)=\mathbb Q[\pi_1(S,*)],
$$
and the corresponding double quasi-Poisson bracket is the one considered by G. Massuyeau and V. Turaev. More generally, after choosing a splitting
$$
\pi_1^s(S,P')\cong\pi_1(S,P')\times\mathbb Z/2\mathbb Z,
$$
the twisted construction for $|P|=1$ corresponds, up to the conventions determined by this splitting, to the Massuyeau--Turaev bracket. The splitting is not part of the intrinsic definition of the twisted surface algebra, and we use it only when comparing twisted holonomies with ordinary representations of $\pi_1(S,*)$.

The essential differences between the two settings may therefore be summarized as follows: G. Massuyeau and V. Turaev work with one boundary base point, ordinary based loops, and the group algebra $\mathbb K[\pi_1(S,*)]$, whereas the present construction allows several marked points, uses the groupification of a fundamental groupoid, incorporates tangent-direction twisting, and is adapted to decorated local systems and partial non-abelianization. In both constructions, however, the non-commutative product is defined before cyclic reduction, and free homotopy classes arise only after passing to the cyclic quotient.

\section{Non-commutative \textit{A}-coordinates and double brackets}
\label{sec:non-commutative-A-coordinates}

In this section, we describe a procedure for passing from the double brackets on a surface algebra $\mathcal{A}\br{S,P}$ to brackets on the corresponding character variety $\mathcal{X}_{\GL_2}\br{S}$. We start with a system of curves and arcs on a surface $S$ and associate with it the corresponding fundamental group or groupoid. Let an ideal triangulation $\mathcal{T}$ of $(S,P)$ be fixed. It provides a combinatorial framework for the curves and arcs and determines the associated ramified double covering
\[
\pi\colon\widehat S\longrightarrow S.
\]
The chosen curves and arcs are then lifted to $\widehat S$ by means of the spectral network associated with $\mathcal{T}$. The resulting lifted paths are used to define the double brackets according to the rules \eqref{eq:dpbr1}, \eqref{eq:dpbr1_b}, \eqref{eq:dpbr2}, and \eqref{eq:dpbr2_d}.

We next pass from the algebra of curves to character functions by considering the parallel transport matrices $\mathcal{P}_\gamma$ obtained from the rank-one holonomies on $\widehat S$. At this stage, we specialize the lifted holonomies on $\widehat S$ to commuting scalar variables. Taking traces and determinants of the resulting matrices $P_\gamma$ gives the character functions $T_\gamma$ and $D_\gamma$. The double brackets induce brackets on these character functions through the trace construction. As we present in Section \ref{sec:cubics}, these character functions satisfy algebraic relations determined by the topology of the surface and the corresponding representation space.

By the main theorem, Theorem \ref{thm:reduction-complexity-one}, an arbitrary compact surface $S$ of genus $g$ with $n$ marked points on the boundary can be reduced to the complexity-one case. We therefore finish this section by applying the above construction to the surfaces $\Sigma_{1,1}$ and $\Sigma_{0,4}$, considered in Subsections \ref{sec:torus} and \ref{sec:sphere}, respectively.

\subsection{Spectral-network lifts, \texorpdfstring{$A$}{A}-coordinates, and parallel transport}
\label{subsec:spectral-network-parallel-transport}

We briefly recall the partial non-abelianization construction used in the computations below. The purpose of this subsection is to explain how an ideal triangulation of $(S,P)$ gives rise to the ramified double covering $\widehat S$, how a curve on $S$ is lifted by means of the associated spectral network, and how this lift produces the parallel transport matrices $\mathcal{P}_\gamma$ appearing below. We also recall the relation between the lifted arc variables and the non-commutative $A$-coordinates. For the complete construction and proofs, we refer to \cite[Sections 2.2--2.5, 3.3, 4.2--4.3]{kineider2025partial}. Its relation with the double bracket used in the present paper is discussed in \cite[Section 4.2]{gekhtman2026double}.

Throughout the present paper all marked points are external:
$$
P\subset\partial S.
$$
For every $p\in P$, the corresponding decoration curve $\beta_p$ is an arc in a punctured half-disk joining the two boundary components separated by $p$. Consequently, the flat sections entering the definition of a decoration always exist and no unipotency, parabolicity, or other restriction is imposed on the boundary monodromy (cf.~\cite[Sections 3.3.1 and 4.1]{gekhtman2026double}). In particular, the boundary trace and determinant functions considered below remain arbitrary. The transversality condition introduced below is instead a condition relative to the chosen triangulation and is needed to define the corresponding $A$-coordinates.

\subsubsection{The ramified covering and the spectral network.}
Let $\mathcal T$ be an ideal triangulation of $(S,P)$. We consider a two-fold ramified covering associated with $\mathcal T$
\begin{equation}
\label{eq:ramified-double-cover}
\pi\colon\widehat S\longrightarrow S
\end{equation}
with one simple ramification point over the interior of every triangle of $\mathcal T$. The preimage of each ideal triangle is a hexagon, and hence the lift of $\mathcal T$ determines a hexagonal decomposition of $\widehat S$ (cf.~\cite[Section 2.2]{kineider2025partial}).
\begin{figure}[H]
    \centering
    \input{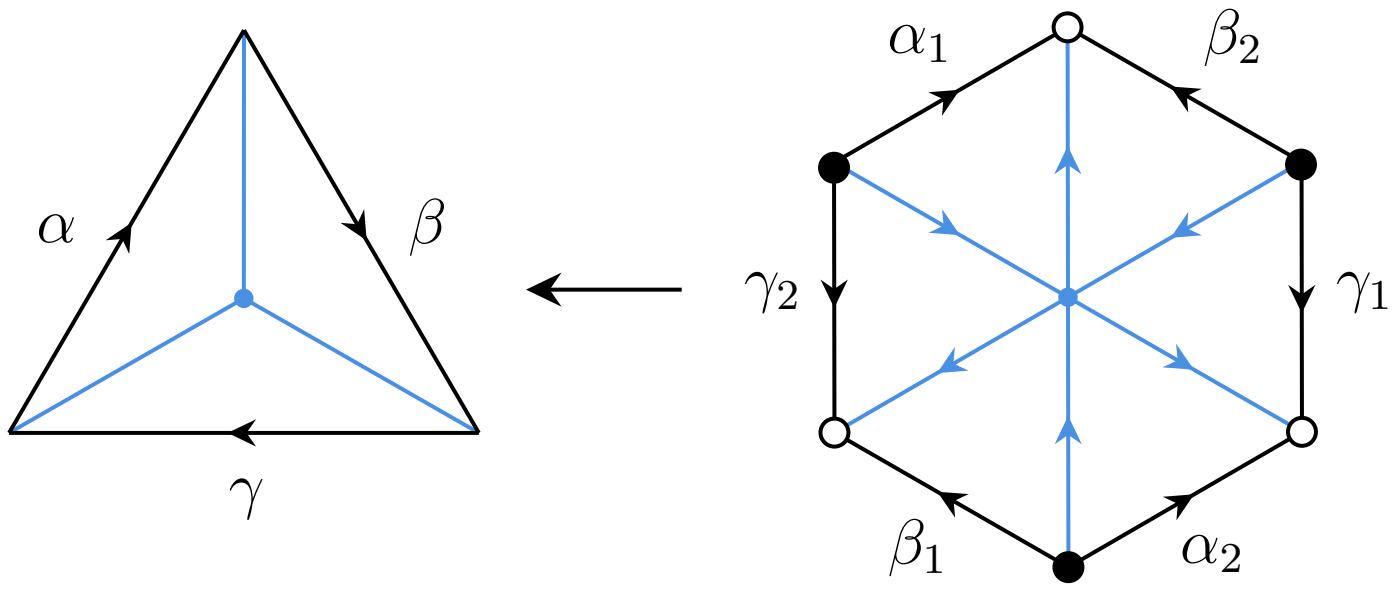}
    \caption{{Double covering of a triangle and the corresponding network. For every oriented edge $\kappa$ on $S$, its lifts on $\widehat S$ are $\kappa_1$ and $\kappa_2^{-1}$. }}
    \label{fig:covering}
\end{figure}

The covering is equipped with a spectral network $W$ adapted to $\mathcal T$. Inside the hexagon lying over an ideal triangle, the network consists of three rays passing through the ramification point. The two lifts of every marked point are naturally distinguished as a source and a sink of $W$ (cf.~\cite[Section 2.3]{kineider2025partial}).

Ordinary path lifting to a ramified covering is not homotopy invariant. For example, a contractible loop surrounding a branch point lifts to paths which are not closed. The spectral network corrects the ordinary lift by adding detours along $W$ whenever a path crosses the network. This gives the spectral-network map
\begin{equation}
\label{eq:spectral-network-map}
SN\colon
\operatorname{TPA}(S)
\longrightarrow
\operatorname{TPA}(\widehat S),
\end{equation}
where $\operatorname{TPA}$ denotes the twisted path algebra. The map $SN$ is invariant under homotopies of paths and is multiplicative (cf.~\cite[Section 2.5, Theorem~2.1]{kineider2025partial}).

\subsubsection{From a lifted path to a parallel transport matrix.}
Let $\gamma$ be an oriented smooth path on $S$, understood through its tangent lift to $T'S$, with endpoints on the chosen decoration curves. Denote the two lifts of its initial and terminal points by

$$
p_1,p_2\in\widehat S,
\qquad
q_1,q_2\in\widehat S.
$$

The terms occurring in $SN(\gamma)$ can be grouped according to their initial and terminal sheets:
\begin{equation}
\label{eq:spectral-network-components}
SN(\gamma)
=\gamma_{1,1}+\gamma_{1,2}
+\gamma_{2,1}+\gamma_{2,2},
\end{equation}
where $\gamma_{j,i}$ is the sum of all terms which start at $p_i$ and end at $q_j$. It is therefore convenient to regard the spectral-network lift as the matrix
\begin{equation}
\label{eq:spectral-network-matrix}
SN(\gamma)
=\begin{pmatrix}
\gamma_{1,1} & \gamma_{1,2}\\
\gamma_{2,1} & \gamma_{2,2}
\end{pmatrix}.
\end{equation}
With the ordered multiplication convention for paths, matrix multiplication agrees with concatenation. This is the matrix form of the spectral-network map used in the non-abelianization construction of \cite[Section~3.3]{kineider2025partial}.

For an algebra $\mathcal A$, let now $E$ be a twisted $\mathcal A^\times$-local system on $\widehat S$. Applying its rank-one holonomy entrywise to \eqref{eq:spectral-network-matrix} gives
\begin{equation}
\label{eq:parallel-transport-matrix-general}
\mathcal{P}_\gamma
:=
\begin{pmatrix}
\operatorname{Hol}_E(\gamma_{1,1})
&
\operatorname{Hol}_E(\gamma_{1,2})\\
\operatorname{Hol}_E(\gamma_{2,1})
&
\operatorname{Hol}_E(\gamma_{2,2})
\end{pmatrix}.
\end{equation}
where $\operatorname{Hol}_E$ is extended linearly when $\gamma_{j,i}$ is a sum of paths. The matrix $\mathcal{P}_\gamma$ is the parallel transport of the rank-two twisted $\GL_2(A)$-local system obtained from $E$ by non-abelianization (cf.~\cite[Section 3.3, Proposition~3.9]{kineider2025partial}). In particular, for composable paths,
\begin{equation}
\label{eq:parallel-transport-product}
\mathcal{P}_{\gamma_1\gamma_2}
=\mathcal{P}_{\gamma_1}\mathcal{P}_{\gamma_2},
\end{equation}
with the order determined by the convention fixed in Section~\ref{sec:algebraic-framework}.

Formula \eqref{eq:parallel-transport-matrix-general} also explains why the entries of the matrices appearing below are generally sums rather than single monomials: besides the two ordinary lifts of $\gamma$, the spectral-network map produces detour terms whenever $\gamma$ crosses $W$.

\subsubsection{Non-commutative $A$-coordinates.}
We now relate the rank-one holonomies on $\widehat S$ to the $A$-coordinates on the decorated moduli space. Let
$$
\bigl(L,(v_p)_{p\in P},(w_p)_{p\in P}\bigr)
$$
be a decorated twisted $\GL_2(\mathcal A)$-local system which is $\mathcal T$-transverse. For an oriented edge $\eta$ of $\mathcal T$ from $p$ to $q$, let
$$
L_p=\operatorname{Span}(v_p),
\qquad
L/L_q=\operatorname{Span}(w_q).
$$
After parallel transport to a common point of $\eta$, transversality implies that the natural projection
\begin{equation}
\label{eq:A-coordinate-map}
a_\eta\colon
L_p
\longrightarrow
L/L_q
\end{equation}
is an isomorphism. In the bases given by $v_p$ and $w_q$, it is represented by an element
$$
a_\eta\in \mathcal A^\times.
$$
The family $(a_\eta)_{\eta\in\mathcal T}$ is the system of non-commutative $A$-coordinates associated with $\mathcal T$ (cf.~\cite[Section~4.3]{kineider2025partial}). These coordinates are not independent and satisfy, in particular, the triangle relations of \cite[Proposition~4.3]{kineider2025partial}.

Partial abelianization identifies these coordinates directly with holonomies on the covering. For an edge $\eta\in\mathcal T$, let $\tau_\eta$ denote the segment of $\eta$ between the two decoration curves at its endpoints, as in \cite[Section~2.4]{kineider2025partial}. Recall that $E$ is the decorated twisted $\mathcal A^\times$-local system on $\widehat S$ obtained by partial abelianization of $L$. The two lifts of $\tau_\eta$ join a source to a sink, and their rank-one holonomies give the corresponding non-commutative $A$-coordinate (cf.~\cite[Sections 4.2--4.3]{kineider2025partial}). Thus $A$-coordinates on $S$ correspond to rank-one holonomies on $\widehat S$ along edges of the hexagonal decomposition which is the lift of $\mathcal T$.

In the calculations below we use this identification implicitly. In particular, the symbols
$$
\alpha_i,\ \beta_i,\ \gamma_i,\ \delta_i,\ldots
$$
denote the corresponding oriented arcs of the lifted hexagonal decomposition as well as their $\mathcal A^\times$-holonomies. The relations among these variables, such as the hexagon relations used below, are the holonomy relations obtained from the lifted hexagonal decomposition together with the twisting relation $\delta=-1$.

\subsubsection{$A$-coordinates as functions on the decorated twisted  character variety.}
For a fixed triangulation $\mathcal T$, every oriented edge $\eta$ determines a function
\begin{equation}
\label{eq:A-coordinate-function}
a_\eta\colon
\mathcal R_{\mathrm{tw},d}
\bigl((S,P),\GL_2(\mathcal A)\bigr)_{\mathcal T}
\longrightarrow \mathcal A^\times,
\end{equation}
on the $\mathcal T$-transverse locus of the decorated twisted character variety. Indeed, $a_\eta$ is invariant under gauge equivalence and hence defines a function on the decorated twisted character variety (cf.~\cite[Section 4.1]{gekhtman2026double}). Under partial abelianization this function is identified with the rank-one holonomy along the corresponding lifted arc (cf.~\cite[Section 4.2]{gekhtman2026double} and \cite[Sections 4.2--4.3]{kineider2025partial}).

Spectral-network descriptions of the four-punctured sphere and the one-punctured torus in the commutative $\mathrm{SL}_2$ setting are worked out in \cite[Sections~9.2.1--9.2.2]{HollandsNeitzke2016}. In the calculations below, we retain the order of the lifted holonomies until passing to scalar trace and determinant functions.

Notice that the restriction to the $\mathcal T$-transverse locus in \eqref{eq:A-coordinate-function} is a coordinate condition associated with the triangulation. The existence of decorations at external marked points imposes no restriction on the boundary monodromy. The $\mathcal T$-transversality condition defines the open locus on which the chosen coordinates are available. Changing the triangulation changes the system of $A$-coordinates, and the corresponding coordinate systems are related by the non-commutative exchange relations described in \cite[Section 4.3]{kineider2025partial}.

Finally, for a closed curve $\gamma$, the matrix $\mathcal{P}_\gamma$ depends on the choice of trivialization only up to conjugation. Hence, when $\mathcal A$ is commutative (in particular, when $\mathcal A=\mathbb C$),
\begin{equation}
\label{eq:trace-determinant-from-parallel-transport}
T_\gamma=\tr(\mathcal{P}_\gamma),
\qquad
D_\gamma=\det(\mathcal{P}_\gamma)
\end{equation}
are conjugation-invariant functions. Thus the construction used below may be summarized by the sequence
$$
\text{$A$-coordinates}
\longrightarrow
\text{rank-one holonomies on }\widehat S
\longrightarrow
\mathcal{P}_\gamma
\longrightarrow
T_\gamma,\ D_\gamma .
$$

The double brackets of the lifted arc variables are computed in the surface algebra of $(\widehat S,\widehat P)$ by the local rules recalled in Section~\ref{sec:algebraic-framework}. Their compatibility with the partial non-abelianization and changes of triangulation is proved in \cite[Section~4.2]{gekhtman2026double}. Consequently, one can first compute the double brackets of the lifted arc variables, use them to compute brackets between the entries of the matrices $\mathcal{P}_\gamma$, and finally pass to the induced brackets of the trace and determinant functions. This is the procedure carried out below for the one-holed torus and the four-holed sphere.

\subsection{One-holed torus}
\label{sec:torus}

We illustrate the construction described above for the one-holed torus $S = \Sigma_{1,1}$. This example provides the simplest non-trivial setting in which the double bracket on the surface can be lifted to the double covering and subsequently translated into Poisson brackets on the corresponding character functions.

Let $\alpha$ and $\beta$ be two curves corresponding to the standard generators of the fundamental group, and let
\begin{align}
    \partial 
    &:= \alpha \, \beta \, \alpha^{-1} \, \beta^{-1}
\end{align}
be the curve surrounding the boundary of $S$ (see Figure~\ref{fig:torus_tr}). Thus, the fundamental group is given by
\begin{align}
    \pi_1(S) 
    &= \abr{\alpha, \, \beta}.
\end{align}
The boundary curve $\partial$ will play the role of the boundary monodromy, while the curves $\alpha$ and $\beta$ provide the basic trace coordinates on the character variety.

\subsubsection{Double brackets on the surface}

The double brackets between the curves $\alpha$, $\beta$, and $\partial$ are determined by the rules \eqref{eq:dpbr1}--\eqref{eq:dpbr2_d}. The mixed double bracket between the generators $\alpha$ and $\beta$ is
\begin{align}
    \dpbr{\alpha, \beta}
    &= - \tfrac12
    \br{
        e \otimes \alpha \beta
        - \beta \alpha \otimes e
        + \alpha \otimes \beta
        + \beta \otimes \alpha
    }.
\end{align}
Consequently, Corollary~\ref{cor:trace_double_bracket} yields
\begin{align}
    \pbr{
        \tr\br{\rho(\alpha)},
        \tr\br{\rho(\beta)}
    }
    &=-
    \tr\br{\rho\br{\alpha \beta}}.
\end{align}

\subsubsection{Double brackets on the covering}

\begin{figure}[H]
    \begin{minipage}{.35\textwidth}
    \centering
    \scalebox{1.1}{\tikzset{every picture/.style={line width=0.75pt}} 

\begin{tikzpicture}[x=0.75pt,y=0.75pt,yscale=-1,xscale=1]

\draw    (63.17,39.34) .. controls (39.83,119.52) and (14.58,160.57) .. (85.25,171.74) ;
\draw    (85.25,171.74) .. controls (93.53,171.72) and (96.13,172.12) .. (107.33,170.35) ;
\draw    (70.83,136.68) .. controls (83.83,148.18) and (108.17,140.85) .. (111.17,127.52) ;
\draw    (78.17,140.02) .. controls (88.5,124.52) and (105.17,131.18) .. (107.5,134.52) ;
\draw [color={rgb, 255:red, 251; green, 18; blue, 18 }  ,draw opacity=1 ][line width=1.5]    (118.83,39.34) .. controls (127.5,101.18) and (140.83,165.47) .. (72.83,151.81) ;
\draw [color={rgb, 255:red, 251; green, 18; blue, 18 }  ,draw opacity=1 ][line width=1.5]    (73.5,151.85) .. controls (31.5,133.72) and (114.17,89.85) .. (118.83,39.34) ;
\draw [color={rgb, 255:red, 251; green, 18; blue, 18 }  ,draw opacity=1 ]   (125.89,110.52) ;
\draw [shift={(125.89,110.52)}, rotate = 94.4] [fill={rgb, 255:red, 251; green, 18; blue, 18 }  ,fill opacity=1 ][line width=0.08]  [draw opacity=0] (8.93,-4.29) -- (0,0) -- (8.93,4.29) -- (5.93,0) -- cycle    ;
\draw [color={rgb, 255:red, 27; green, 172; blue, 102 }  ,draw opacity=1 ][line width=1.5]    (118.83,39.34) .. controls (122.9,104.12) and (109.32,123.11) .. (95.92,130.31) ;
\draw [color={rgb, 255:red, 27; green, 172; blue, 102 }  ,draw opacity=1 ][line width=1.5]  [dash pattern={on 1.69pt off 2.76pt}]  (118.83,39.34) .. controls (112.1,105.12) and (85.5,128.12) .. (96.3,130.12) ;
\draw    (118.83,39.34) .. controls (140.17,120.85) and (167.58,158.31) .. (106.08,170.56) ;
\draw [shift={(118.83,39.34)}, rotate = 75.33] [color={rgb, 255:red, 0; green, 0; blue, 0 }  ][fill={rgb, 255:red, 0; green, 0; blue, 0 }  ][line width=0.75]      (0, 0) circle [x radius= 2.68, y radius= 2.68]   ;
\draw  [color={rgb, 255:red, 43; green, 96; blue, 232 }  ,draw opacity=1 ][line width=1.5]  (63.17,39.34) .. controls (63.17,32.16) and (75.63,26.33) .. (91,26.33) .. controls (106.37,26.33) and (118.83,32.16) .. (118.83,39.34) .. controls (118.83,46.53) and (106.37,52.35) .. (91,52.35) .. controls (75.63,52.35) and (63.17,46.53) .. (63.17,39.34) -- cycle ;
\draw [color={rgb, 255:red, 43; green, 96; blue, 232 }  ,draw opacity=1 ]   (99.89,51.85) -- (99.79,51.88) ;
\draw [shift={(96.89,52.63)}, rotate = 345.47] [fill={rgb, 255:red, 43; green, 96; blue, 232 }  ,fill opacity=1 ][line width=0.08]  [draw opacity=0] (8.93,-4.29) -- (0,0) -- (8.93,4.29) -- (5.93,0) -- cycle    ;
\draw  [color={rgb, 255:red, 0; green, 0; blue, 0 }  ,draw opacity=1 ][fill={rgb, 255:red, 0; green, 0; blue, 0 }  ,fill opacity=1 ] (115.83,39.84) .. controls (115.83,38.14) and (117.21,36.76) .. (118.92,36.76) .. controls (120.62,36.76) and (122,38.14) .. (122,39.84) .. controls (122,41.55) and (120.62,42.93) .. (118.92,42.93) .. controls (117.21,42.93) and (115.83,41.55) .. (115.83,39.84) -- cycle ;
\draw [color={rgb, 255:red, 27; green, 172; blue, 102 }  ,draw opacity=1 ]   (118.56,82.52) ;
\draw [shift={(118.44,83.74)}, rotate = 275.19] [fill={rgb, 255:red, 27; green, 172; blue, 102 }  ,fill opacity=1 ][line width=0.08]  [draw opacity=0] (8.93,-4.29) -- (0,0) -- (8.93,4.29) -- (5.93,0) -- cycle    ;

\draw (81.56,105.78) node [anchor=north west][inner sep=0.75pt]  [font=\Large,color={rgb, 255:red, 27; green, 172; blue, 102 }  ,opacity=1 ,rotate=-359.81]  {$\alpha $};
\draw (82.91,69.45) node [anchor=north west][inner sep=0.75pt]  [font=\Large,color={rgb, 255:red, 251; green, 18; blue, 18 }  ,opacity=1 ]  {$\beta $};
\draw (74.88,32.7) node [anchor=north west][inner sep=0.75pt]  [font=\Large,color={rgb, 255:red, 43; green, 96; blue, 232 }  ,opacity=1 ]  {$\partial $};

\end{tikzpicture}}
    \end{minipage}
    \quad
    \begin{minipage}{.35\textwidth}
    \tikzset{every picture/.style={line width=0.75pt}} 

\begin{tikzpicture}[x=0.75pt,y=0.75pt,yscale=-1,xscale=1]

\draw [color={rgb, 255:red, 74; green, 144; blue, 226 }  ,draw opacity=1 ]   (45.82,53.18) .. controls (203.15,52.84) and (152.23,81.25) .. (45.48,194.6) ;
\draw [color={rgb, 255:red, 74; green, 144; blue, 226 }  ,draw opacity=1 ]   (144.4,70.26) -- (186.43,52.93) ;
\draw [shift={(144.4,70.26)}, rotate = 337.59] [color={rgb, 255:red, 74; green, 144; blue, 226 }  ,draw opacity=1 ][fill={rgb, 255:red, 74; green, 144; blue, 226 }  ,fill opacity=1 ][line width=0.75]      (0, 0) circle [x radius= 2.01, y radius= 2.01]   ;
\draw [color={rgb, 255:red, 74; green, 144; blue, 226 }  ,draw opacity=1 ]   (45.48,53.09) .. controls (40.42,222.25) and (208.49,41.87) .. (45.82,53.18) ;
\draw [color={rgb, 255:red, 74; green, 144; blue, 226 }  ,draw opacity=1 ]   (69.53,124.57) -- (45.48,194.6) ;
\draw [shift={(69.53,124.57)}, rotate = 108.96] [color={rgb, 255:red, 74; green, 144; blue, 226 }  ,draw opacity=1 ][fill={rgb, 255:red, 74; green, 144; blue, 226 }  ,fill opacity=1 ][line width=0.75]      (0, 0) circle [x radius= 2.01, y radius= 2.01]   ;
\draw [color={rgb, 255:red, 74; green, 144; blue, 226 }  ,draw opacity=1 ]   (139.57,147.25) -- (186.43,194.43) ;
\draw [shift={(139.57,147.25)}, rotate = 45.2] [color={rgb, 255:red, 74; green, 144; blue, 226 }  ,draw opacity=1 ][fill={rgb, 255:red, 74; green, 144; blue, 226 }  ,fill opacity=1 ][line width=0.75]      (0, 0) circle [x radius= 2.01, y radius= 2.01]   ;
\draw [color={rgb, 255:red, 74; green, 144; blue, 226 }  ,draw opacity=1 ]   (45.48,194.6) -- (139.57,147.25) ;
\draw [color={rgb, 255:red, 74; green, 144; blue, 226 }  ,draw opacity=1 ]   (186.43,52.93) -- (139.57,147.25) ;
\draw [line width=0.75]    (45.48,194.6) -- (186.66,194.6) ;
\draw [shift={(186.66,194.6)}, rotate = 0] [color={rgb, 255:red, 0; green, 0; blue, 0 }  ][fill={rgb, 255:red, 0; green, 0; blue, 0 }  ][line width=0.75]      (0, 0) circle [x radius= 2.01, y radius= 2.01]   ;
\draw [shift={(45.48,194.6)}, rotate = 0] [color={rgb, 255:red, 0; green, 0; blue, 0 }  ][fill={rgb, 255:red, 0; green, 0; blue, 0 }  ][line width=0.75]      (0, 0) circle [x radius= 2.01, y radius= 2.01]   ;
\draw    (123.93,194.72) ;
\draw [shift={(123.93,194.72)}, rotate = 180] [fill={rgb, 255:red, 0; green, 0; blue, 0 }  ][line width=0.08]  [draw opacity=0] (8.93,-4.29) -- (0,0) -- (8.93,4.29) -- (5.93,0) -- cycle    ;
\draw    (117.18,194.43) ;
\draw [shift={(117.18,194.43)}, rotate = 180] [fill={rgb, 255:red, 0; green, 0; blue, 0 }  ][line width=0.08]  [draw opacity=0] (8.93,-4.29) -- (0,0) -- (8.93,4.29) -- (5.93,0) -- cycle    ;
\draw [line width=0.75]    (186.43,194.43) -- (186.43,52.93) ;
\draw [shift={(186.43,52.93)}, rotate = 270] [color={rgb, 255:red, 0; green, 0; blue, 0 }  ][fill={rgb, 255:red, 0; green, 0; blue, 0 }  ][line width=0.75]      (0, 0) circle [x radius= 2.68, y radius= 2.68]   ;
\draw [shift={(186.43,119.88)}, rotate = 90] [fill={rgb, 255:red, 0; green, 0; blue, 0 }  ][line width=0.08]  [draw opacity=0] (8.93,-4.29) -- (0,0) -- (8.93,4.29) -- (5.93,0) -- cycle    ;
\draw [shift={(186.43,194.43)}, rotate = 270] [color={rgb, 255:red, 0; green, 0; blue, 0 }  ][fill={rgb, 255:red, 0; green, 0; blue, 0 }  ][line width=0.75]      (0, 0) circle [x radius= 2.68, y radius= 2.68]   ;
\draw [line width=0.75]    (45.48,194.6) -- (45.48,53.09) ;
\draw [shift={(45.48,53.09)}, rotate = 270] [color={rgb, 255:red, 0; green, 0; blue, 0 }  ][fill={rgb, 255:red, 0; green, 0; blue, 0 }  ][line width=0.75]      (0, 0) circle [x radius= 2.68, y radius= 2.68]   ;
\draw [shift={(45.48,120.05)}, rotate = 90] [fill={rgb, 255:red, 0; green, 0; blue, 0 }  ][line width=0.08]  [draw opacity=0] (8.93,-4.29) -- (0,0) -- (8.93,4.29) -- (5.93,0) -- cycle    ;
\draw [shift={(45.48,194.6)}, rotate = 270] [color={rgb, 255:red, 0; green, 0; blue, 0 }  ][fill={rgb, 255:red, 0; green, 0; blue, 0 }  ][line width=0.75]      (0, 0) circle [x radius= 2.68, y radius= 2.68]   ;
\draw [line width=0.75]    (45.82,53.18) -- (187,53.18) ;
\draw [shift={(187,53.18)}, rotate = 0] [color={rgb, 255:red, 0; green, 0; blue, 0 }  ][fill={rgb, 255:red, 0; green, 0; blue, 0 }  ][line width=0.75]      (0, 0) circle [x radius= 2.01, y radius= 2.01]   ;
\draw [shift={(45.82,53.18)}, rotate = 0] [color={rgb, 255:red, 0; green, 0; blue, 0 }  ][fill={rgb, 255:red, 0; green, 0; blue, 0 }  ][line width=0.75]      (0, 0) circle [x radius= 2.01, y radius= 2.01]   ;
\draw    (124.27,53.29) ;
\draw [shift={(124.27,53.29)}, rotate = 180] [fill={rgb, 255:red, 0; green, 0; blue, 0 }  ][line width=0.08]  [draw opacity=0] (8.93,-4.29) -- (0,0) -- (8.93,4.29) -- (5.93,0) -- cycle    ;
\draw    (117.52,53.01) ;
\draw [shift={(117.52,53.01)}, rotate = 180] [fill={rgb, 255:red, 0; green, 0; blue, 0 }  ][line width=0.08]  [draw opacity=0] (8.93,-4.29) -- (0,0) -- (8.93,4.29) -- (5.93,0) -- cycle    ;
\draw    (186.43,52.93) -- (45.48,194.6) ;
\draw [shift={(113.27,126.46)}, rotate = 314.85] [fill={rgb, 255:red, 0; green, 0; blue, 0 }  ][line width=0.08]  [draw opacity=0] (8.93,-4.29) -- (0,0) -- (8.93,4.29) -- (5.93,0) -- cycle    ;
\draw    (45.48,53.09) .. controls (186.83,53.05) and (45.48,194.41) .. (45.82,53.18) ;
\draw [shift={(95.76,108.59)}, rotate = 316.06] [fill={rgb, 255:red, 0; green, 0; blue, 0 }  ][line width=0.08]  [draw opacity=0] (8.93,-4.29) -- (0,0) -- (8.93,4.29) -- (5.93,0) -- cycle    ;
\draw    (45.48,53.09) .. controls (103.45,52.09) and (186.16,52.42) .. (45.48,194.6) ;
\draw [shift={(118.9,100.1)}, rotate = 113.68] [fill={rgb, 255:red, 0; green, 0; blue, 0 }  ][line width=0.08]  [draw opacity=0] (8.93,-4.29) -- (0,0) -- (8.93,4.29) -- (5.93,0) -- cycle    ;

\draw (107.26,205.38) node [anchor=north west][inner sep=0.75pt]  [font=\Large,rotate=-359.81]  {$\beta $};
\draw (194.81,115.85) node [anchor=north west][inner sep=0.75pt]  [font=\Large]  {$\alpha $};
\draw (22.31,115.88) node [anchor=north west][inner sep=0.75pt]  [font=\Large]  {$\alpha $};
\draw (110.12,26.72) node [anchor=north west][inner sep=0.75pt]  [font=\Large,rotate=-359.81]  {$\beta $};
\draw (130.99,115.85) node [anchor=north west][inner sep=0.75pt]  [font=\Large]  {$\gamma $};
\draw (83.98,85.3) node [anchor=north west][inner sep=0.75pt]  [font=\Large]  {$\partial $};
\draw (128.52,73.98) node [anchor=north west][inner sep=0.75pt]  [font=\Large]  {$\delta $};

\end{tikzpicture}
    \end{minipage}
    \caption{Ideal triangulation of a one-holed torus.}
    \label{fig:torus_tr}
\end{figure}
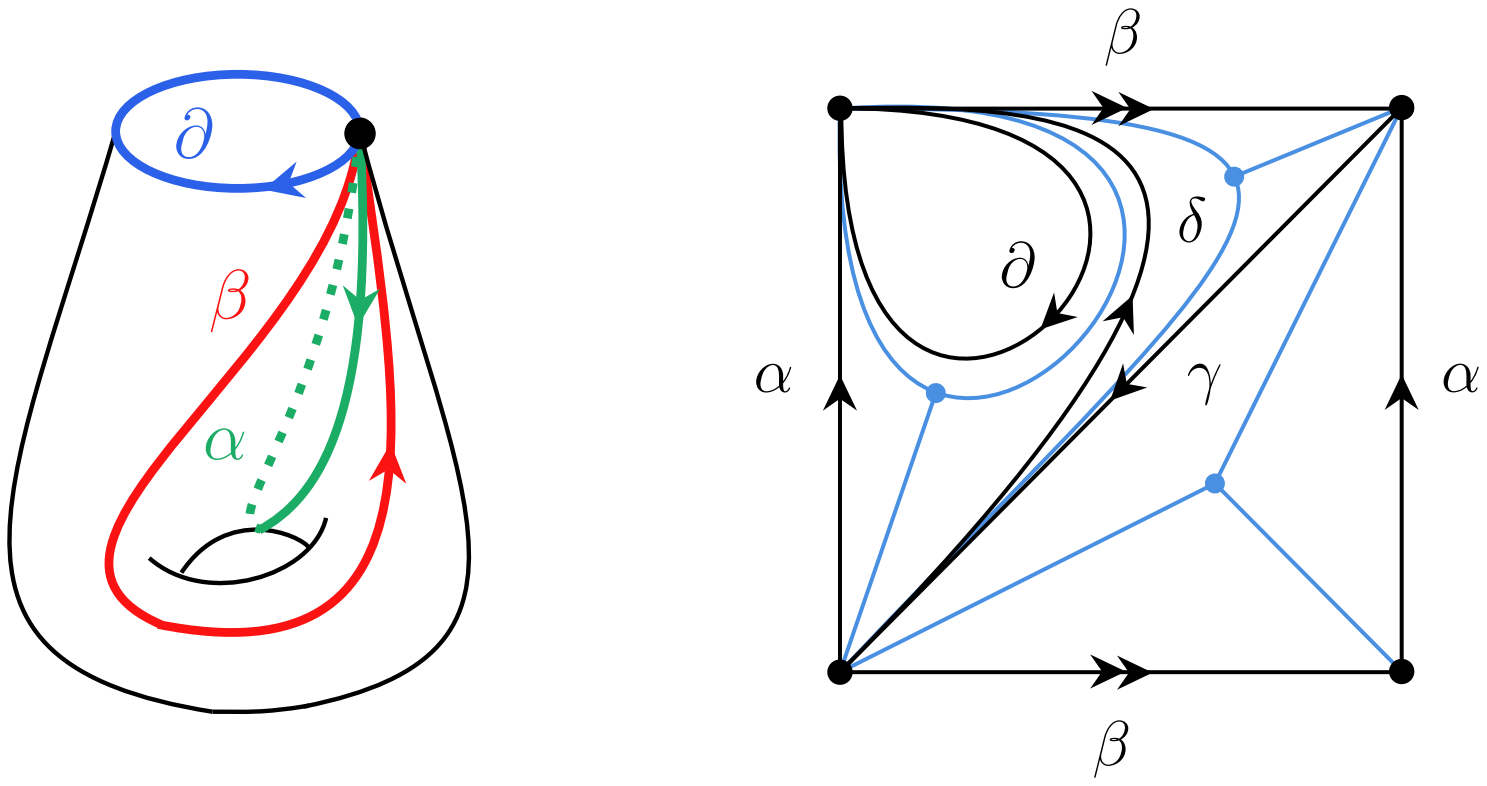

Consider the triangulation of the surface $S$ shown in Figure~\ref{fig:torus_tr}. The triangulation provides the arcs from which the double covering and the corresponding matrix representations will be constructed.

Let $\widehat S$ denote the corresponding double covering (see Figure~\ref{fig:torus_cov}). The covering gives rise to the following system of arcs: $\partial_i$, $\alpha_i$, $\beta_i$, $\gamma_i$, $\delta_i$, $i = 1, 2$. These arcs are subject to the hexagon relations
\begin{align}
    \label{eq:torus_6gon}
    &&
    \alpha_1 \delta_1^{-1} \partial_2 \alpha_2^{-1}\delta_2 
    \partial_1^{-1} 
    &= -1,
    &
    \gamma_2^{-1} \beta_1 \delta_2^{-1} \gamma_1 \beta_2^{-1} \delta_1
    &= -1,
    &
    \beta_2 \alpha_1^{-1} \gamma_2 \beta_1^{-1} \alpha_2 
    \gamma_1^{-1} 
    &= -1.
    &&
\end{align}
These relations encode the identifications of the boundary edges of the lifted polygons. They will also be used below to simplify the matrix expressions obtained from the lifted curves.
\begin{figure}[H]
    \centering
    \input{pictures/torus_2.tex}
    \caption{Double covering of the triangulated surface $S$.}
    \label{fig:torus_cov}
\end{figure}

The double brackets involving the boundary arcs $\partial_1$, $\partial_2$ admit a particularly simple form. More precisely, for any arc $*$ on $\widehat S$, we have
\begin{align}
    &&
    \dpbr{\partial_1, *}
    &=
    -\tfrac12\,\partial_1 \otimes *
    +\tfrac12\,* \otimes \partial_1,
    &
    \dpbr{\partial_2, *}
    &=
    \tfrac12\,\partial_2 \otimes *
    -\tfrac12\,* \otimes \partial_2.
    &&
\end{align}
The remaining non-zero double brackets are listed in Appendix~\ref{app:torus_br}.

\subsubsection{Brackets on the character variety}

\begin{figure}[H]
    \begin{minipage}{.35\textwidth}
    \centering
    \tikzset{every picture/.style={line width=0.75pt}} 

\begin{tikzpicture}[x=0.75pt,y=0.75pt,yscale=-1,xscale=1]

\draw [color={rgb, 255:red, 74; green, 144; blue, 226 }  ,draw opacity=1 ]   (53.82,59.82) .. controls (211.15,59.48) and (160.23,87.89) .. (53.48,201.24) ;
\draw [color={rgb, 255:red, 74; green, 144; blue, 226 }  ,draw opacity=1 ]   (152.4,76.9) -- (194.43,59.57) ;
\draw [shift={(152.4,76.9)}, rotate = 337.59] [color={rgb, 255:red, 74; green, 144; blue, 226 }  ,draw opacity=1 ][fill={rgb, 255:red, 74; green, 144; blue, 226 }  ,fill opacity=1 ][line width=0.75]      (0, 0) circle [x radius= 2.01, y radius= 2.01]   ;
\draw [color={rgb, 255:red, 74; green, 144; blue, 226 }  ,draw opacity=1 ]   (53.48,59.73) .. controls (48.42,228.89) and (216.49,48.51) .. (53.82,59.82) ;
\draw [color={rgb, 255:red, 74; green, 144; blue, 226 }  ,draw opacity=1 ]   (77.53,131.21) -- (53.48,201.24) ;
\draw [shift={(77.53,131.21)}, rotate = 108.96] [color={rgb, 255:red, 74; green, 144; blue, 226 }  ,draw opacity=1 ][fill={rgb, 255:red, 74; green, 144; blue, 226 }  ,fill opacity=1 ][line width=0.75]      (0, 0) circle [x radius= 2.01, y radius= 2.01]   ;
\draw [color={rgb, 255:red, 74; green, 144; blue, 226 }  ,draw opacity=1 ]   (147.57,153.89) -- (194.43,201.07) ;
\draw [shift={(147.57,153.89)}, rotate = 45.2] [color={rgb, 255:red, 74; green, 144; blue, 226 }  ,draw opacity=1 ][fill={rgb, 255:red, 74; green, 144; blue, 226 }  ,fill opacity=1 ][line width=0.75]      (0, 0) circle [x radius= 2.01, y radius= 2.01]   ;
\draw [color={rgb, 255:red, 74; green, 144; blue, 226 }  ,draw opacity=1 ]   (53.48,201.24) -- (147.57,153.89) ;
\draw [color={rgb, 255:red, 74; green, 144; blue, 226 }  ,draw opacity=1 ]   (194.43,59.57) -- (147.57,153.89) ;
\draw    (131.93,201.36) ;
\draw [shift={(131.93,201.36)}, rotate = 180] [fill={rgb, 255:red, 0; green, 0; blue, 0 }  ][line width=0.08]  [draw opacity=0] (8.93,-4.29) -- (0,0) -- (8.93,4.29) -- (5.93,0) -- cycle    ;
\draw    (125.18,201.07) ;
\draw [shift={(125.18,201.07)}, rotate = 180] [fill={rgb, 255:red, 0; green, 0; blue, 0 }  ][line width=0.08]  [draw opacity=0] (8.93,-4.29) -- (0,0) -- (8.93,4.29) -- (5.93,0) -- cycle    ;
\draw    (132.27,59.94) ;
\draw [shift={(132.27,59.94)}, rotate = 180] [fill={rgb, 255:red, 0; green, 0; blue, 0 }  ][line width=0.08]  [draw opacity=0] (8.93,-4.29) -- (0,0) -- (8.93,4.29) -- (5.93,0) -- cycle    ;
\draw    (125.52,59.65) ;
\draw [shift={(125.52,59.65)}, rotate = 180] [fill={rgb, 255:red, 0; green, 0; blue, 0 }  ][line width=0.08]  [draw opacity=0] (8.93,-4.29) -- (0,0) -- (8.93,4.29) -- (5.93,0) -- cycle    ;
\draw    (194.43,59.57) -- (53.48,201.24) ;
\draw [shift={(121.27,133.1)}, rotate = 314.85] [fill={rgb, 255:red, 0; green, 0; blue, 0 }  ][line width=0.08]  [draw opacity=0] (8.93,-4.29) -- (0,0) -- (8.93,4.29) -- (5.93,0) -- cycle    ;
\draw    (53.48,59.73) .. controls (194.83,59.69) and (53.48,201.05) .. (53.82,59.82) ;
\draw [shift={(103.76,115.23)}, rotate = 316.06] [fill={rgb, 255:red, 0; green, 0; blue, 0 }  ][line width=0.08]  [draw opacity=0] (8.93,-4.29) -- (0,0) -- (8.93,4.29) -- (5.93,0) -- cycle    ;
\draw    (53.48,59.73) .. controls (111.45,58.73) and (194.16,59.06) .. (53.48,201.24) ;
\draw [shift={(126.9,106.75)}, rotate = 113.68] [fill={rgb, 255:red, 0; green, 0; blue, 0 }  ][line width=0.08]  [draw opacity=0] (8.93,-4.29) -- (0,0) -- (8.93,4.29) -- (5.93,0) -- cycle    ;
\draw [color={rgb, 255:red, 251; green, 18; blue, 18 }  ,draw opacity=1 ][line width=1.5]    (53.6,180.6) -- (142.2,180.6) -- (194.2,180.6) ;
\draw [color={rgb, 255:red, 251; green, 18; blue, 18 }  ,draw opacity=1 ]   (129,180.38) ;
\draw [shift={(130.45,180.38)}, rotate = 180] [fill={rgb, 255:red, 251; green, 18; blue, 18 }  ,fill opacity=1 ][line width=0.08]  [draw opacity=0] (10.72,-5.15) -- (0,0) -- (10.72,5.15) -- (7.12,0) -- cycle    ;

\draw [line width=0.75]    (53.48,201.24) -- (53.48,59.73) ;
\draw [shift={(53.48,59.73)}, rotate = 270] [color={rgb, 255:red, 0; green, 0; blue, 0 }  ][fill={rgb, 255:red, 0; green, 0; blue, 0 }  ][line width=0.75]      (0, 0) circle [x radius= 2.68, y radius= 2.68]   ;
\draw [shift={(53.48,126.69)}, rotate = 90] [fill={rgb, 255:red, 0; green, 0; blue, 0 }  ][line width=0.08]  [draw opacity=0] (8.93,-4.29) -- (0,0) -- (8.93,4.29) -- (5.93,0) -- cycle    ;
\draw [shift={(53.48,201.24)}, rotate = 270] [color={rgb, 255:red, 0; green, 0; blue, 0 }  ][fill={rgb, 255:red, 0; green, 0; blue, 0 }  ][line width=0.75]      (0, 0) circle [x radius= 2.68, y radius= 2.68]   ;
\draw [line width=0.75]    (194.43,201.07) -- (194.43,59.57) ;
\draw [shift={(194.43,59.57)}, rotate = 270] [color={rgb, 255:red, 0; green, 0; blue, 0 }  ][fill={rgb, 255:red, 0; green, 0; blue, 0 }  ][line width=0.75]      (0, 0) circle [x radius= 2.68, y radius= 2.68]   ;
\draw [shift={(194.43,126.52)}, rotate = 90] [fill={rgb, 255:red, 0; green, 0; blue, 0 }  ][line width=0.08]  [draw opacity=0] (8.93,-4.29) -- (0,0) -- (8.93,4.29) -- (5.93,0) -- cycle    ;
\draw [shift={(194.43,201.07)}, rotate = 270] [color={rgb, 255:red, 0; green, 0; blue, 0 }  ][fill={rgb, 255:red, 0; green, 0; blue, 0 }  ][line width=0.75]      (0, 0) circle [x radius= 2.68, y radius= 2.68]   ;
\draw [color={rgb, 255:red, 27; green, 172; blue, 102 }  ,draw opacity=1 ][line width=1.5]    (164.29,60.19) -- (164.29,148.79) -- (164.29,200.79) ;
\draw [color={rgb, 255:red, 27; green, 172; blue, 102 }  ,draw opacity=1 ]   (164.51,125.84) ;
\draw [shift={(164.51,125.84)}, rotate = 90] [fill={rgb, 255:red, 27; green, 172; blue, 102 }  ,fill opacity=1 ][line width=0.08]  [draw opacity=0] (10.72,-5.15) -- (0,0) -- (10.72,5.15) -- (7.12,0) -- cycle    ;
\draw [line width=0.75]    (53.48,201.24) -- (194.66,201.24) ;
\draw [shift={(194.66,201.24)}, rotate = 0] [color={rgb, 255:red, 0; green, 0; blue, 0 }  ][fill={rgb, 255:red, 0; green, 0; blue, 0 }  ][line width=0.75]      (0, 0) circle [x radius= 2.01, y radius= 2.01]   ;
\draw [shift={(53.48,201.24)}, rotate = 0] [color={rgb, 255:red, 0; green, 0; blue, 0 }  ][fill={rgb, 255:red, 0; green, 0; blue, 0 }  ][line width=0.75]      (0, 0) circle [x radius= 2.01, y radius= 2.01]   ;
\draw [line width=0.75]    (53.82,59.82) -- (195,59.82) ;
\draw [shift={(195,59.82)}, rotate = 0] [color={rgb, 255:red, 0; green, 0; blue, 0 }  ][fill={rgb, 255:red, 0; green, 0; blue, 0 }  ][line width=0.75]      (0, 0) circle [x radius= 2.01, y radius= 2.01]   ;
\draw [shift={(53.82,59.82)}, rotate = 0] [color={rgb, 255:red, 0; green, 0; blue, 0 }  ][fill={rgb, 255:red, 0; green, 0; blue, 0 }  ][line width=0.75]      (0, 0) circle [x radius= 2.01, y radius= 2.01]   ;
\draw  [color={rgb, 255:red, 251; green, 18; blue, 18 }  ,draw opacity=1 ][fill={rgb, 255:red, 251; green, 18; blue, 18 }  ,fill opacity=1 ] (161.18,180.6) .. controls (161.18,178.66) and (162.75,177.09) .. (164.69,177.09) .. controls (166.63,177.09) and (168.2,178.66) .. (168.2,180.6) .. controls (168.2,182.54) and (166.63,184.11) .. (164.69,184.11) .. controls (162.75,184.11) and (161.18,182.54) .. (161.18,180.6) -- cycle ;

\draw (115.26,212.02) node [anchor=north west][inner sep=0.75pt]  [font=\Large,rotate=-359.81]  {$\beta $};
\draw (202.81,122.49) node [anchor=north west][inner sep=0.75pt]  [font=\Large]  {$\alpha $};
\draw (30.31,122.52) node [anchor=north west][inner sep=0.75pt]  [font=\Large]  {$\alpha $};
\draw (118.12,33.36) node [anchor=north west][inner sep=0.75pt]  [font=\Large,rotate=-359.81]  {$\beta $};
\draw (138.99,122.49) node [anchor=north west][inner sep=0.75pt]  [font=\Large]  {$\gamma $};
\draw (91.98,91.94) node [anchor=north west][inner sep=0.75pt]  [font=\Large]  {$\partial $};
\draw (136.52,80.62) node [anchor=north west][inner sep=0.75pt]  [font=\Large]  {$\delta $};
\draw (147.01,162.67) node [anchor=north west][inner sep=0.75pt]  [font=\Large,rotate=-359.81]  {$b$};

\end{tikzpicture}
    \end{minipage}
    \qquad
    \begin{minipage}{.55\textwidth}
    \input{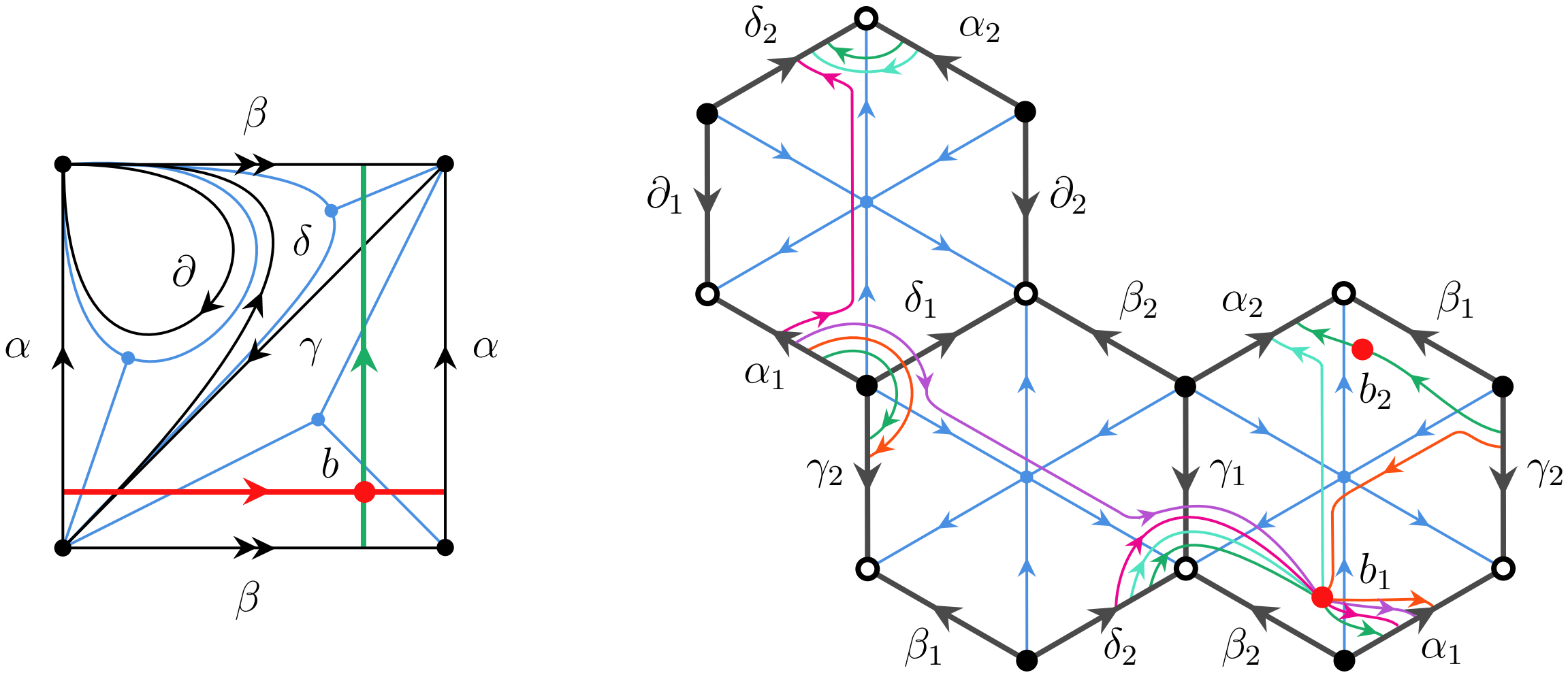}
    \end{minipage}
    \caption{Lift of the curve $\beta$. 
    }
    \label{fig:torus_beta_lift}
\end{figure}

We now pass from the lifted arcs to the corresponding matrix representations. In order to obtain well-defined products of the corresponding matrices, the two curves must be lifted from the same base point. We choose the base point so that the path corresponding to the edge $(2,2)$ is trivial (see Figure~\ref{fig:torus_beta_lift}). With this choice, the lifts of $\alpha$ and $\beta$ are represented by the matrices
\begin{align}
    &&
    \mathcal{P}_{\alpha}
    &=
    \begin{pmatrix}
        \gamma_1^{-1} \beta_2 &
        \beta_1 \delta_2^{-1} \beta_2 \\[0.9mm]
        \alpha_2^{-1} &
        \beta_1 \delta_2^{-1} \gamma_1 \alpha_2^{-1}
        + \gamma_2 \beta_1^{-1}
    \end{pmatrix},
    &
    \mathcal{P}_{\beta}
    &=
    \begin{pmatrix}
        \br{\mathcal{P}_{\beta}}_{11}
        &
        \beta_1
        \\[0.9mm]
        \beta_2^{-1} & 0
    \end{pmatrix},
    &&
\end{align}
where
\begin{align}
    \br{\mathcal{P}_{\beta}}_{11}
    &=
    \beta_2 \gamma_1^{-1} \alpha_2 \beta_2^{-1}
    + \alpha_1 \partial_1^{-1} \delta_2 \beta_2^{-1}
    - \gamma_2 \beta_1^{-1} \delta_2 \beta_2^{-1}
    + \gamma_2 \alpha_1^{-1}.
\end{align}

We now introduce the character functions associated with the lifted curves. {Since we now specialize to $\mathrm{GL}_2(\mathbb C)$-local systems, the partially abelianized local system on $\widehat S$ has an abelian structure group $\mathbb C^\times$. Thus the holonomies of the lifted curves, which we use below as coordinate functions, commute.}
The trace functions provide the coordinate functions associated with the curves, while their determinants keep track of the corresponding $\GL_2\br{\mathbb{C}}$-data. We define
\begin{gather}
    \begin{aligned}
    x := T_{\alpha}
    &=
    \tr\br{\mathcal{P}_{\alpha}}
    =
    \beta_2 \gamma_1^{-1}
    + \gamma_2 \beta_1^{-1}
    + \beta_1 \gamma_1 \alpha_2^{-1} \delta_2^{-1},
    &&&
    d_x := D_{\alpha}
    &=
    \det\br{\mathcal{P}_{\alpha}}
    =
    \beta_2 \gamma_2 \beta_1^{-1} \gamma_1^{-1},
    \end{aligned}
    \\[2mm]
    \begin{aligned}
    y := T_{\beta}
    &=
    \tr\br{\mathcal{P}_{\beta}}
    =
    \gamma_2 \alpha_1^{-1}
    + \alpha_1 \delta_2 \beta_2^{-1} \partial_1^{-1}
    + \alpha_2 \gamma_1^{-1}
    - \gamma_2 \delta_2 \beta_1^{-1} \beta_2^{-1},
    &&&
    d_y := D_{\beta}
    &=
    \det\br{\mathcal{P}_{\beta}}
    =
    -\beta_1 \beta_2^{-1}.
    \end{aligned}
\end{gather}
Here, the hexagon relations \eqref{eq:torus_6gon} have been used to simplify the expressions.

The third trace coordinate is obtained from the product of the two basic curves. Let
\begin{align}
    \gamma 
    := \br{\alpha \, \beta}^{-1},
\end{align}
so that $\alpha \beta \gamma = 1$. Since the curves $\alpha$ and $\beta$ are lifted from the same base point, their product is represented~by
\begin{equation}
    \mathcal{P}_{\alpha \beta} = \mathcal{P}_{\alpha} \mathcal{P}_{\beta}.
\end{equation}
The corresponding character function $z := T_{\gamma} = \tr\br{\br{\mathcal{P}_{\alpha \beta}}^{-1}}$ is
\begin{align}
    z 
    &= 
    \br{d_x \, d_y}^{-1}
    \br{
        \beta_2 \gamma_2 \br{\alpha_1 \gamma_1}^{-1}
        + \alpha_2 \beta_2 \gamma_1^{-2}
        + \beta_1 \alpha_2^{-1}
        + \alpha_1 \delta_2 \br{\gamma_1 \partial_1}^{-1}
        - \gamma_2 \delta_2 \br{\beta_1 \gamma_1}^{-1}
        + \beta_1 \delta_2^{-1}
    }.
\end{align}
The use of the inverse in the definition of $z$ is consistent with the relation $\alpha\beta\gamma=1$ and will be particularly convenient when comparing the resulting cubic relation with the Markov cubic.

The induced Poisson brackets between the character functions are given by
\begin{gather}
    \begin{aligned}
    \pbr{x,y}
    &= -d_x d_y \, z,
    &&&
    \pbr{x,z}
    &= d_y^{-1} \, y,
    &&&
    \pbr{y,z}
    &= -d_x^{-1} \, x,
    \end{aligned}
    \\[2mm]
    \label{eq:br_torus}
    \begin{aligned}
    \pbr{x,d_y}
    &= -d_y \, x,
    &&&
    \pbr{y,d_x}
    &= d_x \, y,
    &&&
    \pbr{z,d_x}
    &= -d_x \, z,
    &&&
    \pbr{z,d_y}
    &= d_y \, z,
    \end{aligned}
    \\[2mm]
    \begin{aligned}
    \pbr{d_x,d_y}
    &= -2\,d_x\,d_y.
    \end{aligned}
\end{gather}
The remaining brackets are $\{x,d_x\}=\{y,d_y\}=0$. Thus, the geometry of the triangulated surface and its double covering produces a closed Poisson algebra on the trace and determinant functions. In particular, the three trace coordinates $x$, $y$, and $z$, together with the determinant variables $d_x$ and $d_y$, form the coordinate system in which the Markov-type cubic relation will be realized below (see Proposition \ref{thm:Markov_GL2}).

\subsection{Four-punctured sphere}
\label{sec:sphere}

We next consider the four-punctured sphere $S = \Sigma_{0,4}$. This example is slightly more involved than the one-holed torus because the curves intersect the network more frequently than in the one-holed torus case. To simplify their lifts, we first decompose them into elementary segments and then lift these segments to the double covering. This decomposition allows us to treat the longer curves as products of elementary matrix representatives. We describe this decomposition below.

\begin{figure}
    \centering
    \scalebox{0.9}{\input{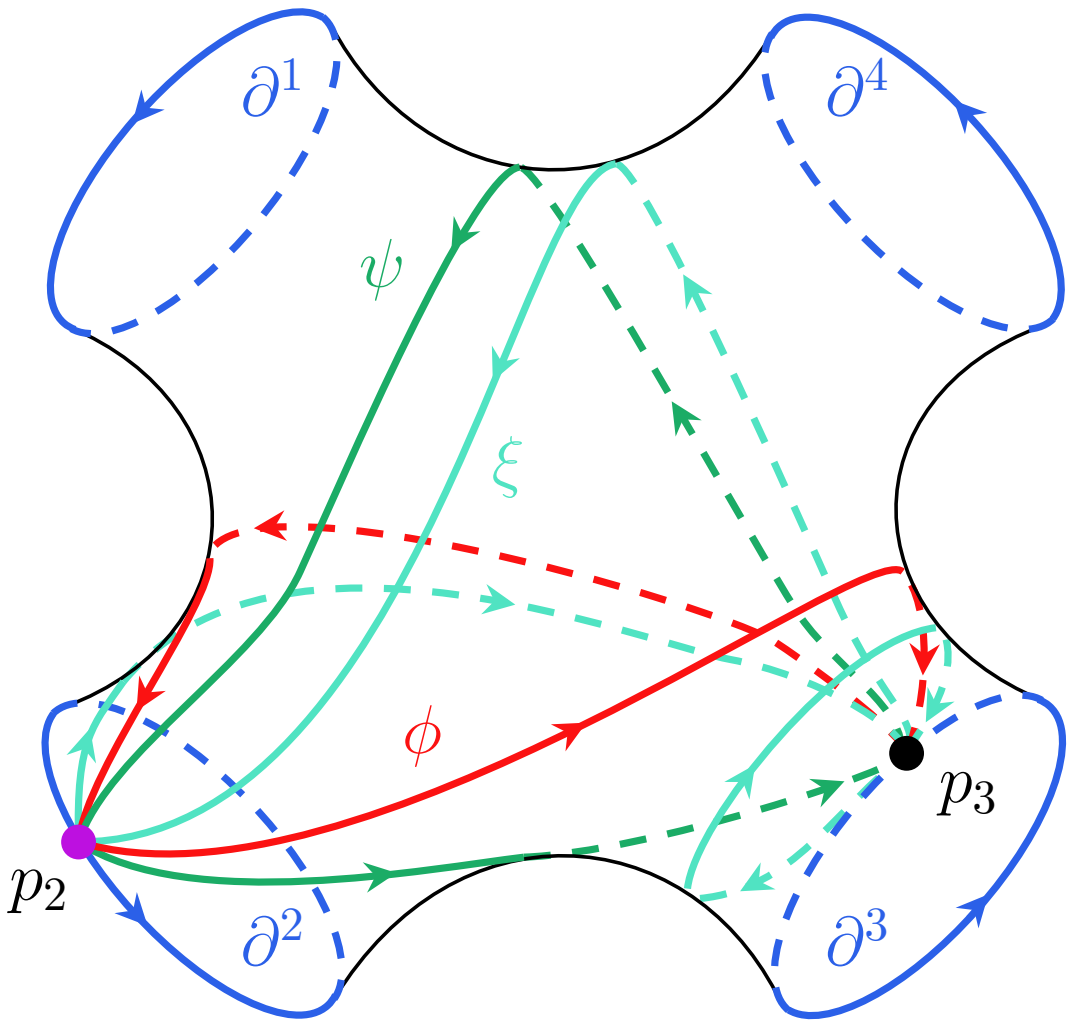}}
    \caption{System of curves on $\Sigma_{0,4}$.}
    \label{fig:sphere_tr}
\end{figure}

\begin{figure}
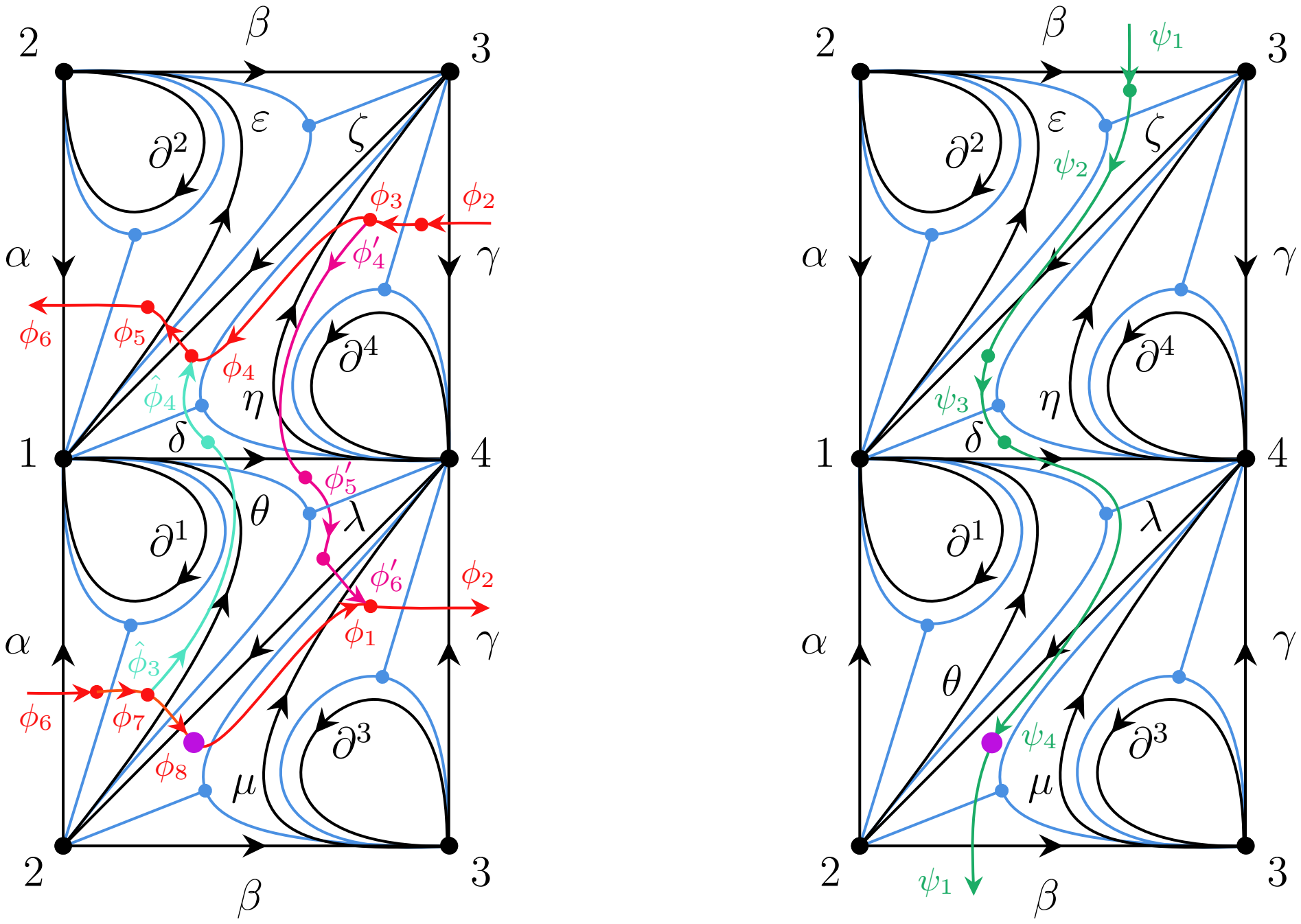

    \qquad
    \begin{minipage}{.35\textwidth}
    \centering
    \scalebox{1.}{\input{pictures/sphere_0.tex}}
    \end{minipage}
    \hspace{2cm}
    \begin{minipage}{.35\textwidth}
    \scalebox{1.}{\input{pictures/sphere_00.tex}}
    \end{minipage}
    \caption{A triangulation of $\Sigma_{0,4}$ and elementary segments.}
    \label{fig:sphere_tr2}
\end{figure}

Let $\phi$ and $\psi$ be the horizontal and vertical curves surrounding the pairs of boundary components $(\partial^1, \partial^4)$ and $(\partial^1, \partial^2)$, respectively. We also consider a diagonal curve $\xi$ surrounding the boundary components $(\partial^1,\partial^3)$. 
These three curves provide the basic non-boundary trace coordinates used in the description of the character variety. The system of curves and the chosen triangulation are shown in Figures~\ref{fig:sphere_tr}--\ref{fig:sphere_tr2}. {The big purple point in these figures~ represents the marked point on the boundary component $\partial^2$ shifted to the interior part of the~surface.}

The horizontal curve $\phi$ is represented as a product of eight elementary segments $\phi_i$, $i=1,\ldots,8$, as shown in Figure~\ref{fig:sphere_tr}. Similarly, the vertical curve $\psi$ is decomposed into four elementary segments $\psi_i$, $i=1,\ldots,4$. Thus,
\begin{align}
    \phi
    &=
    \phi_8 \, \phi_7 \, \phi_6 \, \phi_5 \,
    \phi_4 \, \phi_3 \, \phi_2 \, \phi_1,
    &
    \psi
    &=
    \psi_4 \, \psi_3 \, \psi_2 \, \psi_1
    .
\end{align}
The curves surrounding the boundary components $\partial^i$, $i = 1, 2, 3, 4$, can be expressed in terms of the elementary segments as follows:
\begin{align}
    \partial^1
    &=
    \phi_8 \, 
    \hat{\phi}_3^{-1} \, \hat \phi_4^{-1}
    \, \phi_5^{-1} \,
    \, \phi_6^{-1} \, \phi_7^{-1} \, 
    \phi_8^{-1},
    &
    \partial^2
    &= \phi_8 \, \phi_7 \, \phi_6 \, \phi_5 \, \hat \phi_4 \, \hat \phi_3 \, \phi_8^{-1} \, \psi_4 \, \psi_3 \, \psi_2 \, \psi_1
    ,
    \\[2mm]
    \partial^3
    &= \psi_1^{-1} \, \psi_2^{-1} \, \psi_3^{-1} \, \psi_4^{-1} \, \phi_1^{-1} \, \phi_6' \, \phi_5' \, \phi_4' \, \phi_3 \, \phi_2 \, \phi_1
    ,
    &
    \partial^4
    &=
    \phi_1^{-1} \, \phi_2^{-1} \, \phi_3^{-1} \,
    \phi_4'{}^{-1} \,
    \phi_5'{}^{-1} \, \phi_6'{}^{-1} \, \phi_1
    .
\end{align}

Note that the elementary segments satisfy the relation
\begin{align}
    \phi_8 \hat{\phi}_3^{-1} \hat{\phi}_4^{-1}
    \phi_4 (\phi_4')^{-1} (\phi_5')^{-1}
    (\phi_6')^{-1} \phi_1
    &=
    -1.
\end{align}
Consequently, the relations between the curves and the boundary components take the form
\begin{align}
    \phi
    &= - (\partial^4 \, \partial^1)^{-1}
    = - \partial^2 \, \partial^3,
    &
    \psi
    &= \partial^1 \, \partial^2
    = (\partial^3 \, \partial^4)^{-1},
    &
    \xi
    &= - (\partial^3 \, \partial^1)^{-1},
\end{align}
while the boundary components satisfy the monodromy relation
\begin{align}
    \label{eq:mon}
    \partial^1 \, \partial^2 \, \partial^3 \, \partial^4
    &=
    1.
\end{align}
These relations will be useful in two ways: they reduce the number of independent variables and provide the determinant relations among the character functions associated with the curves and the boundary components.

\subsubsection{Double brackets on the surface}\label{sec:double-brackets-on-surface}

The curves $\psi$ and $\phi$ intersect in two points, which we denote by $p$~and~$q$. Their local intersection signs are opposite.

Cut both curves at the boundary points $p_2$ and $p_3$ and write
\[
\phi=\phi_2\phi_1,
\qquad
\psi=\psi_2\psi_1,
\]
where the first segments are going from $p_2$ to $p_3$ and the second ones are going from $p_3$ to $p_2$.

Using Proposition~1 and Remark~4 of \cite{gekhtman2026double}, one of the intersection points may be moved to a decoration curve. We can therefore compute the two local contributions by the rules~\eqref{eq:dpbr1}--\eqref{eq:dpbr2_d}. 
\begin{align}
\dpbr{\phi_1,\psi_1}&=-\tfrac12(\psi_1\otimes\phi_1+\phi_1\otimes\psi_1),\\
\dpbr{\phi_1,\psi_2}&=\tfrac12(\psi_2\phi_1\otimes 1-1\otimes\phi_1\psi_2),\\
\dpbr{\phi_2,\psi_1}&=\tfrac12(\psi_1\phi_2\otimes 1+1\otimes\phi_2\psi_1),\\
\dpbr{\phi_2,\psi_2}&=\tfrac12(\psi_2\otimes\phi_2-\phi_2\otimes\psi_2).    
\end{align}
The double Leibniz rule provides the full double bracket 
\[
\dpbr{\phi,\psi}=-\tfrac12(\psi\otimes\phi+\phi\otimes\psi)+\tfrac12(\psi\phi\otimes 1-1\otimes\phi\psi)+\psi_2\phi_1\otimes\phi_2\psi_1.
\]

After applying the multiplication map $\mu$, we obtain in the cyclic space,
\[
\bigl[\mu\dpbr{\phi,\psi}\bigr]
=
-[\psi\phi]+[\psi_2\phi_1\phi_2\psi_1]=[\psi'\phi']-[\psi\phi],
\]
where
\[
\phi'=\phi_1\phi_2,
\qquad
\psi'=\psi_1\psi_2.
\]
Consequently,
\[
\{T_\phi,T_\psi\}=T_{\psi'\phi'}-T_{\psi\phi}.
\]

The same argument applies to the pairs $(\phi,\xi)$ and $(\xi,\psi)$. The corresponding expressions will be written below in the Fricke coordinates.

\subsubsection{Double brackets on the covering}

\begin{figure}
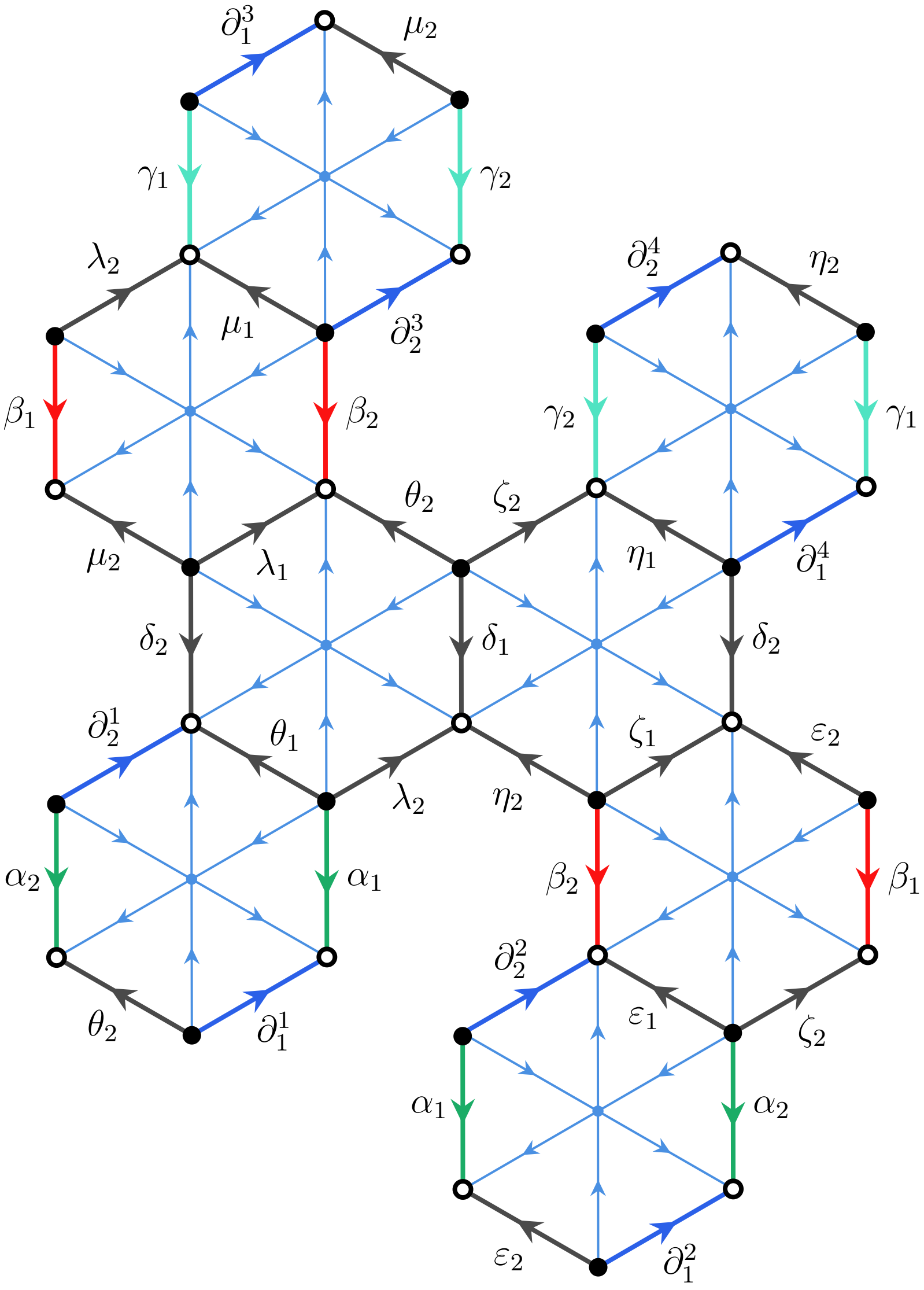

    \centering
    \include{pictures/sphere_1}
    \caption{Double covering of the triangulated surface $S$.}
    \label{fig:sphere_cov}
\end{figure}

Let $\widehat S$ be the corresponding double covering of the four-punctured sphere~$S$. The covering of the triangulated surface is shown in Figure~\ref{fig:sphere_cov}.

The covering introduces a collection of arcs which serve as the building blocks for the lifted curves. More precisely, we obtain the system of arcs $\partial_i$, $\alpha_i$, $\beta_i$, $\gamma_i$, $\delta_i$, $\varepsilon_i$, $\lambda_i$, $\mu_i$, $\theta_i$, $\zeta_i$, $i = 1, 2$. These arcs satisfy the following hexagon relations:
\begin{gather}
    \label{eq:sphere_6gon}
    \begin{aligned}
    {\partial_1^3} \, \mu_2^{-1} \, \gamma_2 \, 
    \br{\partial_2^3}^{-1} \, \mu_1 \, \gamma_1^{-1}
    &= 1,
    &&&&&
    \lambda_2 \, \mu_1^{-1} \, \beta_2 \, 
    \lambda_1^{-1} \, \mu_2 \, \beta_1^{-1}
    &= 1,
    &&&&&
    \lambda_1 \, \theta_2^{-1} \, \delta_1 \, 
    \lambda_2^{-1} \, \theta_1 \, \delta_2^{-1}
    &= 1,
    \end{aligned}
    \\[2mm]
    \begin{aligned}
    \partial_2^1 \, \theta_1^{-1} \, \alpha_1 \, 
    \br{\partial_1^1}^{-1} \, \theta_2 \, \alpha_2^{-1}
    &= 1,
    &&&&&
    {\partial_2^4} \, \eta_2^{-1} \, \gamma_1 \, 
    \br{\partial_1^4}^{-1} \, \eta_1 \, \gamma_2^{-1}
    &= 1,
    &&&&&
    \zeta_2 \, \eta_1^{-1} \, \delta_2 \, 
    \zeta_1^{-1} \, \eta_2 \, \delta_1^{-1}
    &= 1,
    \end{aligned}
    \\[2mm]
    \begin{aligned}
    \zeta_1 \, \varepsilon_2^{-1} \, \beta_1 \, 
    \zeta_2^{-1} \, \varepsilon_1 \, \beta_2^{-1}
    &= 1,
    &&&&&
    \partial_2^2 \, \varepsilon_1^{-1} \, \alpha_2 \, 
    \br{\partial_1^2}^{-1} \, \varepsilon_2 \, \alpha_1^{-1}
    &= 1.
    \end{aligned}
\end{gather}

As in the case of the one-holed torus, the double brackets between the arcs on $\widehat S$ can be computed using the rules \eqref{eq:dpbr1}--\eqref{eq:dpbr2_d}. In particular, the non-trivial double brackets between the lifts of each boundary component~are
\begin{align}
    \dpbr{\partial^1_1,\partial^1_2}
    &=
    \tfrac12\partial^1_2 \otimes \partial^1_1
    - \tfrac12\partial^1_1 \otimes \partial^1_2,
    &
    \dpbr{\partial^2_1,\partial^2_2}
    &=
    \tfrac12\partial^2_2 \otimes \partial^2_1
    - \tfrac12\partial^2_1 \otimes \partial^2_2,
    \\[2mm]
    {\dpbr{\partial^3_1,\partial^3_2}}
    &=
    \tfrac12\partial^3_1 \otimes \partial^3_2
    - \tfrac12\partial^3_2 \otimes \partial^3_1,
    &
    \dpbr{\partial^4_1,\partial^4_2}
    &=
    \tfrac12\partial^4_2 \otimes \partial^4_1
    - \tfrac12\partial^4_1 \otimes \partial^4_2.
\end{align}
The remaining non-zero double brackets are listed in Appendix~\ref{app:sphere_br}.

\subsubsection{Brackets on the character variety}

We now translate the lifted arcs into matrix representatives. Using the decompositions of the curves $\psi$, $\phi$, and the boundary components $\partial^i$, $i = 1, 2, 3, 4$, into elementary segments, we obtain their lifts. The advantage of working with elementary segments is that each segment is represented by a relatively simple $2\times2$ matrix, while the matrix of a complete curve is obtained by multiplying the corresponding elementary matrices.

For the elementary segments of $\psi$, we have
\begin{align}
    \mathcal{P}_{\psi_1}
    &=
    \begin{pmatrix}
        i \, \beta_1 & 0
        \\[0.9mm]
        -i\mu_1^{-1} \, \lambda_2 & -i \, \beta_2^{-1} 
    \end{pmatrix}
    ,
    &
    \mathcal{P}_{\psi_2}
    &=
    \begin{pmatrix}
        - i \, \zeta_2^{-1} & 
        i \varepsilon_1^{-1} \, \beta_2
        \\[0.9mm]
        0 & i \, \zeta_1
    \end{pmatrix},
    &
    \mathcal{P}_{\psi_3}
    &=
    \begin{pmatrix}
        1 & 0
        \\[0.9mm]
        \zeta_1 \, \eta_2^{-1} \, \delta_1 & 1
    \end{pmatrix},
    \\[2mm]
    &&
    \mathcal{P}_{\psi_4}
    &=
    \begin{pmatrix}
        \lambda_2^{-1} \, \delta_1  & 
        \theta_1^{-1}
        \\[0.9mm]
        0 & \lambda_1 \, \delta_2^{-1}
    \end{pmatrix}
    ,
\end{align}
while the elementary segments of $\phi$ are lifted as 
\begin{gather}
    \begin{aligned}
    \mathcal{P}_{\phi_1}
    &=
    \begin{pmatrix}
        i \, \lambda_2 & i \, \mu_1 \, \beta_2^{-1}
        \\[0.9mm]
        0 & -i \, \lambda_1^{-1}
    \end{pmatrix},
    &&&&&
    \mathcal{P}_{\phi_2}
    &=
    \begin{pmatrix}
        1 & -\mu_1 \, {\br{\partial^3_2}^{-1}} \, \gamma_2
        \\[0.9mm]
        0 & 1
    \end{pmatrix},
    &&&&&
    \mathcal{P}_{\phi_3}
    &=
    \begin{pmatrix}
        -i \, \gamma_1^{-1} & 0
        \\[0.9mm]
        -i \, \eta_1 \, {\br{\partial^4_1}^{-1}} & i \, \gamma_2
    \end{pmatrix},
    \end{aligned}
    \\[2mm]
    \begin{aligned}
    \mathcal{P}_{\phi_4}
    &=
    \begin{pmatrix}
        i \, \zeta_1 & 0
        \\[0.9mm]
        -i \, \delta_1^{-1} \, \eta_2 & -i \, \zeta_2^{-1}
    \end{pmatrix},
    &&&&&
    \mathcal{P}_{\phi_5}
    &=
    \begin{pmatrix}
        1 & -\zeta_1 \, \beta_2^{-1} \, \varepsilon_1
        \\[0.9mm]
        0 & 1
    \end{pmatrix},
    &&&&&
    \mathcal{P}_{\phi_6}
    &=
    \begin{pmatrix}
        1 & -\varepsilon_2 \, \br{\partial^2_1}^{-1} \, \alpha_2
        \\[0.9mm]
        0 & 1
    \end{pmatrix},
    \end{aligned}
    \\[2mm]
    \begin{aligned}
    \mathcal{P}_{\phi_7}
    &=
    \begin{pmatrix}
        -i \, \alpha_1^{-1} & 0
        \\[0.9mm]
        -i \, \theta_2 \, \br{\partial^1_1}^{-1} & i \, \alpha_2
    \end{pmatrix},
    &&&&&
    \mathcal{P}_{\phi_8}
    &=
    \begin{pmatrix}
        1 & 0
        \\[0.9mm]
        \lambda_2 \, \delta_1^{-1} \, \theta_2 & 1
    \end{pmatrix}.
    \end{aligned}
\end{gather}
The additional segments $\phi_4'$, $\phi_5'$, $\phi_6'$ and $\hat{\phi}_3$, $\hat{\phi}_4$ are represented by the following matrices
\begin{gather}
    \begin{aligned}
    \mathcal{P}_{\phi_4'}
    &=
    \begin{pmatrix}
        i \, \eta_2 & i \, \zeta_2^{-1} \, \delta_1
        \\[0.9mm]
        0 & -i \, \eta_1^{-1}
    \end{pmatrix},
    &&&&&
    \mathcal{P}_{\phi_5'}
    &=
    \begin{pmatrix}
        1 & -\lambda_1 \, \theta_2^{-1} \, \delta_1
        \\[0.9mm]
        0 & 1
    \end{pmatrix},
    &&&&&
    \mathcal{P}_{\phi_6'}
    &=
    \begin{pmatrix}
        1 & -\mu_2 \, \beta_1^{-1} \, \lambda_2
        \\[0.9mm]
        0 & 1
    \end{pmatrix}
    ;
    \end{aligned}
    \\[2mm]
    \begin{aligned}
    \mathcal{P}_{\hat{\phi}_3}
    &=
    \begin{pmatrix}
        i \, \theta_1 & i \, \lambda_1^{-1} \, \delta_2
        \\[0.9mm]
        0 & -i \, \theta_2^{-1}
    \end{pmatrix},
    &&&&&
    \mathcal{P}_{\hat{\phi}_4}
    &=
    \begin{pmatrix}
        1 & -\delta_2 \, \eta_1^{-1} \, \zeta_2
        \\[0.9mm]
        0 & 1
    \end{pmatrix}.
    \end{aligned}
\end{gather}
Note that there is a relation between the transport matrices $\mathcal{P}_{\hat \phi_3}$, $\mathcal{P}_{\phi_8}$, and $\mathcal{P}_{\psi_4}$ given by
\begin{align}
    \mathcal{P}_{\hat \phi_3} \, \mathcal{P}_{\phi_8^{-1}}
    \, \mathcal{P}_{\psi_4}
    &= i \, \sigma_1,
\end{align}
where $\sigma_1$ stands for the Pauli matrix. The matrix $\sigma_1$ corresponds to the covering involution.

We now define the character functions associated with the curves $\psi$, $\phi$, and $\xi$. These functions take values in a commutative algebra. We set
\begin{align}
    \label{eq:charsphere}
    \begin{aligned}
    x_1
    &:= \tr\br{\mathcal{P}_\psi},
    &
    x_2
    &:= -\tr\br{\mathcal{P}_\phi},
    &
    x_3
    &:= -\tr\br{\mathcal{P}_\xi^{-1}},\\
    d_{x_1}
    &:= \det\br{\mathcal{P}_\psi},
    &
    d_{x_2}
    &:= \det\br{\mathcal{P}_\phi},
    & d_{x_3}
    &:=\det\br{\mathcal P_\xi^{-1}}.
    &&
    \\[2mm]
    k_i
    &:= \tr\br{\mathcal{P}_{\partial^i}},
    &
    d_i
    &:= \det\br{\mathcal{P}_{\partial^i}},
    &
    i &= 1,2,3,4.
    \end{aligned}
\end{align}
Thus, $x_1,x_2,x_3$ are the trace coordinates associated with the three distinguished curves, whereas $k_i$ and $d_i$ encode the boundary monodromies and their determinants.

The determinants of the curve matrices are related to those of the boundary matrices as follows:
\begin{align}
    d_{x_1}^{-1}
    &= d_3 \, d_4
    = (d_1 \, d_2)^{-1},
    &
    d_{x_2}
    &= (d_1 \, d_4)^{-1}
    = d_2 \, d_3,
    &
    d_{x_3}^{-1}
    &= (d_1 \, d_3)^{-1}.
\end{align}
In addition, the monodromy relation \eqref{eq:mon} implies
\begin{align}
    d_2 = (d_1 \, d_3 \, d_4)^{-1}.
\end{align}
These identities show explicitly that the determinant coordinates of the non-boundary curves are not independent of the boundary determinants.

The induced Poisson brackets between the character functions
$x_1$, $x_2$, and $x_3$ are
\begin{align}
    \pbr{x_1,x_2}
    &=
    -x_1 x_2
    -2d_2 \, x_3
    +d_2 k_1 k_3
    +d_4^{-1} k_2 k_4,
    \\[1mm]
    \pbr{x_2,x_3}
    &=
    -x_2 x_3
    -2d_3 \, x_1
    +d_3 k_1 k_2
    +d_4^{-1} k_3 k_4,
    \\[1mm]
    \pbr{x_3,x_1}
    &=
    -x_3 x_1
    -2d_1 \, x_2
    +d_1 k_2 k_3
    +d_4^{-1} k_1 k_4.
\end{align}
The brackets are quadratic in the trace coordinates, with additional terms determined by the boundary trace and determinant data. This is the characteristic Poisson structure underlying the Fricke cubic.

Equivalently, these brackets can be written in the following compact form
\begin{align}
    \label{eq:br_sphere}
    &&
        \pbr{x_i,x_j}
        &=
        -x_i \, x_j
        -2d_j \, x_l
        +d_j \, k_i \, k_l
        +d_4^{-1} \, k_j \, k_4,
        &
        (i, j, l)
        &= (1,2,3)\text{ mod a cyclic permutation}.
    &&
\end{align}

These formulas agree with the direct computation on the surface in Subsection~\ref{sec:double-brackets-on-surface}. Indeed, the two intersection points give the two reroutings of the corresponding curves. For example, using the representatives which define $x_1$ and $x_2$, we obtain
\[
\{x_1,x_2\}=\{T_\psi,-T_\phi\}=\{T_\phi,T_\psi\}=T_{\psi'\phi'}-T_{\psi\phi}.
\]
Using the relations~\eqref{eq:mon} between $\psi,\phi,\xi$ and the boundary curves, together with the $2\times2$ trace identity, this difference becomes
\[
\{x_1,x_2\}=-x_1x_2-2d_2x_3+d_2k_1k_3+d_4^{-1}k_2k_4.
\]
The other two formulas are obtained in the same way by cyclic permutation of the three curves.

The resulting Poisson algebra will be used below to identify the Fricke cubic as a Casimir function. {Moreover, the coordinates \eqref{eq:charsphere} satisfy the Fricke relation \eqref{eq:gl2-fricke-polynomial-new-notation} (see Section \ref{sec:cubics_fricke}).}

\section{Cubic relations}
\label{sec:cubics}
We now identify the algebraic relations satisfied by the trace and determinant coordinates computed~in~Section~\ref{sec:non-commutative-A-coordinates}. In both complexity-one cases, the defining cubic is also a Casimir for the corresponding Poisson~bracket.

\subsection{One-holed torus and the Markov cubic}
\label{sec:cubics_markov}

We first consider the one-holed torus $\Sigma_{1,1}$. Let $A$ and $B$ be the holonomies associated with the pair of generators $\alpha$, $\beta$ of its fundamental group. The boundary holonomy is then represented by the group commutator $\lbr{A,B}$. It is convenient, however, to introduce the matrix $C=(AB)^{-1}$, so that the three matrices satisfy
\begin{align}
    A\, B \, C
    &= \mathbb{I}.
\end{align}
The corresponding trace coordinates are related by a single cubic equation, which generalizes the classical Markov cubic from $\mathrm{SL}_2(\mathbb{C})$ to $\GL_2(\mathbb{C})$.

Suppose that all matrices belong to $\GL_2\br{\CC}$. Then, one can express the trace of the group commutator $K := \lbr{A, B} = A \, B \, A^{-1} B^{-1}$ via the following variables
\begin{align}
    \label{eq:varsGL}
    &&
    x 
    &:= \tr\br{A},
    &
    y
    &:= \tr\br{B},
    &
    z
    &:= \tr\br{C},
    &
    d_x
    &:= \det \br{A},
    &
    d_y
    &:= \det\br{B}
    .
    &&
\end{align}
The traces $x$, $y$, $z$, together with the determinant parameters $d_x$, $d_y$, determine the trace of the commutator through the following Markov-type relation.

\begin{prop}\label{thm:Markov_GL2}
Let $A$, $B \in \GL_2\br{\CC}$, $C = \br{A \, B}^{-1}$, and $k := \tr\br{\lbr{A, \, B}}$. Then the trace and determinant functions satisfy the Laurent polynomial relation
\begin{align}
    \label{eq:Markov_GL2}
    0&= d_x^{-1} \, x^2
    + d_y^{-1} \, y^2
    + d_x d_y \, z^2
    - x \, y \, z 
    - k - 2
    .
\end{align}
The Laurent coordinate ring of the $\GL_2\br{\mathbb{C}}$ character variety is given by
\begin{align}
  \mathbb C[\mathcal X_{\GL_2}(\Sigma_{1,1})]
  \cong{}&
  \mathbb C[x,y,z,
             d_x^{\pm1},d_y^{\pm1}],
\end{align}
while a relative character variety $\mathcal X^{k}_{\GL_2}(\Sigma_{1,1})$ with fixed $k$ is defined by the relation among the chosen generators:
\begin{align}
  \mathbb C[\mathcal X^{k}_{\GL_2}(\Sigma_{1,1})]
  \cong{}&
  \mathbb C[x,y,z,
             d_x^{\pm1},d_y^{\pm1}] / (M_{\GL_2}),
\end{align}
where $M_{\GL_2}$ stands for the right-hand side of the relation \eqref{eq:Markov_GL2}.
\end{prop}

\begin{proof}
In order to prove the proposition, we use Lemma \ref{thm:GL2_id}.

First of all, note that $\tr\br{A \, B \, A^{-1} B^{-1}} = \tr\br{\br{A \, B \, A^{-1}} \, B^{-1}}$. Then, \eqref{eq:trxinvy} gives us
\begin{align}
    \tr\br{\br{A \, B \, A^{-1}} \, B^{-1}}
    &= - \det\br{B}^{-1} \tr\br{A\,B\,A^{-1} \, B}
    + \det\br{B}^{-1} \tr\br{A\,B\,A^{-1}} \, \tr\br{B}
    \\[1mm]
    &= - \det\br{B}^{-1} 
    \tr\br{\br{A \, B} \, \br{A^{-1} B}}
    + \det\br{B}^{-1} 
    \tr\br{B}^2
    .
\end{align}
Now, let us compute $\tr\br{\br{A \, B} \, \br{A^{-1} B}} = \tr\br{\br{A^{-1} B} \, \br{A \, B}}$ by using \eqref{eq:trxy}:
\begin{align}
    \tr\br{\br{A^{-1} B} \, \br{A \, B}}
    &= - \det\br{A\,B} \, 
    \tr\br{A^{-1} B \, \br{A \, B}^{-1}}
    + \tr\br{A^{-1} B} \, \tr{A \, B}
    \\[1mm]
    &= - \det\br{A\,B} \, \tr\br{A^{-2}}
    + \tr\br{A^{-1} B} \, \tr\br{A \, B}
    .
\end{align}
Note that $\tr\br{A^{-2}}$ can be simplified thanks to \eqref{eq:trxinx} and \eqref{eq:trxx}:
\begin{align}
    \tr\br{A^{-2}}
    &= \det\br{A^2}^{-1} \tr\br{A^2}
    = \det\br{A^2}^{-1} \, \br{
    \tr\br{A}^2 - 2 \det\br{A}
    }
    = \det\br{A}^{-2}
    \tr\br{A}^2 - 2 \det\br{A}^{-1},
\end{align}
where we used $\det\br{A \, B} = \det\br{A} \, \det\br{B}$. 

Hence, we have the following chain of identities:
\begin{align}
    k&
    = \det\br{B}^{-1} \br{
    - \br{
    - \det\br{A\,B} \, {\tr\br{A^{-2}}}
    + \tr\br{A^{-1} B} \, \tr\br{A\,B}
    }
    + \tr\br{B}^2
    }
    \\[2mm]
    &
    = \det\br{B}^{-1} \left(
    \det\br{A\,B} \, {\br{
    \det\br{A}^{-2} \tr\br{A}^2
    - 2 \det\br{A}^{-1}
    }}
    \right.
    \\[1mm]
    &
    \qquad\qquad\qquad\qquad\,\,
    \left.
    - {\br{
    - \det\br{A}^{-1} \tr\br{B\,A}
    + \det\br{A}^{-1} \tr\br{A} \, \tr\br{B}
    }} \, \tr\br{A\,B}
    + \tr\br{B}^2
    \right)
    \\[2mm]
    &
    = \det\br{A}^{-1} \tr\br{A}^2
    - 2
    + \det\br{A}^{-1} \det\br{B}^{-1} \tr\br{A\,B}^2
    + \det\br{B}^{-1} \tr\br{B}^2
    \\[1mm]
    &
    \hspace{6.6cm}
    - \det\br{A}^{-1} \det\br{B}^{-1}
    \tr\br{A} \,\tr\br{B} \, \tr\br{A\,B}
    .
\end{align}
Recall that $C = \br{A \, B}^{-1}$, then 
\begin{align}
    z
    := \tr\br{C}
    = \tr\br{\br{A\,B}^{-1}}
    = \det\br{A \, B}^{-1} 
    \tr\br{A\,B}
    = \det\br{A}^{-1} \det\br{B}^{-1}
    \tr\br{C^{-1}}
\end{align}
and, therefore, $\tr\br{C^{-1}} = \det\br{A} \, \det\br{B} \, z$. Thus, by using the notation \eqref{eq:varsGL}, we have
\begin{align}
    k
    &= - 2 - x \, y \, z
    + d_x^{-1} x^2
    + d_y^{-1} y^2
    + d_x d_y \, z^2
    .
\end{align}

To obtain the coordinate-ring presentation, use the classical trace coordinates $X=\operatorname{tr}(A_0)$, $Y=\operatorname{tr}(B_0)$, and $Z=\operatorname{tr}(A_0B_0)$ for $A_0,B_0\in\mathrm{SL}_2(\mathbb C)$, which identify $\mathcal X_{\mathrm{SL}_2}(\Sigma_{1,1})$ with $\mathbb C^3$. Writing $A=uA_0$ and $B=vB_0$ gives $x=uX$, $y=vY$, $z=Z/(uv)$, $d_x=u^2$, and $d_y=v^2$. By \cite[Theorem~2.4]{FlorentinoLawton2012}, the $\mathrm{GL}_2$ character variety is the quotient of $\mathbb C^3\times(\mathbb C^\times)^2$ by the two independent sign changes of the square roots. In the coordinates $x,y,z,u,v$, these transformations fix $x,y,z$ and change the signs of $u,v$. Their invariant ring is therefore $\mathbb C[x,y,z,u^{\pm2},v^{\pm2}]$, which gives the stated presentation. Fixing the boundary trace imposes the single relation $M_{\mathrm{GL}_2}=0$.
\end{proof}

The classical Markov cubic is recovered by restricting from $\GL_2(\mathbb{C})$ to $\SL_2(\mathbb{C})$. In this case, both determinant parameters are equal to one.
\begin{corl}
\label{thm:markov_sl2}
The $\SL_2(\mathbb{C})$ Markov cubic can be obtained from \eqref{eq:Markov_GL2} by setting $d_x = d_y = 1$.
\end{corl}

The bracket can be simplified by separating the determinant variables from the normalized trace variables. Denote the boundary trace function by
\[
\kappa=d_x^{-1}x^2+d_y^{-1}y^2+d_xd_yz^2-xyz-2.
\]

\begin{prop}\label{prop:torus-poisson-splitting}
On the finite \'{e}tale cover of $\mathcal X_{\mathrm{GL}_2}(\Sigma_{1,1})$ obtained by adjoining $u,v$ with $u^2=d_x$ and $v^2=d_y$, set
\[
X=\frac{x}{u},\qquad Y=\frac{y}{v},\qquad Z=uvz.
\]
The Poisson bracket is given by
\[
\{X,Y\}=\frac{XY}{2}-Z,\qquad \{Y,Z\}=\frac{YZ}{2}-X,\qquad \{Z,X\}=\frac{ZX}{2}-Y,
\]
\[
\{u,v\}=-\frac{uv}{2},\qquad \{X,u\}=\{X,v\}=\{Y,u\}=\{Y,v\}=\{Z,u\}=\{Z,v\}=0.
\]
Thus the cover is the Poisson product of $\mathcal X_{\mathrm{SL}_2}(\Sigma_{1,1})$ with its Markov bracket and the symplectic torus $(\mathbb C^\times)^2$. The original $\mathrm{GL}_2(\mathbb C)$ character variety is the quotient by the free Poisson action
\[
(X,Y,Z,u,v)\longmapsto(\varepsilon X,\eta Y,\varepsilon\eta Z,\varepsilon u,\eta v),\qquad \varepsilon,\eta\in\{\pm1\}.
\]
\end{prop}

\begin{proof}
Equation~\eqref{eq:br_torus} gives $4uv\{u,v\}=\{d_x,d_y\}=-2u^2v^2$. Applying the Leibniz rule to the normalized variables yields, for example,
\[
\{X,Y\}=-uvz+\frac{xy}{2uv}=\frac{XY}{2}-Z.
\]
The remaining brackets follow in the same way. Since $u$ and $v$ are invertible, the covering has degree four and is \'{e}tale. Its covering transformations are the displayed sign changes, which preserve all brackets. The quotient recovers $x=uX$, $y=vY$, $z=\frac{Z}{uv}$, $d_x=u^2$, and $d_y=v^2$.
\end{proof}

This decomposition determines all regular Casimirs and all complex symplectic leaves. The center of the Markov factor is classical (cf.~\cite[Example~3.4 and Corollary~3.5]{MolevRagoucy2008}). We include a direct argument below.

\begin{corl}\label{cor:torus-poisson-center-leaves}
The Poisson center of $\mathbb C[\mathcal X_{\GL_2}(\Sigma_{1,1})]$ is $Z_{\mathrm{Pois}}(\mathbb C[\mathcal X_{\GL_2}(\Sigma_{1,1})])=\mathbb C[\kappa]$. The Poisson structure has rank four outside
\[
C_{-2}:=\{x=y=z=0\}\subset \kappa^{-1}(-2),\qquad C_2:=\{x^2=4d_x,\ y^2=4d_y,\ xyz=8\}\subset \kappa^{-1}(2),
\]
and rank two on these two tori. If $k\ne\pm2$, the relative character variety $\kappa^{-1}(k)$ is one four-dimensional complex symplectic leaf. The fiber $\kappa^{-1}(-2)$ has exactly two symplectic leaves: the two-dimensional torus $C_{-2}$ and its four-dimensional complement. Likewise, $\kappa^{-1}(2)$ has exactly two symplectic leaves: the two-dimensional torus $C_2$ and its four-dimensional complement.
\end{corl}

\begin{proof}
On the cover,
\[
\kappa=X^2+Y^2+Z^2-XYZ-2.
\]
The brackets satisfy $\{X,Y\}=-\frac12\frac{\partial\kappa}{\partial Z}$ and the cyclic analogues. Their rank is two away from the critical points of $\kappa$ and zero at these points. The critical equations are $2X=YZ$, $2Y=XZ$, and $2Z=XY$, with solutions
\[
(X,Y,Z)=(0,0,0),\qquad (X,Y,Z)=(2\varepsilon,2\eta,2\varepsilon\eta),\quad \varepsilon,\eta\in\{\pm1\}.
\]
The corresponding values of $\kappa$ are $-2$ and $2$. The symplectic torus factor adds two to the rank. The covering group fixes the first critical point and permutes the other four transitively. Their products with $(\mathbb C^\times)^2$ descend to $C_{-2}$ and $C_2$, respectively. This proves the rank statements.

Every fiber $\kappa=k$ is irreducible. Indeed, a factorization of its cubic equation would give a linear factor whose highest homogeneous part divides $XYZ$. Such a factor would be proportional to $X+c$, $Y+c$, or $Z+c$, but substituting a constant for one variable leaves the squares of the other two variables with coefficient one. The smooth locus of each fiber is therefore connected and symplectic. Its product with $(\mathbb C^\times)^2$, followed by the finite free quotient, gives one four-dimensional leaf. The exceptional tori are also connected and symplectic, which proves the description of all leaves.

Finally, a central element on the cover commutes with $u$ and $v$, so it is independent of these variables and belongs to $\mathbb C[X,Y,Z]$. Such a polynomial $f$ is constant on the smooth locus of each fiber, and hence on the whole fiber. In particular, $f(X,0,0)$ is even, so $f(X,0,0)=h(X^2-2)$ for some $h\in\mathbb C[t]$. It follows that $f=h(\kappa)$, since every fiber meets the line $Y=Z=0$. Thus the center on the cover is $\mathbb C[\kappa]$. A central element of the original coordinate ring remains central after adjoining $u,v$, as $2u\{f,u\}=\{f,d_x\}=0$ and similarly for $v$. Since $\kappa$ belongs to this ring, its Poisson center is also $\mathbb C[\kappa]$.
\end{proof}

The normalized variables identify the $\mathrm{SL}_2$ Poisson factor. Setting $d_x=d_y=1$ in the cubic equation is valid, but the ideal $(d_x-1,d_y-1)$ is not a Poisson ideal because $\{d_x,d_y\}=-2d_xd_y$.

\subsection{Four-holed sphere and the Fricke cubic}
\label{sec:cubics_fricke}

We next consider the character variety of the four-holed sphere $\Sigma_{0,4}$. Let $K_1$, $K_2$, $K_3$, $K_4$ denote the holonomies around the four boundary components, subject to the single relation
\begin{align}
    K_1 \, K_2 \, K_3\, K_4
    &= \mathbb{I}.
\end{align}
As in the one-holed torus case, the character variety is described by trace and determinant coordinates. The three additional trace coordinates are obtained from pairwise products of the boundary holonomies. The resulting defining equation is the $\GL_2(\mathbb{C})$ analogue of the classical Fricke cubic. The relation can be derived directly from the standard three-generator trace identity stated in Lemma \ref{lem:three-generator-fricke}. 

\begin{prop}
Let
\[
  K_1,K_2,K_3,K_4\in \GL_2(\mathbb C),
  \qquad
  K_1K_2K_3K_4=\mathbb{I}.
\]
Put
\[
  k_i=\tr(K_i),
  \qquad
  d_i=\det(K_i),
  \qquad
  i=1,2,3,4,
\]
and
\[
  x_1=\tr(K_1K_2),
  \qquad
  x_2=\tr(K_2K_3),
  \qquad
  x_3=\tr(K_1K_3).
\]
Then
\begin{equation}\label{eq:determinant-relation-new-notation}
  d_1d_2d_3d_4=1.
\end{equation}
Moreover, if
\[
  d_{x_1}=d_1d_2,
  \qquad
  d_{x_2}=d_2d_3,
  \qquad
  d_{x_3}=d_1d_3,
\]
then the trace and determinant functions satisfy the Laurent polynomial relation
\begin{equation}\label{eq:gl2-fricke-laurent-new-notation}
\begin{aligned}
    0= \frac{k_1^2}{d_1}
    &+ \, 
    \frac{k_2^2}{d_2}
    + \frac{k_3^2}{d_3}
    + \frac{k_4^2}{d_4}
    + k_1k_2k_3k_4 - 4 
    \\[0mm]
    &- \, \left(\frac{k_1k_2}{d_1 d_2}+k_3k_4\right)\, x_1
    - \left(\frac{k_2k_3}{d_2 d_3}+k_1k_4\right)\, x_2
    - \left(\frac{k_1k_3}{d_1 d_3}+k_2k_4\right)\, x_3
   \\[0mm]
    &
    + \, \frac{x_1^2}{d_{x_1}}+\frac{x_2^2}{d_{x_2}}+\frac{x_3^2}{d_{x_3}}
    + d_4 \, x_1 x_2 x_3
.
\end{aligned}
\end{equation}
Equivalently, using \eqref{eq:determinant-relation-new-notation}, this can
be written as the polynomial relation
\begin{equation}\label{eq:gl2-fricke-polynomial-new-notation}
\begin{aligned}
    0= d_2d_3d_4\, k_1^2
     &+ \, d_1d_3d_4\, k_2^2
     + d_1d_2d_4\, k_3^2
     + d_1d_2d_3\, k_4^2
     + k_1k_2k_3\, k_4-4 
    \\[2mm]
    &
    - \, (d_3d_4k_1k_2+k_3k_4)\, x_1 
    - (d_1d_4k_2k_3+k_1k_4)\, x_2 
    - (d_2d_4k_1k_3+k_2k_4)\, x_3 
    \\[2mm]
    &+ \, 
    d_3d_4 \, x_1^2
    + d_1d_4 \, x_2^2
    + d_2d_4 \, x_3^2
    + d_4\, x_1 x_2 x_3 .
\end{aligned}
\end{equation}

In the Laurent coordinate ring of the $\GL_2(\mathbb{C})$-character variety, these are
the two defining relations among the chosen generators:
\[
\begin{aligned}
  \mathbb C[\mathcal X_{\GL_2}(\Sigma_{0,4})]
  \cong{}&
  \mathbb C[k_1,k_2,k_3,k_4,x_1,x_2,x_3,
             d_1^{\pm1},d_2^{\pm1},d_3^{\pm1},d_4^{\pm1}] / (d_1d_2d_3d_4-1, F_{\GL_2}),
\end{aligned}
\]
where $F_{\GL_2}$ denotes either of the equivalent expressions
\eqref{eq:gl2-fricke-laurent-new-notation} or
\eqref{eq:gl2-fricke-polynomial-new-notation}. 

In the relative character variety $\mathcal X^{rel}_{\GL_2}(\Sigma_{0,4})$, the elements $k_i$ and $d_i$, $i = 1, 2, 3, 4$ are fixed and then are no longer the coordinates of the ring:
\[
\begin{aligned}
  \mathbb C[\mathcal X^{rel}_{\GL_2}(\Sigma_{0,4})]
  \cong{}&
  \mathbb C[x_1,x_2,x_3]/(F_{\GL_2}).
\end{aligned}
\]
\end{prop}

\begin{proof}
The determinant relation is immediate from
\[
  K_1K_2K_3K_4=\mathbb{I}:
  \qquad
  d_1d_2d_3d_4=\det(\mathbb{I})=1.
\]

Choose square roots
\[
  \delta_i^2=d_i,
  \qquad
  i=1,2,3,4,
\]
so that
\[
  \delta_1\delta_2\delta_3\delta_4=1.
\]
This is possible because $d_1d_2d_3d_4=1$. Define
\[
  \widehat K_i=\delta_i^{-1} K_i.
\]
Then
\[
  \widehat K_i\in \SL_2(\mathbb C),
  \qquad
  \widehat K_1\widehat K_2\widehat K_3\widehat K_4=\mathbb{I}.
\]
The corresponding normalized trace coordinates are
\[
  \widehat k_i=\tr(\widehat K_i)=\frac{k_i}{\delta_i},
\]
and
\[
  \widehat x_1=\tr(\widehat K_1\widehat K_2)
  =\frac{x_1}{\delta_1\delta_2},
  \qquad
  \widehat x_2=\tr(\widehat K_2\widehat K_3)
  =\frac{x_2}{\delta_2\delta_3},
  \qquad
  \widehat x_3=\tr(\widehat K_3\widehat K_1)
  =\frac{x_3}{\delta_1\delta_3}.
\]
Applying the $\SL_2$ Fricke relation
\eqref{eq:sl2-fricke-new-notation} to
\[
  \widehat K_1,
  \widehat K_2,
  \widehat K_3,
  \widehat K_4
\]
gives
\begin{align*}
0={}&
  \widehat x_1^2+\widehat x_2^2+\widehat x_3^2
  +\widehat x_1\widehat x_2\widehat x_3 \\
&-(\widehat k_1\widehat k_2
   +\widehat k_3\widehat k_4)\widehat x_1
 -(\widehat k_2\widehat k_3
   +\widehat k_1\widehat k_4)\widehat x_2 \\
&-(\widehat k_1\widehat k_3
   +\widehat k_2\widehat k_4)\widehat x_3
 +\widehat k_1^2+\widehat k_2^2
 +\widehat k_3^2+\widehat k_4^2 \\
&+\widehat k_1\widehat k_2
  \widehat k_3\widehat k_4-4 .
\end{align*}
Substituting the normalized variables and using
$\delta_1\delta_2\delta_3\delta_4=1$, we obtain exactly
\eqref{eq:gl2-fricke-laurent-new-notation}. For example,
\[
  \widehat x_1^2=\frac{x_1^2}{d_1d_2}=\frac{x_1^2}{d_{x_1}},
\]
while
\[
  \widehat x_1\widehat x_2\widehat x_3
  =\frac{x_1x_2x_3}{d_1d_2d_3},
\]
and
\[
  (\widehat k_1\widehat k_2
   +\widehat k_3\widehat k_4)\widehat x_1
  =
  \left(\frac{k_1k_2}{d_1d_2}
        +k_3k_4\right)x_1.
\]
The other terms are analogous.

Finally, using
\[
  d_1d_2d_3d_4=1,
\]
we have
\[
  \frac{1}{d_{x_1}}=\frac{1}{d_1d_2}=d_3d_4,
  \qquad
  \frac{1}{d_{x_2}}=d_1d_4,
  \qquad
  \frac{1}{d_{x_3}}=d_2d_4,
\]
\[
  \frac{1}{d_1d_2d_3}=d_4,
  \qquad
  \frac{1}{d_i}=\prod_{j\neq i} d_j.
\]
Substituting these identities into
\eqref{eq:gl2-fricke-laurent-new-notation} gives the polynomial form
\eqref{eq:gl2-fricke-polynomial-new-notation}.

The coordinate-ring presentation follows from the $\mathrm{SL}_2$ presentation recalled in Section~\ref{subsec:complexity-one-cubics}. After adjoining $\delta_1,\delta_2,\delta_3$ with $\delta_i^2=d_i$ and setting $\delta_4=(\delta_1\delta_2\delta_3)^{-1}$, the normalization above identifies the resulting cover with $\mathcal X_{\mathrm{SL}_2}(\Sigma_{0,4})\times(\mathbb C^\times)^3$. Taking invariants under the three independent sign changes of the square roots yields the stated presentation, as in \cite[Theorem~2.4]{FlorentinoLawton2012}.
\end{proof}

As in the one-holed torus case, the classical $\mathrm{SL}_2(\mathbb C)$ relation is recovered by fixing all determinant parameters to one.

\begin{corl}
The $\mathrm{SL}_2(\mathbb{C})$ Fricke cubic is a particular case of \eqref{eq:gl2-fricke-laurent-new-notation}, when $d_i = 1$, $i = 1, 2, 3, 4$.
\end{corl}

The computed brackets determine the full Poisson center and all complex symplectic leaves. Write $F=F_{\mathrm{GL}_2}$ and eliminate $d_4=(d_1d_2d_3)^{-1}$. Set
\[
B:=\mathbb C[k_1,k_2,k_3,k_4,d_1^{\pm1},d_2^{\pm1},d_3^{\pm1}],\text{ then } \mathbb C[\mathcal X_{\GL_2}(\Sigma_{0,4})]=B[x_1,x_2,x_3]/(F).
\]

\begin{prop}\label{prop:sphere-poisson-center-leaves}
The Poisson center of $\mathbb C[\mathcal X_{\GL_2}(\Sigma_{0,4})]$ is $Z_{\mathrm{Pois}}(\mathbb C[\mathcal X_{\GL_2}(\Sigma_{0,4})])=B$. The Poisson structure has rank zero precisely where
\[
\frac{\partial F}{\partial x_1}=\frac{\partial F}{\partial x_2}=\frac{\partial F}{\partial x_3}=0,
\]
and rank two elsewhere. For every fixed choice of boundary traces and determinants, the smooth locus of the relative cubic is one two-dimensional complex symplectic leaf, and each singular point is a zero-dimensional leaf. These are all the symplectic leaves of $\mathcal X_{\mathrm{GL}_2}(\Sigma_{0,4})$.
\end{prop}

\begin{proof}
The boundary functions are central, and \eqref{eq:br_sphere} gives
\[
\{x_1,x_2\}=-d_4^{-1}\frac{\partial F}{\partial x_3},
\]
with the remaining brackets obtained by cyclic permutation. Since $d_4\ne0$, this proves the rank statement. Centrality of the boundary functions implies that every leaf lies in a relative cubic.

Every relative cubic is irreducible. Otherwise, its total degree three would imply $F=LQ$ for a~linear~factor~$L$. Since the highest homogeneous part of $F$ is $d_4x_1x_2x_3$, $L$ would be proportional to $x_i-c$ for some $i$ and $c$. Substituting $x_i=c$ leaves the squares of the other two variables with nonzero coefficients, i.e. not identically zero. The smooth locus of each relative cubic is therefore connected. The bracket is nondegenerate there, so this locus is one symplectic leaf. At each singular point all brackets vanish, giving a zero-dimensional leaf.

Finally, let $f\in \mathbb C[\mathcal X_{\GL_2}(\Sigma_{0,4})]$ be central. Its restriction to the smooth locus of each relative cubic has zero Hamiltonian vector field. Since the Poisson structure is nondegenerate there, the differential of the restriction vanishes. The smooth locus is connected, so the restriction is constant, and this constant extends to the whole cubic by density. 

As the coefficient $(d_1d_3)^{-1}$ of $x_3^2$ in $F$ is invertible in $B$, we can eliminate all nonlinear powers of $x_3$, i.e. there is a unique expression
\[
f=P(x_1,x_2)+x_3R(x_1,x_2),\qquad P,R\in B[x_1,x_2].
\]
After every specialization of the boundary parameters, constancy of $f$ and uniqueness of this expression imply that $R$ vanishes and $P$ is constant in $x_1,x_2$. Thus all coefficients of $R$ and of all nonconstant monomials in $P$ vanish for every boundary value. They therefore vanish identically, so $f\in B$. The reverse inclusion follows from centrality of the boundary functions.
\end{proof}

\section{Reduction to the one-holed torus and the four-holed sphere}
\label{sec:reduction-complexity-one}

In this section, we explain how the induced bracket of trace functions associated with arbitrary closed curves can be reduced to the two elementary cases considered above: the one-holed torus $\Sigma_{1,1}$ and the four-holed sphere $\Sigma_{0,4}$. The distinction explained in Section~\ref{subsec:comparison-MT} is essential below: the double Leibniz rule is applied to ordered products in the surface algebra $\mathcal A(S,P)$, never to products of free homotopy classes. {The reduction uses three ingredients:}
\begin{enumerate}
    \item the product rule for the double bracket;
    \item a topological factorization of closed curves into simple closed
    curves;
    \item the cyclic trace formula for products of holonomies.
\end{enumerate}

The reduction below combines cutting and curve-surgery arguments with the double Leibniz rules. For related topological reductions, see~\cite[Sections~3.6--3.7]{Luo1999}. We give the factorizations explicitly to keep track of ordered products and transport paths.

The essential topological observation is the following dichotomy. If at least one of two simple closed curves is non-separating, then the computation can be reduced to pairs of curves intersecting once, and hence to copies of $\Sigma_{1,1}$. If both curves are separating, then the computation can be reduced to $\Sigma_{0,4}$.

Throughout this section, $(S,P)$ denotes a connected oriented compact marked surface with non-empty boundary. We work in the surface algebra $\mathcal A(S,P)$ introduced in Section~\ref{sec:algebraic-framework}. {Every product or factorization below is therefore an ordered equality in $\mathcal A(S,P)$ unless explicitly stated otherwise.} A closed geometric curve is represented by an element of $\mathcal A(S,P)$ after choosing the endpoint and transport data described above. Changing the transport path conjugates the resulting element and hence does not change its cyclic class or the associated trace function.

For a representation $\rho\in\mathrm{Hom}(\mathcal A(S,P),\Mat_n(\mathbb C))$ and a closed curve $\gamma$, we write
\[
T_\gamma=T_\gamma(\rho):=\operatorname{tr}\bigl(\rho(\gamma)\bigr),
\qquad
D_\gamma=D_\gamma(\rho):=\det\bigl(\rho(\gamma)\bigr).
\]

The factorizations of closed curves into simple closed curves discussed in (2) are not canonical. Nevertheless, the resulting bracket is independent of all choices. The procedure does not define a new bracket. It computes the already defined double bracket by repeated use of its product rule. Different factorizations therefore give the same result after applying the defining relations of the surface algebra. At the level of trace functions, changes of transport paths only conjugate the corresponding holonomies.

\subsection{Reduction to simple closed curves}

We first reduce arbitrary immersed closed curves to products of simple closed curves. A self-intersection gives a factorization which decreases the number of self-intersections.

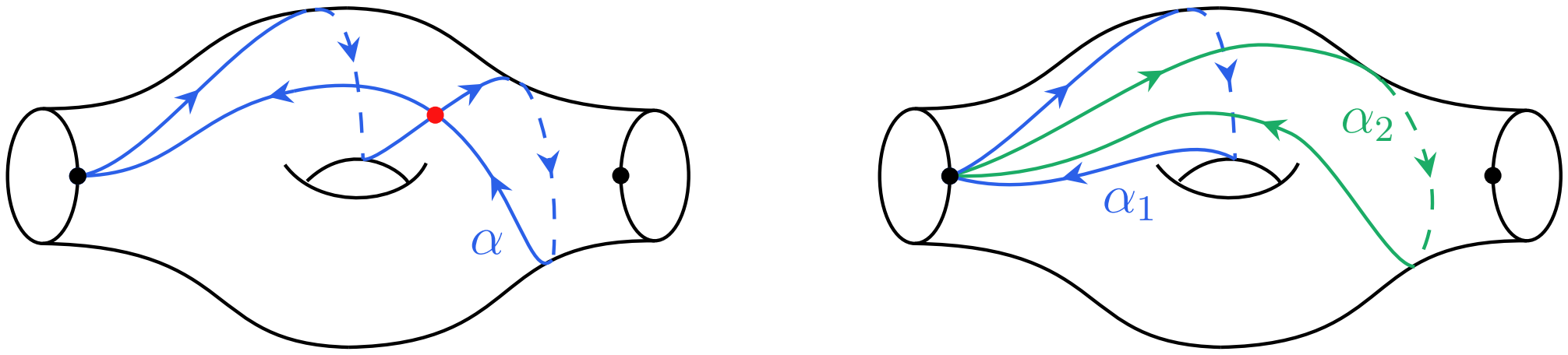
\begin{figure}[H]
    \centering
    \scalebox{1.1}{\tikzset{every picture/.style={line width=0.75pt}} 

\begin{tikzpicture}[x=0.75pt,y=0.75pt,yscale=-1,xscale=1]

\draw   (70.45,100.69) .. controls (76.12,100.69) and (80.72,109.53) .. (80.72,120.44) .. controls (80.72,131.35) and (76.12,140.19) .. (70.45,140.19) .. controls (64.77,140.19) and (60.17,131.35) .. (60.17,120.44) .. controls (60.17,109.53) and (64.77,100.69) .. (70.45,100.69) -- cycle ;
\draw   (249.61,101.19) .. controls (255.1,101.19) and (259.55,109.74) .. (259.55,120.29) .. controls (259.55,130.84) and (255.1,139.39) .. (249.61,139.39) .. controls (244.12,139.39) and (239.67,130.84) .. (239.67,120.29) .. controls (239.67,109.74) and (244.12,101.19) .. (249.61,101.19) -- cycle ;
\draw    (70.45,100.69) .. controls (120,101.19) and (107,72.18) .. (159.5,71.19) ;
\draw    (159.5,71.19) .. controls (202.67,72.18) and (191,100.19) .. (249.61,101.19) ;

\draw    (249.61,139.39) .. controls (200.06,138.89) and (212.46,169.59) .. (159.96,170.59) ;
\draw    (159.96,170.59) .. controls (116.79,169.59) and (129.06,141.19) .. (70.45,140.19) ;
\draw    (141.35,117.11) .. controls (151.63,131.09) and (176.97,129.05) .. (182.71,116.65) ;
\draw    (147.82,121.91) .. controls (161.18,108.94) and (176.07,118.97) .. (177.65,122.72) ;

\draw [color={rgb, 255:red, 43; green, 96; blue, 232 }  ,draw opacity=1 ]   (80.72,120.44) .. controls (101,117.85) and (125.86,78.47) .. (147.67,72.02) ;
\draw [shift={(116.38,95.04)}, rotate = 136.28] [fill={rgb, 255:red, 43; green, 96; blue, 232 }  ,fill opacity=1 ][line width=0.08]  [draw opacity=0] (7.14,-3.43) -- (0,0) -- (7.14,3.43) -- (4.74,0) -- cycle    ;
\draw [shift={(80.72,120.44)}, rotate = 352.72] [color={rgb, 255:red, 43; green, 96; blue, 232 }  ,draw opacity=1 ][fill={rgb, 255:red, 43; green, 96; blue, 232 }  ,fill opacity=1 ][line width=0.75]      (0, 0) circle [x radius= 2.01, y radius= 2.01]   ;
\draw [color={rgb, 255:red, 43; green, 96; blue, 232 }  ,draw opacity=1 ] [dash pattern={on 4.5pt off 4.5pt}]  (150.14,71.61) .. controls (155,71.33) and (163,72.47) .. (164.22,115.52) ;
\draw [color={rgb, 255:red, 43; green, 96; blue, 232 }  ,draw opacity=1 ]   (164.22,115.52) .. controls (169.67,116.85) and (200,87.85) .. (207,92.18) ;
\draw [color={rgb, 255:red, 43; green, 96; blue, 232 }  ,draw opacity=1 ] [dash pattern={on 4.5pt off 4.5pt}]  (210.14,93.61) .. controls (212.14,91.61) and (222,111.18) .. (220,143.52) ;
\draw [shift={(219.41,120.29)}, rotate = 261.59] [fill={rgb, 255:red, 43; green, 96; blue, 232 }  ,fill opacity=1 ][line width=0.08]  [draw opacity=0] (7.14,-3.43) -- (0,0) -- (7.14,3.43) -- (4.74,0) -- cycle    ;
\draw [color={rgb, 255:red, 43; green, 96; blue, 232 }  ,draw opacity=1 ]   (219.57,145.04) .. controls (209.64,155.12) and (205,82.18) .. (144,95.52) ;
\draw [color={rgb, 255:red, 43; green, 96; blue, 232 }  ,draw opacity=1 ]   (80.72,120.44) .. controls (110.14,120.18) and (113.83,101.51) .. (144,95.52) ;
\draw [shift={(80.72,120.44)}, rotate = 359.5] [color={rgb, 255:red, 43; green, 96; blue, 232 }  ,draw opacity=1 ][fill={rgb, 255:red, 43; green, 96; blue, 232 }  ,fill opacity=1 ][line width=0.75]      (0, 0) circle [x radius= 2.01, y radius= 2.01]   ;
\draw [color={rgb, 255:red, 251; green, 18; blue, 18 }  ,draw opacity=1 ][fill={rgb, 255:red, 251; green, 18; blue, 18 }  ,fill opacity=1 ]   (185.38,102.56) ;
\draw [shift={(185.38,102.56)}, rotate = 0] [color={rgb, 255:red, 251; green, 18; blue, 18 }  ,draw opacity=1 ][fill={rgb, 255:red, 251; green, 18; blue, 18 }  ,fill opacity=1 ][line width=0.75]      (0, 0) circle [x radius= 2.01, y radius= 2.01]   ;
\draw [color={rgb, 255:red, 43; green, 96; blue, 232 }  ,draw opacity=1 ]   (203.25,122.93) -- (203.06,122.56) ;
\draw [shift={(201.68,119.9)}, rotate = 62.64] [fill={rgb, 255:red, 43; green, 96; blue, 232 }  ,fill opacity=1 ][line width=0.08]  [draw opacity=0] (7.14,-3.43) -- (0,0) -- (7.14,3.43) -- (4.74,0) -- cycle    ;
\draw [color={rgb, 255:red, 43; green, 96; blue, 232 }  ,draw opacity=1 ]   (161,84.93) ;
\draw [shift={(161.5,87.18)}, rotate = 257.47] [fill={rgb, 255:red, 43; green, 96; blue, 232 }  ,fill opacity=1 ][line width=0.08]  [draw opacity=0] (7.14,-3.43) -- (0,0) -- (7.14,3.43) -- (4.74,0) -- cycle    ;
\draw [color={rgb, 255:red, 43; green, 96; blue, 232 }  ,draw opacity=1 ]   (195.25,95.93) -- (197.08,94.89) ;
\draw [shift={(199.68,93.4)}, rotate = 150.2] [fill={rgb, 255:red, 43; green, 96; blue, 232 }  ,fill opacity=1 ][line width=0.08]  [draw opacity=0] (7.14,-3.43) -- (0,0) -- (7.14,3.43) -- (4.74,0) -- cycle    ;
\draw [color={rgb, 255:red, 43; green, 96; blue, 232 }  ,draw opacity=1 ]   (141.22,96.18) -- (139.42,96.57) ;
\draw [shift={(136.48,97.2)}, rotate = 347.86] [fill={rgb, 255:red, 43; green, 96; blue, 232 }  ,fill opacity=1 ][line width=0.08]  [draw opacity=0] (7.14,-3.43) -- (0,0) -- (7.14,3.43) -- (4.74,0) -- cycle    ;
\draw [color={rgb, 255:red, 0; green, 0; blue, 0 }  ,draw opacity=1 ][fill={rgb, 255:red, 0; green, 0; blue, 0 }  ,fill opacity=1 ]   (239.67,120.29) ;
\draw [shift={(239.67,120.29)}, rotate = 0] [color={rgb, 255:red, 0; green, 0; blue, 0 }  ,draw opacity=1 ][fill={rgb, 255:red, 0; green, 0; blue, 0 }  ,fill opacity=1 ][line width=0.75]      (0, 0) circle [x radius= 2.01, y radius= 2.01]   ;
\draw [color={rgb, 255:red, 0; green, 0; blue, 0 }  ,draw opacity=1 ][fill={rgb, 255:red, 0; green, 0; blue, 0 }  ,fill opacity=1 ]   (80.72,120.44) ;
\draw [shift={(80.72,120.44)}, rotate = 0] [color={rgb, 255:red, 0; green, 0; blue, 0 }  ,draw opacity=1 ][fill={rgb, 255:red, 0; green, 0; blue, 0 }  ,fill opacity=1 ][line width=0.75]      (0, 0) circle [x radius= 2.01, y radius= 2.01]   ;

\draw (194,134.88) node [anchor=north west][inner sep=0.75pt]  [font=\Large,color={rgb, 255:red, 43; green, 96; blue, 232 }  ,opacity=1 ]  {$\alpha $};

\end{tikzpicture}}
    \hspace{11mm}
    \scalebox{1.1}{\tikzset{every picture/.style={line width=0.75pt}} 

\begin{tikzpicture}[x=0.75pt,y=0.75pt,yscale=-1,xscale=1]

\draw   (70.45,100.69) .. controls (76.12,100.69) and (80.72,109.53) .. (80.72,120.44) .. controls (80.72,131.35) and (76.12,140.19) .. (70.45,140.19) .. controls (64.77,140.19) and (60.17,131.35) .. (60.17,120.44) .. controls (60.17,109.53) and (64.77,100.69) .. (70.45,100.69) -- cycle ;
\draw   (249.61,101.19) .. controls (255.1,101.19) and (259.55,109.74) .. (259.55,120.29) .. controls (259.55,130.84) and (255.1,139.39) .. (249.61,139.39) .. controls (244.12,139.39) and (239.67,130.84) .. (239.67,120.29) .. controls (239.67,109.74) and (244.12,101.19) .. (249.61,101.19) -- cycle ;
\draw    (70.45,100.69) .. controls (120,101.19) and (107,72.18) .. (159.5,71.19) ;
\draw    (159.5,71.19) .. controls (202.67,72.18) and (191,100.19) .. (249.61,101.19) ;

\draw    (249.61,139.39) .. controls (200.06,138.89) and (212.46,169.59) .. (159.96,170.59) ;
\draw    (159.96,170.59) .. controls (116.79,169.59) and (129.06,141.19) .. (70.45,140.19) ;
\draw    (141.35,117.11) .. controls (151.63,131.09) and (176.97,129.05) .. (182.71,116.65) ;
\draw    (147.82,121.91) .. controls (161.18,108.94) and (176.07,118.97) .. (177.65,122.72) ;

\draw [color={rgb, 255:red, 43; green, 96; blue, 232 }  ,draw opacity=1 ] [dash pattern={on 4.5pt off 4.5pt}]  (150.14,71.61) .. controls (155,71.33) and (163,72.47) .. (164.22,115.52) ;
\draw [shift={(162.65,93.57)}, rotate = 260.81] [fill={rgb, 255:red, 43; green, 96; blue, 232 }  ,fill opacity=1 ][line width=0.08]  [draw opacity=0] (7.14,-3.43) -- (0,0) -- (7.14,3.43) -- (4.74,0) -- cycle    ;
\draw [color={rgb, 255:red, 27; green, 172; blue, 102 }  ,draw opacity=1 ]   (80.72,120.44) .. controls (112.6,111.79) and (146.31,79.75) .. (175.03,82.09) .. controls (203.75,84.44) and (207,93.44) .. (207,92.18) ;
\draw [color={rgb, 255:red, 27; green, 172; blue, 102 }  ,draw opacity=1 ] [dash pattern={on 4.5pt off 4.5pt}]  (207,92.18) .. controls (217.06,101.76) and (229,127.18) .. (216.8,146.98) ;
\draw [shift={(221.38,120.96)}, rotate = 257.44] [fill={rgb, 255:red, 27; green, 172; blue, 102 }  ,fill opacity=1 ][line width=0.08]  [draw opacity=0] (7.14,-3.43) -- (0,0) -- (7.14,3.43) -- (4.74,0) -- cycle    ;
\draw [color={rgb, 255:red, 27; green, 172; blue, 102 }  ,draw opacity=1 ]   (216.8,146.98) .. controls (208.71,146.76) and (192.68,113.42) .. (180.2,107.79) .. controls (167.73,102.15) and (155.4,100.19) .. (144.2,103.79) .. controls (133,107.39) and (115,121.33) .. (80.72,120.44) ;
\draw [color={rgb, 255:red, 43; green, 96; blue, 232 }  ,draw opacity=1 ]   (80.72,120.44) .. controls (115.8,130.99) and (144.33,104.18) .. (164.22,115.52) ;
\draw [shift={(80.72,120.44)}, rotate = 16.74] [color={rgb, 255:red, 43; green, 96; blue, 232 }  ,draw opacity=1 ][fill={rgb, 255:red, 43; green, 96; blue, 232 }  ,fill opacity=1 ][line width=0.75]      (0, 0) circle [x radius= 2.01, y radius= 2.01]   ;
\draw [color={rgb, 255:red, 27; green, 172; blue, 102 }  ,draw opacity=1 ]   (174.11,105.39) ;
\draw [shift={(171.83,104.53)}, rotate = 20.65] [fill={rgb, 255:red, 27; green, 172; blue, 102 }  ,fill opacity=1 ][line width=0.08]  [draw opacity=0] (7.14,-3.43) -- (0,0) -- (7.14,3.43) -- (4.74,0) -- cycle    ;
\draw [color={rgb, 255:red, 43; green, 96; blue, 232 }  ,draw opacity=1 ]   (117.57,120.19) -- (116.3,120.5) ;
\draw [shift={(113.39,121.22)}, rotate = 346.15] [fill={rgb, 255:red, 43; green, 96; blue, 232 }  ,fill opacity=1 ][line width=0.08]  [draw opacity=0] (7.14,-3.43) -- (0,0) -- (7.14,3.43) -- (4.74,0) -- cycle    ;
\draw [color={rgb, 255:red, 0; green, 0; blue, 0 }  ,draw opacity=1 ][fill={rgb, 255:red, 0; green, 0; blue, 0 }  ,fill opacity=1 ]   (239.67,120.29) ;
\draw [shift={(239.67,120.29)}, rotate = 0] [color={rgb, 255:red, 0; green, 0; blue, 0 }  ,draw opacity=1 ][fill={rgb, 255:red, 0; green, 0; blue, 0 }  ,fill opacity=1 ][line width=0.75]      (0, 0) circle [x radius= 2.01, y radius= 2.01]   ;
\draw [color={rgb, 255:red, 27; green, 172; blue, 102 }  ,draw opacity=1 ]   (138.36,92.19) -- (140.72,90.9) ;
\draw [shift={(143.36,89.47)}, rotate = 151.43] [fill={rgb, 255:red, 27; green, 172; blue, 102 }  ,fill opacity=1 ][line width=0.08]  [draw opacity=0] (7.14,-3.43) -- (0,0) -- (7.14,3.43) -- (4.74,0) -- cycle    ;
\draw [color={rgb, 255:red, 43; green, 96; blue, 232 }  ,draw opacity=1 ]   (80.72,120.44) .. controls (99.4,113.39) and (125.86,78.47) .. (147.67,72.02) ;
\draw [shift={(115.83,93.51)}, rotate = 138.32] [fill={rgb, 255:red, 43; green, 96; blue, 232 }  ,fill opacity=1 ][line width=0.08]  [draw opacity=0] (7.14,-3.43) -- (0,0) -- (7.14,3.43) -- (4.74,0) -- cycle    ;
\draw [color={rgb, 255:red, 0; green, 0; blue, 0 }  ,draw opacity=1 ][fill={rgb, 255:red, 0; green, 0; blue, 0 }  ,fill opacity=1 ]   (80.72,120.44) ;
\draw [shift={(80.72,120.44)}, rotate = 0] [color={rgb, 255:red, 0; green, 0; blue, 0 }  ,draw opacity=1 ][fill={rgb, 255:red, 0; green, 0; blue, 0 }  ,fill opacity=1 ][line width=0.75]      (0, 0) circle [x radius= 2.01, y radius= 2.01]   ;

\draw (193.6,99.28) node [anchor=north west][inner sep=0.75pt]  [font=\Large,color={rgb, 255:red, 27; green, 172; blue, 102 }  ,opacity=1 ]  {$\alpha _{2}$};
\draw (123.86,122.67) node [anchor=north west][inner sep=0.75pt]  [font=\Large,color={rgb, 255:red, 43; green, 96; blue, 232 }  ,opacity=1 ]  {$\alpha _{1}$};

\end{tikzpicture}}
    \caption{Example of a reduction to simple closed curves. Here $\alpha = \alpha_2 \, \alpha_1$}
    \label{fig:red2scc}
\end{figure}

We use the standard splitting of a loop at a transverse self-intersection, also appearing in \cite[Section~8.1]{Turaev91}. Each resulting loop has fewer self-intersections, so iteration gives a factorization into simple loops.

\begin{lem} \label{lem:splitting-self-intersection}
Let $\gamma$ be a generic immersed closed curve with a transverse
self-intersection $p\in S$. After choosing $p$ as a temporary base point,
$\gamma$ admits a factorization
\[
\gamma=\gamma_1\gamma_2,
\]
where each $\gamma_i$ has strictly fewer self-intersections than
$\gamma$. Consequently, every closed curve can be written as
a finite product
\[
\gamma=\gamma_1\cdots\gamma_m
\]
such that every $\gamma_i$ is represented by a simple closed curve.
\end{lem}

By Corollary~\ref{cor:trace_double_bracket}, it is therefore enough to understand the double bracket of two simple closed curves.

\subsection{The non-separating case}

We begin with a simple non-separating curve. If $\alpha$ is non-separating, the factors can be chosen so that each of them meets $\alpha$ at most once. This will reduce the corresponding elementary brackets to the one-holed torus.
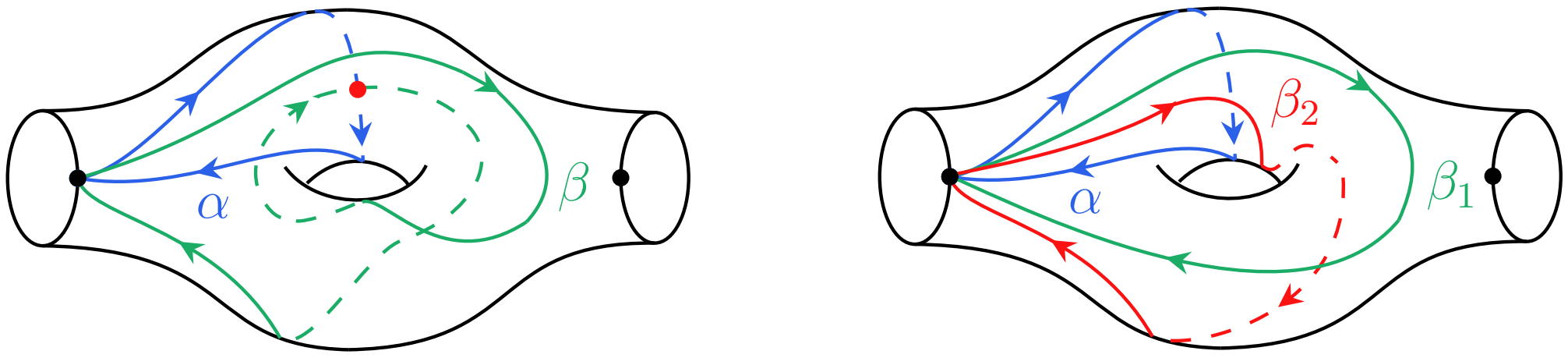
\begin{figure}[H]
    \centering
    \scalebox{1.1}{\tikzset{every picture/.style={line width=0.75pt}} 

\begin{tikzpicture}[x=0.75pt,y=0.75pt,yscale=-1,xscale=1]

\draw   (70.45,100.69) .. controls (76.12,100.69) and (80.72,109.53) .. (80.72,120.44) .. controls (80.72,131.35) and (76.12,140.19) .. (70.45,140.19) .. controls (64.77,140.19) and (60.17,131.35) .. (60.17,120.44) .. controls (60.17,109.53) and (64.77,100.69) .. (70.45,100.69) -- cycle ;
\draw   (249.61,101.19) .. controls (255.1,101.19) and (259.55,109.74) .. (259.55,120.29) .. controls (259.55,130.84) and (255.1,139.39) .. (249.61,139.39) .. controls (244.12,139.39) and (239.67,130.84) .. (239.67,120.29) .. controls (239.67,109.74) and (244.12,101.19) .. (249.61,101.19) -- cycle ;
\draw    (70.45,100.69) .. controls (120,101.19) and (107,72.18) .. (159.5,71.19) ;
\draw    (159.5,71.19) .. controls (202.67,72.18) and (191,100.19) .. (249.61,101.19) ;

\draw    (249.61,139.39) .. controls (200.06,138.89) and (212.46,169.59) .. (159.96,170.59) ;
\draw    (159.96,170.59) .. controls (116.79,169.59) and (129.06,141.19) .. (70.45,140.19) ;
\draw    (141.35,117.11) .. controls (151.63,131.09) and (176.97,129.05) .. (182.71,116.65) ;
\draw    (147.82,121.91) .. controls (161.18,108.94) and (176.07,118.97) .. (177.65,122.72) ;

\draw [color={rgb, 255:red, 43; green, 96; blue, 232 }  ,draw opacity=1 ]   (80.72,120.44) .. controls (101,117.85) and (125.86,78.47) .. (147.67,72.02) ;
\draw [shift={(116.38,95.04)}, rotate = 136.28] [fill={rgb, 255:red, 43; green, 96; blue, 232 }  ,fill opacity=1 ][line width=0.08]  [draw opacity=0] (7.14,-3.43) -- (0,0) -- (7.14,3.43) -- (4.74,0) -- cycle    ;
\draw [shift={(80.72,120.44)}, rotate = 352.72] [color={rgb, 255:red, 43; green, 96; blue, 232 }  ,draw opacity=1 ][fill={rgb, 255:red, 43; green, 96; blue, 232 }  ,fill opacity=1 ][line width=0.75]      (0, 0) circle [x radius= 2.01, y radius= 2.01]   ;
\draw [color={rgb, 255:red, 43; green, 96; blue, 232 }  ,draw opacity=1 ] [dash pattern={on 4.5pt off 4.5pt}]  (150.14,71.61) .. controls (155,71.33) and (163,72.47) .. (164.22,115.52) ;
\draw [color={rgb, 255:red, 27; green, 172; blue, 102 }  ,draw opacity=1 ]   (80.72,120.44) .. controls (143.33,102.85) and (150.25,70.44) .. (193.5,89.44) ;
\draw [color={rgb, 255:red, 27; green, 172; blue, 102 }  ,draw opacity=1 ]   (193.5,89.44) -- (201.79,93.91) ;
\draw [shift={(204.43,95.33)}, rotate = 208.33] [fill={rgb, 255:red, 27; green, 172; blue, 102 }  ,fill opacity=1 ][line width=0.08]  [draw opacity=0] (7.14,-3.43) -- (0,0) -- (7.14,3.43) -- (4.74,0) -- cycle    ;
\draw [color={rgb, 255:red, 27; green, 172; blue, 102 }  ,draw opacity=1 ]   (203.64,95.1) .. controls (213.69,104.67) and (225.3,118.89) .. (212.1,133.19) ;
\draw [color={rgb, 255:red, 27; green, 172; blue, 102 }  ,draw opacity=1 ]   (140,167.19) .. controls (121,134.19) and (83.67,132.19) .. (80.72,120.44) ;
\draw [shift={(110.26,138.99)}, rotate = 30.99] [fill={rgb, 255:red, 27; green, 172; blue, 102 }  ,fill opacity=1 ][line width=0.08]  [draw opacity=0] (7.14,-3.43) -- (0,0) -- (7.14,3.43) -- (4.74,0) -- cycle    ;
\draw [color={rgb, 255:red, 43; green, 96; blue, 232 }  ,draw opacity=1 ]   (80.72,120.44) .. controls (115,126.18) and (144.33,104.18) .. (164.22,115.52) ;
\draw [shift={(80.72,120.44)}, rotate = 9.51] [color={rgb, 255:red, 43; green, 96; blue, 232 }  ,draw opacity=1 ][fill={rgb, 255:red, 43; green, 96; blue, 232 }  ,fill opacity=1 ][line width=0.75]      (0, 0) circle [x radius= 2.01, y radius= 2.01]   ;
\draw [color={rgb, 255:red, 43; green, 96; blue, 232 }  ,draw opacity=1 ]   (163.77,108.48) ;
\draw [shift={(163.95,111.19)}, rotate = 266.16] [fill={rgb, 255:red, 43; green, 96; blue, 232 }  ,fill opacity=1 ][line width=0.08]  [draw opacity=0] (7.14,-3.43) -- (0,0) -- (7.14,3.43) -- (4.74,0) -- cycle    ;
\draw [color={rgb, 255:red, 43; green, 96; blue, 232 }  ,draw opacity=1 ]   (120.22,117.87) -- (118.42,118.26) ;
\draw [shift={(115.48,118.89)}, rotate = 347.86] [fill={rgb, 255:red, 43; green, 96; blue, 232 }  ,fill opacity=1 ][line width=0.08]  [draw opacity=0] (7.14,-3.43) -- (0,0) -- (7.14,3.43) -- (4.74,0) -- cycle    ;
\draw [color={rgb, 255:red, 0; green, 0; blue, 0 }  ,draw opacity=1 ][fill={rgb, 255:red, 0; green, 0; blue, 0 }  ,fill opacity=1 ]   (239.67,120.29) ;
\draw [shift={(239.67,120.29)}, rotate = 0] [color={rgb, 255:red, 0; green, 0; blue, 0 }  ,draw opacity=1 ][fill={rgb, 255:red, 0; green, 0; blue, 0 }  ,fill opacity=1 ][line width=0.75]      (0, 0) circle [x radius= 2.01, y radius= 2.01]   ;
\draw [color={rgb, 255:red, 0; green, 0; blue, 0 }  ,draw opacity=1 ][fill={rgb, 255:red, 0; green, 0; blue, 0 }  ,fill opacity=1 ]   (80.72,120.44) ;
\draw [shift={(80.72,120.44)}, rotate = 0] [color={rgb, 255:red, 0; green, 0; blue, 0 }  ,draw opacity=1 ][fill={rgb, 255:red, 0; green, 0; blue, 0 }  ,fill opacity=1 ][line width=0.75]      (0, 0) circle [x radius= 2.01, y radius= 2.01]   ;
\draw [color={rgb, 255:red, 27; green, 172; blue, 102 }  ,draw opacity=1 ] [dash pattern={on 4.5pt off 4.5pt}]  (175,138.85) .. controls (164.67,143.19) and (148.8,172.39) .. (140,167.19) ;
\draw [color={rgb, 255:red, 27; green, 172; blue, 102 }  ,draw opacity=1 ] [dash pattern={on 4.5pt off 4.5pt}]  (194.67,104.85) .. controls (204.43,114.09) and (197.61,130.95) .. (175,138.85) ;
\draw [color={rgb, 255:red, 27; green, 172; blue, 102 }  ,draw opacity=1 ] [dash pattern={on 4.5pt off 4.5pt}]  (161.8,127.99) .. controls (155.13,130.99) and (144.33,134.15) .. (144.17,132.52) ;
\draw [color={rgb, 255:red, 27; green, 172; blue, 102 }  ,draw opacity=1 ] [dash pattern={on 4.5pt off 4.5pt}]  (140.2,131.89) .. controls (136,131.19) and (122.71,114.19) .. (147,98.76) ;
\draw [color={rgb, 255:red, 27; green, 172; blue, 102 }  ,draw opacity=1 ] [dash pattern={on 4.5pt off 4.5pt}]  (151.36,96.4) .. controls (147.79,97.68) and (172.33,87.19) .. (191.33,101.19) ;
\draw [color={rgb, 255:red, 27; green, 172; blue, 102 }  ,draw opacity=1 ]   (212.1,133.19) .. controls (187.18,149.55) and (170.6,124.79) .. (164,127.39) ;
\draw [color={rgb, 255:red, 27; green, 172; blue, 102 }  ,draw opacity=1 ]   (147,98.76) ;
\draw [shift={(148.43,97.68)}, rotate = 142.93] [fill={rgb, 255:red, 27; green, 172; blue, 102 }  ,fill opacity=1 ][line width=0.08]  [draw opacity=0] (7.14,-3.43) -- (0,0) -- (7.14,3.43) -- (4.74,0) -- cycle    ;
\draw [color={rgb, 255:red, 251; green, 18; blue, 18 }  ,draw opacity=1 ][fill={rgb, 255:red, 0; green, 0; blue, 0 }  ,fill opacity=1 ]   (162.68,94.47) ;
\draw [shift={(162.68,94.47)}, rotate = 0] [color={rgb, 255:red, 251; green, 18; blue, 18 }  ,draw opacity=1 ][fill={rgb, 255:red, 251; green, 18; blue, 18 }  ,fill opacity=1 ][line width=0.75]      (0, 0) circle [x radius= 2.01, y radius= 2.01]   ;

\draw (219.67,114.35) node [anchor=north west][inner sep=0.75pt]  [font=\Large,color={rgb, 255:red, 27; green, 172; blue, 102 }  ,opacity=1 ]  {$\beta $};
\draw (113.86,123.67) node [anchor=north west][inner sep=0.75pt]  [font=\Large,color={rgb, 255:red, 43; green, 96; blue, 232 }  ,opacity=1 ]  {$\alpha $};

\end{tikzpicture}}
    \hspace{11mm}
    \scalebox{1.1}{\tikzset{every picture/.style={line width=0.75pt}} 

\begin{tikzpicture}[x=0.75pt,y=0.75pt,yscale=-1,xscale=1]

\draw   (70.45,100.69) .. controls (76.12,100.69) and (80.72,109.53) .. (80.72,120.44) .. controls (80.72,131.35) and (76.12,140.19) .. (70.45,140.19) .. controls (64.77,140.19) and (60.17,131.35) .. (60.17,120.44) .. controls (60.17,109.53) and (64.77,100.69) .. (70.45,100.69) -- cycle ;
\draw   (249.61,101.19) .. controls (255.1,101.19) and (259.55,109.74) .. (259.55,120.29) .. controls (259.55,130.84) and (255.1,139.39) .. (249.61,139.39) .. controls (244.12,139.39) and (239.67,130.84) .. (239.67,120.29) .. controls (239.67,109.74) and (244.12,101.19) .. (249.61,101.19) -- cycle ;
\draw    (70.45,100.69) .. controls (120,101.19) and (107,72.18) .. (159.5,71.19) ;
\draw    (159.5,71.19) .. controls (202.67,72.18) and (191,100.19) .. (249.61,101.19) ;

\draw    (249.61,139.39) .. controls (200.06,138.89) and (212.46,169.59) .. (159.96,170.59) ;
\draw    (159.96,170.59) .. controls (116.79,169.59) and (129.06,141.19) .. (70.45,140.19) ;
\draw    (141.35,117.11) .. controls (151.63,131.09) and (176.97,129.05) .. (182.71,116.65) ;
\draw    (147.82,121.91) .. controls (161.18,108.94) and (176.07,118.97) .. (177.65,122.72) ;

\draw [color={rgb, 255:red, 43; green, 96; blue, 232 }  ,draw opacity=1 ]   (80.72,120.44) .. controls (101,117.85) and (125.86,78.47) .. (147.67,72.02) ;
\draw [shift={(116.38,95.04)}, rotate = 136.28] [fill={rgb, 255:red, 43; green, 96; blue, 232 }  ,fill opacity=1 ][line width=0.08]  [draw opacity=0] (7.14,-3.43) -- (0,0) -- (7.14,3.43) -- (4.74,0) -- cycle    ;
\draw [shift={(80.72,120.44)}, rotate = 352.72] [color={rgb, 255:red, 43; green, 96; blue, 232 }  ,draw opacity=1 ][fill={rgb, 255:red, 43; green, 96; blue, 232 }  ,fill opacity=1 ][line width=0.75]      (0, 0) circle [x radius= 2.01, y radius= 2.01]   ;
\draw [color={rgb, 255:red, 43; green, 96; blue, 232 }  ,draw opacity=1 ] [dash pattern={on 4.5pt off 4.5pt}]  (150.14,71.61) .. controls (155,71.33) and (163,72.47) .. (164.22,115.52) ;
\draw [color={rgb, 255:red, 27; green, 172; blue, 102 }  ,draw opacity=1 ]   (80.72,120.44) .. controls (143.33,102.85) and (150.25,70.44) .. (193.5,89.44) ;
\draw [color={rgb, 255:red, 27; green, 172; blue, 102 }  ,draw opacity=1 ]   (193.5,89.44) -- (201.79,93.91) ;
\draw [shift={(204.43,95.33)}, rotate = 208.33] [fill={rgb, 255:red, 27; green, 172; blue, 102 }  ,fill opacity=1 ][line width=0.08]  [draw opacity=0] (7.14,-3.43) -- (0,0) -- (7.14,3.43) -- (4.74,0) -- cycle    ;
\draw [color={rgb, 255:red, 27; green, 172; blue, 102 }  ,draw opacity=1 ]   (203.64,95.1) .. controls (213.69,104.67) and (221,113.79) .. (212.1,133.19) ;
\draw [color={rgb, 255:red, 251; green, 18; blue, 18 }  ,draw opacity=1 ]   (140,167.19) .. controls (121,134.19) and (83.67,132.19) .. (80.72,120.44) ;
\draw [shift={(110.26,138.99)}, rotate = 30.99] [fill={rgb, 255:red, 251; green, 18; blue, 18 }  ,fill opacity=1 ][line width=0.08]  [draw opacity=0] (7.14,-3.43) -- (0,0) -- (7.14,3.43) -- (4.74,0) -- cycle    ;
\draw [color={rgb, 255:red, 43; green, 96; blue, 232 }  ,draw opacity=1 ]   (80.72,120.44) .. controls (115,126.18) and (144.33,104.18) .. (164.22,115.52) ;
\draw [shift={(80.72,120.44)}, rotate = 9.51] [color={rgb, 255:red, 43; green, 96; blue, 232 }  ,draw opacity=1 ][fill={rgb, 255:red, 43; green, 96; blue, 232 }  ,fill opacity=1 ][line width=0.75]      (0, 0) circle [x radius= 2.01, y radius= 2.01]   ;
\draw [color={rgb, 255:red, 43; green, 96; blue, 232 }  ,draw opacity=1 ]   (163.77,108.48) ;
\draw [shift={(163.95,111.19)}, rotate = 266.16] [fill={rgb, 255:red, 43; green, 96; blue, 232 }  ,fill opacity=1 ][line width=0.08]  [draw opacity=0] (7.14,-3.43) -- (0,0) -- (7.14,3.43) -- (4.74,0) -- cycle    ;
\draw [color={rgb, 255:red, 43; green, 96; blue, 232 }  ,draw opacity=1 ]   (120.22,117.87) -- (118.42,118.26) ;
\draw [shift={(115.48,118.89)}, rotate = 347.86] [fill={rgb, 255:red, 43; green, 96; blue, 232 }  ,fill opacity=1 ][line width=0.08]  [draw opacity=0] (7.14,-3.43) -- (0,0) -- (7.14,3.43) -- (4.74,0) -- cycle    ;
\draw [color={rgb, 255:red, 0; green, 0; blue, 0 }  ,draw opacity=1 ][fill={rgb, 255:red, 0; green, 0; blue, 0 }  ,fill opacity=1 ]   (239.67,120.29) ;
\draw [shift={(239.67,120.29)}, rotate = 0] [color={rgb, 255:red, 0; green, 0; blue, 0 }  ,draw opacity=1 ][fill={rgb, 255:red, 0; green, 0; blue, 0 }  ,fill opacity=1 ][line width=0.75]      (0, 0) circle [x radius= 2.01, y radius= 2.01]   ;
\draw [color={rgb, 255:red, 0; green, 0; blue, 0 }  ,draw opacity=1 ][fill={rgb, 255:red, 0; green, 0; blue, 0 }  ,fill opacity=1 ]   (80.72,120.44) ;
\draw [shift={(80.72,120.44)}, rotate = 0] [color={rgb, 255:red, 0; green, 0; blue, 0 }  ,draw opacity=1 ][fill={rgb, 255:red, 0; green, 0; blue, 0 }  ,fill opacity=1 ][line width=0.75]      (0, 0) circle [x radius= 2.01, y radius= 2.01]   ;
\draw [color={rgb, 255:red, 251; green, 18; blue, 18 }  ,draw opacity=1 ] [dash pattern={on 4.5pt off 4.5pt}]  (195.83,120.69) .. controls (198.33,162.02) and (148.8,172.39) .. (140,167.19) ;
\draw [shift={(176.81,158.57)}, rotate = 322.67] [fill={rgb, 255:red, 251; green, 18; blue, 18 }  ,fill opacity=1 ][line width=0.08]  [draw opacity=0] (7.14,-3.43) -- (0,0) -- (7.14,3.43) -- (4.74,0) -- cycle    ;
\draw [color={rgb, 255:red, 251; green, 18; blue, 18 }  ,draw opacity=1 ] [dash pattern={on 4.5pt off 4.5pt}]  (172,117.19) .. controls (179.5,123.35) and (179.33,102.02) .. (194.17,116.35) ;
\draw [color={rgb, 255:red, 251; green, 18; blue, 18 }  ,draw opacity=1 ]   (80.72,120.44) .. controls (76.52,119.74) and (122.71,114.19) .. (147,98.76) ;
\draw [color={rgb, 255:red, 251; green, 18; blue, 18 }  ,draw opacity=1 ]   (145.25,99.83) .. controls (141.68,101.12) and (173,86.69) .. (172,117.19) ;
\draw [color={rgb, 255:red, 27; green, 172; blue, 102 }  ,draw opacity=1 ]   (212.1,133.19) .. controls (179,172.85) and (86.67,121.52) .. (80.72,120.44) ;
\draw [shift={(143.85,144.12)}, rotate = 12.9] [fill={rgb, 255:red, 27; green, 172; blue, 102 }  ,fill opacity=1 ][line width=0.08]  [draw opacity=0] (7.14,-3.43) -- (0,0) -- (7.14,3.43) -- (4.74,0) -- cycle    ;
\draw [color={rgb, 255:red, 251; green, 18; blue, 18 }  ,draw opacity=1 ]   (145.25,99.83) ;
\draw [shift={(147,98.76)}, rotate = 148.52] [fill={rgb, 255:red, 251; green, 18; blue, 18 }  ,fill opacity=1 ][line width=0.08]  [draw opacity=0] (7.14,-3.43) -- (0,0) -- (7.14,3.43) -- (4.74,0) -- cycle    ;
\draw [color={rgb, 255:red, 0; green, 0; blue, 0 }  ,draw opacity=1 ][fill={rgb, 255:red, 0; green, 0; blue, 0 }  ,fill opacity=1 ]   (80.72,120.44) ;
\draw [shift={(80.72,120.44)}, rotate = 0] [color={rgb, 255:red, 0; green, 0; blue, 0 }  ,draw opacity=1 ][fill={rgb, 255:red, 0; green, 0; blue, 0 }  ,fill opacity=1 ][line width=0.75]      (0, 0) circle [x radius= 2.01, y radius= 2.01]   ;

\draw (218.67,114.35) node [anchor=north west][inner sep=0.75pt]  [font=\Large,color={rgb, 255:red, 27; green, 172; blue, 102 }  ,opacity=1 ]  {$\beta _{1}$};
\draw (172.87,90.35) node [anchor=north west][inner sep=0.75pt]  [font=\Large,color={rgb, 255:red, 251; green, 18; blue, 18 }  ,opacity=1 ]  {$\beta _{2}$};
\draw (113.9,122.7) node [anchor=north west][inner sep=0.75pt]  [font=\Large,color={rgb, 255:red, 43; green, 96; blue, 232 }  ,opacity=1 ]  {$\alpha $};

\end{tikzpicture}}
    \caption{Reduction to a non-separating simple closed curve. Here $\beta = \beta_2 \, \beta_1$}
    \label{fig:red2nsscc}
\end{figure}

We denote by $i(-,-)$ and $i_{alg}(-,-)$ geometric resp. algebraic intersection numbers of two simple closed curves.

\begin{lem}\label{lem:nonseparating-factorization}
Let $\alpha\subset S$ be a simple non-separating closed curve. Then {every closed curve $\beta\subset S$} can be written as a finite product
\[
\beta=\beta_1\beta_2\cdots\beta_m
\]
such that every $\beta_j$ is represented by a simple closed curve and $i(\alpha,\beta_j)\leq 1$.
\end{lem}

\begin{proof}
Cut $S$ along $\alpha$. Since $\alpha$ is non-separating, the resulting surface
\[
S_{\alpha}:=S\setminus\alpha
\]
is connected. Its boundary contains two distinguished copies $\alpha_+$ and $\alpha_-$ of $\alpha$.

Choose a properly embedded arc in $S_{\alpha}$ joining $\alpha_+$ to $\alpha_-$. After regluing, this arc becomes a simple closed curve $\tau$ satisfying
\[
i(\alpha,\tau)=1.
\]
Choose a geometric generating system for the fundamental groupoid of $S_{\alpha}$ and adjoin $\tau$. After regluing, every generator inherited from $S_{\alpha}$ is represented by a simple curve disjoint from $\alpha$, whereas $\tau$ intersects $\alpha$ once. These elements generate the fundamental group of $S$.
Therefore every closed curve is represented by a word whose individual factors are simple closed curves intersecting $\alpha$ zero or one time.
\end{proof}

A pair of simple curves intersecting once is contained in the first of our two complexity-one models which is a one-holed torus.
\begin{lem}[\hspace{-0.1mm}{\cite[Section~3.6]{Luo1999}}]
\label{lem:one-intersection-torus}
    Let $\alpha$ and $\beta$ be simple closed curves in minimal position satisfying $i(\alpha,\beta)=1$. Then a regular neighborhood $N(\alpha\cup\beta)$ of $\alpha\cup\beta$ is homeomorphic to the one-holed torus.
\end{lem}
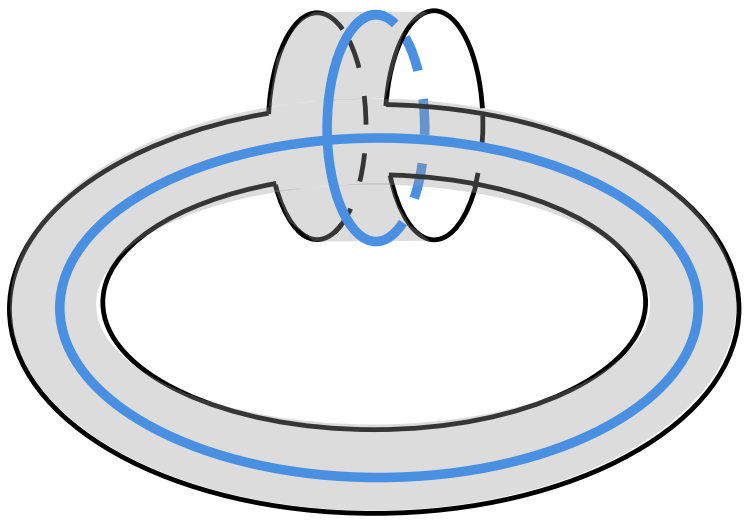
\begin{figure}[H]
    \centering
    \scalebox{1.2}{\tikzset{every picture/.style={line width=0.75pt}} 

\begin{tikzpicture}[x=0.75pt,y=0.75pt,yscale=-1,xscale=1]

\draw  [draw opacity=0][dash pattern={on 5.63pt off 4.5pt}][line width=1.5]  (108.03,36.67) .. controls (109.4,35.06) and (110.96,34.15) .. (112.61,34.15) .. controls (118.24,34.15) and (122.81,44.77) .. (122.81,57.87) .. controls (122.81,65.3) and (121.34,71.92) .. (119.05,76.27) -- (112.61,57.87) -- cycle ; \draw  [color={rgb, 255:red, 74; green, 144; blue, 226 }  ,draw opacity=1 ][dash pattern={on 5.63pt off 4.5pt}][line width=1.5]  (108.03,36.67) .. controls (109.4,35.06) and (110.96,34.15) .. (112.61,34.15) .. controls (118.24,34.15) and (122.81,44.77) .. (122.81,57.87) .. controls (122.81,65.3) and (121.34,71.92) .. (119.05,76.27) ;  
\draw  [draw opacity=0] (90.17,54.94) .. controls (90.72,43.03) and (95.05,33.76) .. (100.32,33.76) .. controls (102.27,33.76) and (104.09,35.03) .. (105.64,37.23) -- (100.32,57.48) -- cycle ; \draw   (90.17,54.94) .. controls (90.72,43.03) and (95.05,33.76) .. (100.32,33.76) .. controls (102.27,33.76) and (104.09,35.03) .. (105.64,37.23) ;  
\draw  [draw opacity=0][dash pattern={on 4.5pt off 4.5pt}] (107.04,39.63) .. controls (109.18,43.98) and (110.53,50.36) .. (110.53,57.48) .. controls (110.53,70.57) and (105.96,81.19) .. (100.32,81.19) .. controls (98.89,81.19) and (97.53,80.51) .. (96.29,79.27) -- (100.32,57.48) -- cycle ; \draw  [dash pattern={on 4.5pt off 4.5pt}] (107.04,39.63) .. controls (109.18,43.98) and (110.53,50.36) .. (110.53,57.48) .. controls (110.53,70.57) and (105.96,81.19) .. (100.32,81.19) .. controls (98.89,81.19) and (97.53,80.51) .. (96.29,79.27) ;  
\draw  [draw opacity=0] (114.69,53.28) .. controls (115.47,41.97) and (119.68,33.33) .. (124.77,33.33) .. controls (129.92,33.33) and (134.18,42.2) .. (134.87,53.73) -- (124.77,57.05) -- cycle ; \draw   (114.69,53.28) .. controls (115.47,41.97) and (119.68,33.33) .. (124.77,33.33) .. controls (129.92,33.33) and (134.18,42.2) .. (134.87,53.73) ;  
\draw  [draw opacity=0] (105.38,78.08) .. controls (103.89,80.06) and (102.16,81.19) .. (100.32,81.19) .. controls (96.62,81.19) and (93.37,76.6) .. (91.58,69.74) -- (100.32,57.48) -- cycle ; \draw   (105.38,78.08) .. controls (103.89,80.06) and (102.16,81.19) .. (100.32,81.19) .. controls (96.62,81.19) and (93.37,76.6) .. (91.58,69.74) ;  
\draw  [draw opacity=0] (133.6,69.51) .. controls (131.83,76.53) and (128.55,81.23) .. (124.79,81.23) .. controls (120.74,81.23) and (117.24,75.75) .. (115.59,67.81) -- (124.79,57.52) -- cycle ; \draw   (133.6,69.51) .. controls (131.83,76.53) and (128.55,81.23) .. (124.79,81.23) .. controls (120.74,81.23) and (117.24,75.75) .. (115.59,67.81) ;  
\draw  [draw opacity=0] (114.77,52.96) .. controls (155.72,53.68) and (188.51,72.5) .. (188.53,95.63) .. controls (188.55,119.24) and (154.41,138.41) .. (112.28,138.44) .. controls (70.15,138.47) and (35.99,119.35) .. (35.97,95.74) .. controls (35.96,76.43) and (58.78,60.1) .. (90.14,54.77) -- (112.25,95.69) -- cycle ; \draw   (114.77,52.96) .. controls (155.72,53.68) and (188.51,72.5) .. (188.53,95.63) .. controls (188.55,119.24) and (154.41,138.41) .. (112.28,138.44) .. controls (70.15,138.47) and (35.99,119.35) .. (35.97,95.74) .. controls (35.96,76.43) and (58.78,60.1) .. (90.14,54.77) ;  
\draw  [draw opacity=0] (115.32,67.67) .. controls (145.23,68.4) and (168.99,80.01) .. (169,94.24) .. controls (169.01,108.96) and (143.61,120.91) .. (112.27,120.93) .. controls (80.93,120.95) and (55.51,109.04) .. (55.5,94.32) .. controls (55.49,82.99) and (70.54,73.31) .. (91.76,69.43) -- (112.25,94.28) -- cycle ; \draw   (115.32,67.67) .. controls (145.23,68.4) and (168.99,80.01) .. (169,94.24) .. controls (169.01,108.96) and (143.61,120.91) .. (112.27,120.93) .. controls (80.93,120.95) and (55.51,109.04) .. (55.5,94.32) .. controls (55.49,82.99) and (70.54,73.31) .. (91.76,69.43) ;  
\draw  [draw opacity=0][dash pattern={on 4.5pt off 4.5pt}] (134.95,55.31) .. controls (134.96,55.89) and (134.97,56.46) .. (134.97,57.05) .. controls (134.97,61.93) and (134.34,66.47) .. (133.25,70.24) -- (124.77,57.05) -- cycle ; \draw  [dash pattern={on 4.5pt off 4.5pt}] (134.95,55.31) .. controls (134.96,55.89) and (134.97,56.46) .. (134.97,57.05) .. controls (134.97,61.93) and (134.34,66.47) .. (133.25,70.24) ;  
\draw  [draw opacity=0][fill={rgb, 255:red, 155; green, 155; blue, 155 }  ,fill opacity=0.35 ,even odd rule] (54.09,94.77) .. controls (54.09,80.92) and (80.03,69.69) .. (112.03,69.69) .. controls (144.03,69.69) and (169.96,80.92) .. (169.96,94.77) .. controls (169.96,108.62) and (144.03,119.85) .. (112.03,119.85) .. controls (80.03,119.85) and (54.09,108.62) .. (54.09,94.77)(36.1,94.77) .. controls (36.1,70.98) and (70.09,51.7) .. (112.03,51.7) .. controls (153.96,51.7) and (187.96,70.98) .. (187.96,94.77) .. controls (187.96,118.56) and (153.96,137.84) .. (112.03,137.84) .. controls (70.09,137.84) and (36.1,118.56) .. (36.1,94.77) ;
\draw  [draw opacity=0][fill={rgb, 255:red, 155; green, 155; blue, 155 }  ,fill opacity=0.35 ] (99.67,33.6) -- (123.67,33.6) -- (118.67,36.77) -- (114.57,51.57) -- (107.18,51.9) -- (98.88,52.29) -- (90.14,53.42) -- (91.83,43.43) -- (95.83,36.6) -- (97.14,35.14) -- cycle ;
\draw  [draw opacity=0][line width=1.5]  (125.69,60.55) .. controls (156.6,63.63) and (179.99,78.05) .. (180,95.39) .. controls (180.01,115) and (150.14,130.91) .. (113.27,130.94) .. controls (76.41,130.96) and (46.51,115.09) .. (46.5,95.48) .. controls (46.49,75.88) and (76.36,59.96) .. (113.22,59.94) .. controls (117.48,59.94) and (121.64,60.14) .. (125.68,60.55) -- (113.25,95.44) -- cycle ; \draw  [color={rgb, 255:red, 74; green, 144; blue, 226 }  ,draw opacity=1 ][line width=1.5]  (125.69,60.55) .. controls (156.6,63.63) and (179.99,78.05) .. (180,95.39) .. controls (180.01,115) and (150.14,130.91) .. (113.27,130.94) .. controls (76.41,130.96) and (46.51,115.09) .. (46.5,95.48) .. controls (46.49,75.88) and (76.36,59.96) .. (113.22,59.94) .. controls (117.48,59.94) and (121.64,60.14) .. (125.68,60.55) ;  
\draw  [draw opacity=0][fill={rgb, 255:red, 155; green, 155; blue, 155 }  ,fill opacity=0.35 ] (115.8,69.4) -- (117.17,73.93) -- (119.67,78.1) -- (123.83,81.43) -- (99.67,81.6) -- (94.33,77.27) -- (91.67,70.93) -- (104.5,69.89) -- (110.14,69.4) -- cycle ;
\draw  [draw opacity=0][line width=1.5]  (118.26,77.63) .. controls (116.64,80.13) and (114.7,81.59) .. (112.61,81.59) .. controls (106.97,81.59) and (102.4,70.97) .. (102.4,57.87) .. controls (102.4,44.77) and (106.97,34.15) .. (112.61,34.15) .. controls (114.04,34.15) and (115.4,34.84) .. (116.64,36.08) -- (112.61,57.87) -- cycle ; \draw  [color={rgb, 255:red, 74; green, 144; blue, 226 }  ,draw opacity=1 ][line width=1.5]  (118.26,77.63) .. controls (116.64,80.13) and (114.7,81.59) .. (112.61,81.59) .. controls (106.97,81.59) and (102.4,70.97) .. (102.4,57.87) .. controls (102.4,44.77) and (106.97,34.15) .. (112.61,34.15) .. controls (114.04,34.15) and (115.4,34.84) .. (116.64,36.08) ;

\end{tikzpicture}}
    \caption{A neighborhood homeomorphic to one-holed torus}
    \label{fig:stotorus}
\end{figure}

Thus the pairs of simple representatives with positive geometric intersection arising in the non-separating case have one-holed torus neighbourhoods. Terms with zero geometric intersection remain part of the double-bracket expansion.

\subsection{The separating case}
We now consider two simple separating closed curves. The next lemma is the topological factorization required for the four-holed sphere reduction.
\begin{figure}[H]
    \centering
    \scalebox{1.1}{\tikzset{every picture/.style={line width=0.75pt}} 

\begin{tikzpicture}[x=0.75pt,y=0.75pt,yscale=-1,xscale=1]

\draw [color={rgb, 255:red, 43; green, 96; blue, 232 }  ,draw opacity=1 ] [dash pattern={on 4.5pt off 4.5pt}]  (139.4,230.19) .. controls (161.5,228.69) and (160.91,139.72) .. (143.86,144.47) ;
\draw   (220.18,226.64) .. controls (223.13,230.46) and (218.75,238.78) .. (210.41,245.23) .. controls (202.06,251.68) and (192.91,253.82) .. (189.96,250.01) .. controls (187.01,246.2) and (191.39,237.88) .. (199.73,231.42) .. controls (208.08,224.97) and (217.23,222.83) .. (220.18,226.64) -- cycle ;
\draw [color={rgb, 255:red, 0; green, 0; blue, 0 }  ,draw opacity=1 ][fill={rgb, 255:red, 0; green, 0; blue, 0 }  ,fill opacity=1 ]   (199.73,231.42) ;
\draw [shift={(199.73,231.42)}, rotate = 0] [color={rgb, 255:red, 0; green, 0; blue, 0 }  ,draw opacity=1 ][fill={rgb, 255:red, 0; green, 0; blue, 0 }  ,fill opacity=1 ][line width=0.75]      (0, 0) circle [x radius= 2.01, y radius= 2.01]   ;

\draw    (92.39,250.04) .. controls (119.6,224.19) and (166.6,223.79) .. (190.7,250.97) ;
\draw   (62.09,147.69) .. controls (59.18,143.93) and (63.58,135.65) .. (71.93,129.2) .. controls (80.27,122.74) and (89.4,120.56) .. (92.31,124.32) .. controls (95.21,128.09) and (90.81,136.37) .. (82.46,142.82) .. controls (74.12,149.27) and (64.99,151.45) .. (62.09,147.69) -- cycle ;
\draw [color={rgb, 255:red, 0; green, 0; blue, 0 }  ,draw opacity=1 ][fill={rgb, 255:red, 0; green, 0; blue, 0 }  ,fill opacity=1 ]   (82.46,142.82) ;
\draw [shift={(82.46,142.82)}, rotate = 0] [color={rgb, 255:red, 0; green, 0; blue, 0 }  ,draw opacity=1 ][fill={rgb, 255:red, 0; green, 0; blue, 0 }  ,fill opacity=1 ][line width=0.75]      (0, 0) circle [x radius= 2.01, y radius= 2.01]   ;

\draw   (189.02,125.31) .. controls (191.74,121.43) and (200.95,123.19) .. (209.59,129.24) .. controls (218.23,135.29) and (223.03,143.34) .. (220.31,147.22) .. controls (217.6,151.1) and (208.39,149.35) .. (199.75,143.3) .. controls (191.11,137.25) and (186.3,129.19) .. (189.02,125.31) -- cycle ;
\draw [color={rgb, 255:red, 0; green, 0; blue, 0 }  ,draw opacity=1 ][fill={rgb, 255:red, 0; green, 0; blue, 0 }  ,fill opacity=1 ]   (199.75,143.3) ;
\draw [shift={(199.75,143.3)}, rotate = 0] [color={rgb, 255:red, 0; green, 0; blue, 0 }  ,draw opacity=1 ][fill={rgb, 255:red, 0; green, 0; blue, 0 }  ,fill opacity=1 ][line width=0.75]      (0, 0) circle [x radius= 2.01, y radius= 2.01]   ;

\draw    (189.8,124.2) .. controls (162.59,150.05) and (115.59,150.45) .. (91.49,123.27) ;
\draw    (220.92,227.6) .. controls (194.84,200.61) and (194.19,170.62) .. (221.17,146.29) ;
\draw    (61.26,146.82) .. controls (87.37,173.78) and (88.05,203.77) .. (61.1,228.13) ;
\draw    (93.17,185.24) .. controls (100.85,195.68) and (119.76,194.16) .. (124.05,184.9) ;
\draw    (98,188.83) .. controls (107.98,179.14) and (119.09,186.63) .. (120.27,189.43) ;

\draw    (161.57,185.23) .. controls (169.25,195.67) and (188.16,194.15) .. (192.45,184.89) ;
\draw    (166.4,188.82) .. controls (176.38,179.14) and (187.49,186.62) .. (188.67,189.42) ;

\draw [color={rgb, 255:red, 43; green, 96; blue, 232 }  ,draw opacity=1 ]   (82.45,230.95) .. controls (112.14,226.76) and (126.14,219.9) .. (139.4,230.19) ;
\draw [shift={(107.57,226.58)}, rotate = 350.53] [fill={rgb, 255:red, 43; green, 96; blue, 232 }  ,fill opacity=1 ][line width=0.08]  [draw opacity=0] (7.14,-3.43) -- (0,0) -- (7.14,3.43) -- (4.74,0) -- cycle    ;
\draw [color={rgb, 255:red, 27; green, 172; blue, 102 }  ,draw opacity=1 ]   (82.45,230.95) .. controls (80.32,226.17) and (91.5,216.19) .. (86.25,195.69) .. controls (81.32,176.42) and (92.95,165.76) .. (105.57,158.53) ;
\draw [shift={(108,157.19)}, rotate = 151.76] [fill={rgb, 255:red, 27; green, 172; blue, 102 }  ,fill opacity=1 ][line width=0.08]  [draw opacity=0] (7.14,-3.43) -- (0,0) -- (7.14,3.43) -- (4.74,0) -- cycle    ;
\draw [color={rgb, 255:red, 27; green, 172; blue, 102 }  ,draw opacity=1 ]   (105.5,158.19) .. controls (121.5,151.44) and (171.57,139.33) .. (205.29,164.76) ;
\draw [color={rgb, 255:red, 27; green, 172; blue, 102 }  ,draw opacity=1 ] [dash pattern={on 4.5pt off 4.5pt}]  (94.43,179.04) .. controls (134.43,149.04) and (197.29,176.33) .. (205.43,165.76) ;
\draw [color={rgb, 255:red, 27; green, 172; blue, 102 }  ,draw opacity=1 ] [dash pattern={on 4.5pt off 4.5pt}]  (91.29,183.9) .. controls (79.29,204.76) and (159.86,215.9) .. (202.43,200.76) ;
\draw [color={rgb, 255:red, 27; green, 172; blue, 102 }  ,draw opacity=1 ]   (82.45,230.95) .. controls (143.75,200.94) and (192.32,225.62) .. (203.75,202.19) ;
\draw [color={rgb, 255:red, 27; green, 172; blue, 102 }  ,draw opacity=1 ]   (178.4,213.59) -- (176.56,213.69) ;
\draw [shift={(173.56,213.84)}, rotate = 356.96] [fill={rgb, 255:red, 27; green, 172; blue, 102 }  ,fill opacity=1 ][line width=0.08]  [draw opacity=0] (7.14,-3.43) -- (0,0) -- (7.14,3.43) -- (4.74,0) -- cycle    ;
\draw [color={rgb, 255:red, 27; green, 172; blue, 102 }  ,draw opacity=1 ]   (166.64,165.46) -- (164.58,165.37) ;
\draw [shift={(161.59,165.23)}, rotate = 2.6] [fill={rgb, 255:red, 27; green, 172; blue, 102 }  ,fill opacity=1 ][line width=0.08]  [draw opacity=0] (7.14,-3.43) -- (0,0) -- (7.14,3.43) -- (4.74,0) -- cycle    ;
\draw [color={rgb, 255:red, 27; green, 172; blue, 102 }  ,draw opacity=1 ]   (134.82,206.91) ;
\draw [shift={(134.82,206.91)}, rotate = 188.28] [fill={rgb, 255:red, 27; green, 172; blue, 102 }  ,fill opacity=1 ][line width=0.08]  [draw opacity=0] (7.14,-3.43) -- (0,0) -- (7.14,3.43) -- (4.74,0) -- cycle    ;
\draw [color={rgb, 255:red, 43; green, 96; blue, 232 }  ,draw opacity=1 ]   (82.45,230.95) .. controls (144.71,195.9) and (124.26,172.07) .. (143.86,144.47) ;
\draw [shift={(125.32,193.32)}, rotate = 121.61] [fill={rgb, 255:red, 43; green, 96; blue, 232 }  ,fill opacity=1 ][line width=0.08]  [draw opacity=0] (7.14,-3.43) -- (0,0) -- (7.14,3.43) -- (4.74,0) -- cycle    ;
\draw   (93.2,248.89) .. controls (90.5,252.74) and (81.31,250.96) .. (72.67,244.91) .. controls (64.03,238.86) and (59.21,230.83) .. (61.91,226.97) .. controls (64.61,223.12) and (73.81,224.9) .. (82.45,230.95) .. controls (91.09,237) and (95.9,245.03) .. (93.2,248.89) -- cycle ;
\draw [color={rgb, 255:red, 0; green, 0; blue, 0 }  ,draw opacity=1 ][fill={rgb, 255:red, 0; green, 0; blue, 0 }  ,fill opacity=1 ]   (82.45,230.95) ;
\draw [shift={(82.45,230.95)}, rotate = 0] [color={rgb, 255:red, 0; green, 0; blue, 0 }  ,draw opacity=1 ][fill={rgb, 255:red, 0; green, 0; blue, 0 }  ,fill opacity=1 ][line width=0.75]      (0, 0) circle [x radius= 2.01, y radius= 2.01]   ;

\draw [color={rgb, 255:red, 43; green, 96; blue, 232 }  ,draw opacity=1 ]   (156.01,179.2) -- (156,178.19) ;
\draw [shift={(156.01,179.19)}, rotate = 269.75] [fill={rgb, 255:red, 43; green, 96; blue, 232 }  ,fill opacity=1 ][line width=0.08]  [draw opacity=0] (7.14,-3.43) -- (0,0) -- (7.14,3.43) -- (4.74,0) -- cycle    ;

\draw (179.5,217.35) node [anchor=north west][inner sep=0.75pt]  [font=\Large,color={rgb, 255:red, 27; green, 172; blue, 102 }  ,opacity=1 ]  {$\beta $};
\draw (135,172.2) node [anchor=north west][inner sep=0.75pt]  [font=\Large,color={rgb, 255:red, 43; green, 96; blue, 232 }  ,opacity=1 ]  {$\alpha $};

\end{tikzpicture}}
    \hspace{20mm}
    \scalebox{1.1}{\input{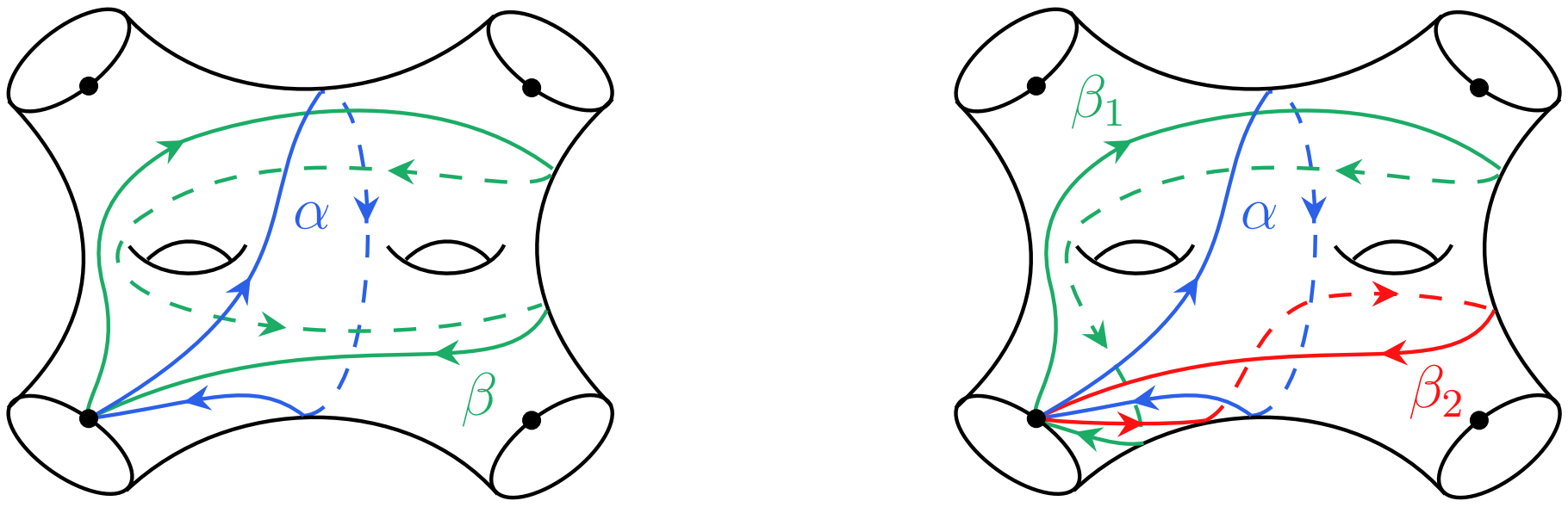}}
    \caption{Reduction to a separating simple closed curve. Here $\beta = \beta_2 \, \beta_1$}
    \label{fig:red2sscc}
\end{figure}

\begin{lem}\label{lem:separating-factorization}
Let $\alpha,\beta\subset S$ be oriented simple closed curves in minimal position. Let $N$ be a regular neighborhood of $\alpha\cup\beta$. We assume $\alpha$ to be separating in $N$ and $i(\alpha,\beta)=2m>0$. Choose $p\in\alpha\cap\beta$ as a common base point. Then, in $\pi_1(S,p)$,
\[
    \beta=\alpha^k\beta_m\cdots\beta_1,\qquad |k|\leq m-1,
\]
where each $\beta_j$ is conjugate, by a path contained in $\alpha$, to a simple closed loop $\gamma_j$ satisfying $i(\alpha,\gamma_j)=2$ and $i_{alg}(\alpha,\gamma_j)=0$. Consequently, $\beta$ is a product of at most $2m-1$ based elements whose free homotopy classes are simple and have geometric intersection number either $0$ or $2$ with $\alpha$.
\end{lem}

\begin{proof}
Without loss of generality assume $S=N$. For $m=1$, take $\beta_1=\beta$ and $k=0$. Assume $m>1$, write $S\setminus\alpha=S_+\sqcup S_-$, and list the intersection points in order along $\beta$ as
\[
    p_1=p,\ p_2,\ldots,p_{2m},\qquad p_{2m+1}=p_1.
\]
Let $\eta_\ell$ be the segment of $\beta$ from $p_\ell$ to $p_{\ell+1}$. Suppose the interiors of $\eta_{2j-1}$ and $\eta_{2j}$ lie in $S_+$ and $S_-$, respectively.

Set $\theta_j=\eta_{2j}\eta_{2j-1}$, and let $\kappa_j$ be the simple subarc of $\alpha$ from $p_{2j+1}$ to $p_{2j-1}$ that avoids $p_{2j}$. Then $\gamma_j=\kappa_j\theta_j$ is an embedded loop. Pushing $\kappa_j$ slightly into $S_+$ and smoothing produces a simple representative crossing $\alpha$ twice. These intersections are minimal: each $\eta_\ell$ is essential in the cut surface, by minimality of $\alpha$ and $\beta$. The two cut arcs of the perturbed $\gamma_j$ are $\eta_{2j}$ and an arc obtained from $\eta_{2j-1}$ by sliding one endpoint along $\kappa_j$, without passing the other endpoint. Hence $i(\alpha,\gamma_j)=2$. Moreover, $i_{alg}(\alpha,\gamma_j)=0$ because $\gamma_j$ lies in $N$ and $\alpha$ separates $N$.

Define transport paths along $\alpha$ by
\[
    \lambda_1=1_p,\qquad \lambda_{j+1}=\kappa_j^{-1}\lambda_j,
\]
and put $\beta_j=\lambda_j^{-1}\gamma_j\lambda_j$. Thus
\[
    \beta_j=\lambda_{j+1}^{-1}\theta_j\lambda_j,\qquad \beta_m\cdots\beta_1=\lambda_{m+1}^{-1}\theta_m\cdots\theta_1=\lambda_{m+1}^{-1}\beta.
\]
The path $\lambda_{m+1}$ is a loop on $\alpha$, hence represents $\alpha^k$ for some $k\in\mathbb Z$, proving the factorization.

Give the oriented circle $\alpha$ total length one. Each $\kappa_j^{-1}$ has signed length strictly between $-1$ and $1$, and their sum is the winding number $k$. Hence $|k|<m$, so $|k|\leq m-1$. Splitting $\alpha^k$ into $|k|$ copies of $\alpha$ or $\alpha^{-1}$ proves the last assertion.

Finally, transporting all loops along one common path from an object of $P'$ to $p$ gives the same ordered equality in $\pi_1(S,P')$. By~\eqref{eq:twisted-relative-fundamental-group} it also gives an equality in $\mathcal A(S,P)$.
\end{proof}

A pair of simple closed curves obtained in this way are contained in a four-holed sphere.

\begin{lem}[\hspace{-0.1mm}{\cite[Section~3.6]{Luo1999}}]
\label{lem:two-intersections-sphere}
Let $\alpha$ and $\beta$ be simple closed curves in minimal position such that $i(\alpha,\beta)=2$ and $i_{alg}(\alpha,\beta)=0$. Then a regular neighborhood $N(\alpha\cup\beta)$ of $\alpha\cup\beta$ is homeomorphic to the four-holed sphere. In particular, this holds if $\alpha$ or $\beta$ is separating.
\end{lem}

\begin{figure}[H]
    \centering
    \scalebox{1.2}{\input{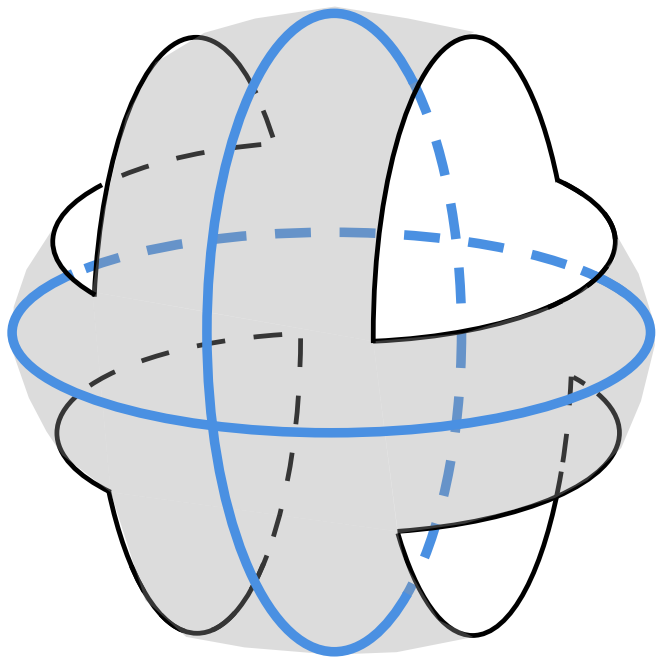}}
    \caption{A neighborhood homeomorphic to four-holed sphere}
    \label{fig:stosphere}
\end{figure}

\subsection{Locality of the double bracket}

Once the two curves are contained in a complexity-one subsurface, the double bracket can be computed there. This follows from the locality of its definition. The subsurface contains the based representatives together with their transport paths to the boundary. We use the same decoration at the common base point in the subsurface and in $S$.

\begin{lem}\label{lem:subsurface-locality}
Let $\iota\colon (F,P_F)\hookrightarrow (S,P)$ be an orientation preserving embedding of marked decorated surfaces  with $\iota^{-1}(P)=P_F$. Suppose that two curves $\alpha,\beta$ are based at $P_F$. 

Then the induced homomorphism of surface algebras
\[
\iota_*\colon\mathcal A(F,P_F)\longrightarrow \mathcal A(S,P)
\]
preserves the double bracket:
\[
\dpbr{\iota_*\alpha,\iota_*\beta}_S = (\iota_*\otimes\iota_*)\dpbr{\alpha,\beta}_F
\]
for all $\alpha,\beta\in \mathcal A(F,P_F)$.

Note that this statement holds also in the case when not all boundary components of $F$ have marked points. Auxiliary marked points may be added on the remaining boundary components of $F$ without changing the bracket computation.
\end{lem}

\begin{proof}
The double bracket is defined by local intersection configurations of representatives of the two curves and is then extended by the product rule. The local intersection data of two curves contained in $F$ are the same if the curves are considered in $F$ or in $S$. The inclusion therefore preserves every local contribution.
\end{proof}

\subsection{The reduction theorem}
Combining the preceding factorizations with locality gives the desired reduction to the two calculations in Sections~\ref{sec:torus} and~\ref{sec:sphere}.

\begin{thm}\label{thm:reduction-complexity-one}
Let $\alpha$ and $\beta$ be arbitrary closed curves on $S$. The brackets
\begin{align}
    &&
    \pbr{T_\alpha, T_\beta},
    &&
    \pbr{T_\alpha, D_\beta},
    &&
    \pbr{D_{\alpha}, D_\beta}
    &&
\end{align}
are completely determined by
\begin{enumerate}
    \item the double Leibniz rules;
    \item the double brackets of simple closed curves supported on $\Sigma_{1,1}$;
    \item the double brackets of simple closed curves supported on $\Sigma_{0,4}$.
\end{enumerate}
More precisely, the pairwise factorizations in Lemmas~\ref{lem:nonseparating-factorization} and~\ref{lem:separating-factorization} reduce positive geometric intersections of simple representatives to the following two configurations:
\begin{enumerate}
    \item a pair of simple closed curves intersecting once and contained
    in a copy of $\Sigma_{1,1}$;
    \item a pair of simple closed curves intersecting twice and contained
    in a copy of $\Sigma_{0,4}$.
\end{enumerate}
\end{thm}

\begin{proof}
By Lemma~\ref{lem:splitting-self-intersection}, write
\[
\alpha=\alpha_1\cdots\alpha_r,
\qquad
\beta=\beta_1\cdots\beta_s,
\]
where every $\alpha_i$ and $\beta_j$ is represented by a simple closed curve. Corollary~\ref{cor:trace_double_bracket} expresses $\{T_\alpha,T_\beta\}$ in terms of the elementary double brackets $\dpbr{\alpha_i,\beta_j}$. Fix such a pair.

If $i(\alpha_i,\beta_j)=0$, their free homotopy classes admit disjoint representatives. We nevertheless retain the double bracket $\dpbr{\alpha_i,\beta_j}$ of the chosen based elements. To compute it, we apply the double Leibniz rules. Notice that the equality $\{T_{\alpha_i},T_{\beta_j}\}=0$ does not justify omitting this tensor from the product expansion. 

For simple based representatives $\alpha,\beta$ with disjoint interiors and $i(\alpha,\beta)=0$, denote the outgoing and incoming ends by $o_\alpha,i_\alpha$ and $o_\beta,i_\beta$, ordered along the oriented decoration. Summing the four endpoint contributions gives
\[
\dpbr{\alpha,\beta}=\frac12\bigl(\beta\otimes\alpha+\alpha\otimes\beta-\beta\alpha\otimes1-1\otimes\alpha\beta\bigr)
\]
if $o_\alpha<i_\alpha<o_\beta<i_\beta$, and
\[
\dpbr{\alpha,\beta}=\frac12\bigl(\beta\otimes\alpha-\alpha\otimes\beta+\beta\alpha\otimes1-1\otimes\alpha\beta\bigr)
\]
if $o_\alpha<o_\beta<i_\beta<i_\alpha$. The remaining orders follow by double skew-symmetry and the inverse rules. Taking two parallel copies representing the same element in the second formula gives the self bracket.

Suppose that at least one of the two curves is non-separating. After possibly interchanging the curves, assume that $\alpha_i$ is non-separating. By Lemma~\ref{lem:nonseparating-factorization}, we can factor
\[
\beta_j=\gamma_1\cdots\gamma_k
\]
so that every $\gamma_l$ is simple and $i(\alpha_i,\gamma_l)\leq 1$. Applying the double Leibniz rules once more, we retain the terms with $i(\alpha_i,\gamma_l)=0$ as above. For the remaining pairs, $i(\alpha_i,\gamma_l)=1$. Their simple representatives in minimal position have a regular neighbourhood homeomorphic to $\Sigma_{1,1}$ by Lemma~~\ref{lem:one-intersection-torus}.

In the separating case, apply Lemma~\ref{lem:separating-factorization} to simple representatives in minimal position, using the common base point and transport paths specified in the lemma. The resulting factorization contains factors with geometric intersection two and a power of the separating curve. We retain this power, together with all conjugations needed to recover the original based elements, in the double Leibniz expansion. By Lemma~\ref{lem:two-intersections-sphere}, the pairs of simple representatives with geometric intersection two have regular neighbourhoods homeomorphic~to~$\Sigma_{0,4}$.

Whenever the chosen based representatives and their endpoint data satisfy the hypotheses of Lemma~\ref{lem:subsurface-locality}, their double bracket may be computed in the corresponding complexity-one subsurface. We apply $\mathrm{tr}\circ\rho\circ\mu$ only after evaluating the complete tensor expansion, including all terms associated with zero geometric intersection and the chosen transport data. The brackets involving determinants are obtained from the induced bracket on matrix entries by applying the ordinary Leibniz rule to the determinant polynomial.
\end{proof}

\subsection{The \texorpdfstring{$\mathrm{GL}_2$}{GL2} case}

For $\mathrm{GL}_2$-representations, the result of Theorem~\ref{thm:reduction-complexity-one} can be reduced further using the Cayley--Hamilton identity. For any $M\in\mathrm{GL}_2(\mathbb C)$,
\[
M^{-1}=\det(M)^{-1}\bigl(\operatorname{tr}(M)I-M\bigr).
\]
Consequently, for arbitrary $U,V\in\mathrm{GL}_2(\mathbb C)$,
\begin{equation}
\label{eq:GL2-trace-reduction}
\operatorname{tr}(UV^{-1})
=
\det(V)^{-1}
\left(
\operatorname{tr}(U)\operatorname{tr}(V)
-
\operatorname{tr}(UV)
\right).
\end{equation}
The determinant functions satisfy
\begin{equation}
\label{eq:det-multiplicativity}
\det(UV)=\det(U)\det(V).
\end{equation}
Thus the reduction gives an explicit finite procedure.
\begin{corl}\label{cor:GL2-reduction-algorithm}
Let $\rho\colon\pi_1(S)\to\mathrm{GL}_2(\mathbb C)$ be a representation. The bracket of arbitrary trace functions $\{T_\alpha,T_\beta\}$ can be computed from the one-holed torus and four-holed sphere double brackets by the following finite procedure:
\begin{enumerate}
    \item factor $\alpha$ and $\beta$ into simple closed curves;
    \item apply the factorizations in Lemmas~\ref{lem:nonseparating-factorization} and \ref{lem:separating-factorization}, retaining the complete ordered products, including factors with zero geometric intersection;
    \item compute the full double brackets using the double Leibniz rules, using the $\Sigma_{1,1}$ and $\Sigma_{0,4}$ calculations whenever the hypotheses of Lemma~\ref{lem:subsurface-locality} are satisfied;
    \item substitute these double brackets using Corollary \ref{cor:trace_double_bracket};
    \item reduce the resulting trace words using \eqref{eq:GL2-trace-reduction}, and reduce determinant words using
    \eqref{eq:det-multiplicativity}.
\end{enumerate}
The calculations on $\Sigma_{1,1}$ and $\Sigma_{0,4}$ provide the two positive-intersection models in this procedure.
\end{corl}

    \appendix
\section{Double brackets on the double covering of \texorpdfstring{$\Sigma_{1,1}$}{S11}}
\label{app:torus_br}
\begin{align}
    \dpbr{\alpha_2, \alpha_1}
    &= \tfrac12 \alpha_2 \otimes \alpha_1 - \tfrac12 \alpha_1 \otimes \alpha_2,
    &
    \dpbr{\beta_1, \alpha_1}
    &= \tfrac12 \beta_1 \otimes \alpha_1 + \tfrac12 \alpha_1 \otimes \beta_1,
    &
    \dpbr{\beta_2, \alpha_1}
    &= \tfrac12 \beta_2 \otimes \alpha_1 - \tfrac12 \alpha_1 \otimes \beta_2,
    \\
    \dpbr{\gamma_1, \alpha_1}
    &= \tfrac12 \gamma_1 \otimes \alpha_1 - \tfrac12 \alpha_1 \otimes \gamma_1,
    &
    \dpbr{\gamma_2, \alpha_1}
    &= \tfrac12 \gamma_2 \otimes \alpha_1 + \tfrac12 \alpha_1 \otimes \gamma_2,
    & 
    \dpbr{\delta_1, \alpha_1}
    &= \tfrac12 \delta_1 \otimes \alpha_1 + \tfrac12 \alpha_1 \otimes \delta_1,
    \\
    \dpbr{\delta_2, \alpha_1}
    &= \tfrac12 \delta_2 \otimes \alpha_1 + \tfrac12 \alpha_1 \otimes \delta_2,
    &
    \dpbr{\beta_1, \alpha_2}
    &= -\tfrac12 \beta_1 \otimes \alpha_2 + \tfrac12 \alpha_2 \otimes \beta_1,
    &
    \dpbr{\beta_2, \alpha_2}
    &= \tfrac12 \beta_2 \otimes \alpha_2 + \tfrac12 \alpha_2 \otimes \beta_2,
    \\
    \dpbr{\gamma_1, \alpha_2}
    &= \tfrac12 \gamma_1 \otimes \alpha_2 + \tfrac12 \alpha_2 \otimes \gamma_1,
    &
    \dpbr{\gamma_2, \alpha_2}
    &= - \tfrac12 \gamma_2 \otimes \alpha_2 + \tfrac12 \alpha_2 \otimes \gamma_2,
    &
    \dpbr{\delta_1, \alpha_2}
    &= \tfrac12 \delta_1 \otimes \alpha_2 + \tfrac12 \alpha_2 \otimes \delta_1,
    \\
    \dpbr{\delta_2, \alpha_2}
    &= \tfrac12 \delta_2 \otimes \alpha_2 + \tfrac12 \alpha_2 \otimes \delta_2,
    &
    \dpbr{\beta_2, \beta_1}
    &= \tfrac12 \beta_2 \otimes \beta_1 - \tfrac12 \beta_1 \otimes \beta_2,
    &
    \dpbr{\gamma_1, \beta_1}
    &= \tfrac12 \gamma_1 \otimes \beta_1 - \tfrac12 \beta_1 \otimes \gamma_1,
    \\
    \dpbr{\gamma_2, \beta_1}
    &= - \tfrac12 \gamma_2 \otimes \beta_1 - \tfrac12 \beta_1 \otimes \gamma_2,
    &
    \dpbr{\delta_1, \beta_1}
    &= \tfrac12 \delta_1 \otimes \beta_1 - \tfrac12 \beta_1 \otimes \delta_1,
    &
    \dpbr{\delta_2, \beta_1}
    &= \tfrac12 \delta_2 \otimes \beta_1 + \tfrac12 \beta_1 \otimes \delta_2,
    \\
    \dpbr{\gamma_1, \beta_2}
    &= - \tfrac12 \gamma_1 \otimes \beta_2 - \tfrac12 \beta_2 \otimes \gamma_1,
    &
    \dpbr{\gamma_2, \beta_2}
    &= - \tfrac12 \gamma_2 \otimes \beta_2 + \tfrac12 \beta_2 \otimes \gamma_2,
    &
    \dpbr{\delta_1, \beta_2}
    &= \tfrac12 \delta_1 \otimes \beta_2 + \tfrac12 \beta_2 \otimes \delta_1,
    \\
    \dpbr{\delta_2, \beta_2}
    &= - \tfrac12 \delta_2 \otimes \beta_2 + \tfrac12 \beta_2 \otimes \delta_2,
    &
    \dpbr{\gamma_2, \gamma_1}
    &= - \tfrac12 \gamma_2 \otimes \gamma_1 + \tfrac12 \gamma_1 \otimes \gamma_2,
    &
    \dpbr{\delta_1, \gamma_1}
    &= \tfrac12 \delta_1\otimes \gamma_1 + \tfrac12 \gamma_1 \otimes \delta_1,
    \\
    \dpbr{\delta_2, \gamma_1}
    &= -\tfrac12 \delta_2 \otimes \gamma_1 + \tfrac12 \gamma_1 \otimes \delta_2,
    &
    \dpbr{\delta_1, \gamma_2}
    &= \tfrac12 \delta_1 \otimes \gamma_2 - \tfrac12 \gamma_2 \otimes \delta_1,
    &
    \dpbr{\delta_2, \gamma_2}
    &= \tfrac12 \delta_2 \otimes \gamma_2 + \tfrac12 \gamma_2 \otimes \delta_2,
    \\
    \dpbr{\delta_2, \delta_1}
    &=  -\tfrac12 \delta_2 \otimes \delta_1 + \tfrac12 \delta_1 \otimes \delta_2
    .
\end{align}

\section{Double brackets on double covering of \texorpdfstring{$\Sigma_{0,4}$}{S04}}
\label{app:sphere_br}
\begin{align}
    \dpbr{\alpha_{1},\partial^1_1}
    &= \tfrac12 \alpha_{1} \otimes \partial^1_1,
    &
    \dpbr{\partial^1_1,\alpha_{2}}
    &= \tfrac12 \alpha_{2} \otimes \partial^1_1,
    &
    \dpbr{\partial^1_1,\delta_{1}}
    &= \tfrac12 \delta_{1} \otimes \partial^1_1,
    \\
    \dpbr{\delta_{2},\partial^1_1}
    &= \tfrac12 \delta_{2} \otimes \partial^1_1,
    &
    \dpbr{\theta_{1},\partial^1_1}
    &= \tfrac12 \theta_{1} \otimes \partial^1_1,
    &
    \dpbr{\partial^1_1,\theta_{2}}
    &= \tfrac12 \theta_{2} \otimes \partial^1_1,
    \\
    \dpbr{\partial^1_1,\epsilon_{1}}
    &= \tfrac12 \epsilon_{1} \otimes \partial^1_1,
    &
    \dpbr{\epsilon_{2},\partial^1_1}
    &= \tfrac12 \epsilon_{2} \otimes \partial^1_1,
    &
    \dpbr{\zeta_{1},\partial^1_1}
    &= \tfrac12 \zeta_{1} \otimes \partial^1_1,
    \\
    \dpbr{\partial^1_1,\zeta_{2}}
    &= \tfrac12 \zeta_{2} \otimes \partial^1_1,
    &
    \dpbr{\partial^1_2,\alpha_{1}}
    &= \tfrac12 \partial^1_2 \otimes \alpha_{1},
    &
    \dpbr{\alpha_{2},\partial^1_2}
    &= \tfrac12 \partial^1_2 \otimes \alpha_{2},
    \\
    \dpbr{\delta_{1},\partial^1_2}
    &= \tfrac12 \partial^1_2 \otimes \delta_{1},
    &
    \dpbr{\partial^1_2,\delta_{2}}
    &= \tfrac12 \partial^1_2 \otimes \delta_{2},
    &
    \dpbr{\partial^1_2,\theta_{1}}
    &= \tfrac12 \partial^1_2 \otimes \theta_{1},
    \\
    \dpbr{\theta_{2},\partial^1_2}
    &= \tfrac12 \partial^1_2 \otimes \theta_{2},
    &
    \dpbr{\epsilon_{1},\partial^1_2}
    &= \tfrac12 \partial^1_2 \otimes \epsilon_{1},
    &
    \dpbr{\partial^1_2,\epsilon_{2}}
    &= \tfrac12 \partial^1_2 \otimes \epsilon_{2},
    \\
    \dpbr{\partial^1_2,\zeta_{1}}
    &= \tfrac12 \partial^1_2 \otimes \zeta_{1},
    &
    \dpbr{\zeta_{2},\partial^1_2}
    &= \tfrac12 \partial^1_2 \otimes \zeta_{2},
    &
    \dpbr{\partial^2_1,\alpha_{1}}
    &= \tfrac12 \alpha_{1} \otimes \partial^2_1,
    \\
    \dpbr{\alpha_{2},\partial^2_1}
    &= \tfrac12 \alpha_{2} \otimes \partial^2_1,
    &
    \dpbr{\partial^2_1,\beta_{1}}
    &= \tfrac12 \beta_{1} \otimes \partial^2_1,
    &
    \dpbr{\beta_{2},\partial^2_1}
    &= \tfrac12 \beta_{2} \otimes \partial^2_1,
    \\
    \dpbr{\partial^2_1,\theta_{1}}
    &= \tfrac12 \theta_{1} \otimes \partial^2_1,
    &
    \dpbr{\theta_{2},\partial^2_1}
    &= \tfrac12 \theta_{2} \otimes \partial^2_1,
    &
    \dpbr{\epsilon_{1},\partial^2_1}
    &= \tfrac12 \epsilon_{1} \otimes \partial^2_1,
    \\
    \dpbr{\partial^2_1,\epsilon_{2}}
    &= \tfrac12 \epsilon_{2} \otimes \partial^2_1,
    &
    \dpbr{\lambda_{1},\partial^2_1}
    &= \tfrac12 \lambda_{1} \otimes \partial^2_1,
    &
    \dpbr{\partial^2_1,\lambda_{2}}
    &= \tfrac12 \lambda_{2} \otimes \partial^2_1,
    \\
    \dpbr{\alpha_{1},\partial^2_2}
    &= \tfrac12 \partial^2_2 \otimes \alpha_{1},
    &
    \dpbr{\partial^2_2,\alpha_{2}}
    &= \tfrac12 \partial^2_2 \otimes \alpha_{2},
    &
    \dpbr{\beta_{1},\partial^2_2}
    &= \tfrac12 \partial^2_2 \otimes \beta_{1},
    \\
    \dpbr{\partial^2_2,\beta_{2}}
    &= \tfrac12 \partial^2_2 \otimes \beta_{2},
    &
    \dpbr{\theta_{1},\partial^2_2}
    &= \tfrac12 \partial^2_2 \otimes \theta_{1},
    &
    \dpbr{\partial^2_2,\theta_{2}}
    &= \tfrac12 \partial^2_2 \otimes \theta_{2},
    \\
    \dpbr{\partial^2_2,\epsilon_{1}}
    &= \tfrac12 \partial^2_2 \otimes \epsilon_{1},
    &
    \dpbr{\epsilon_{2},\partial^2_2}
    &= \tfrac12 \partial^2_2 \otimes \epsilon_{2},
    &
    \dpbr{\partial^2_2,\lambda_{1}}
    &= \tfrac12 \partial^2_2 \otimes \lambda_{1},
    \\
    \dpbr{\lambda_{2},\partial^2_2}
    &= \tfrac12 \partial^2_2 \otimes \lambda_{2},
    &
    \dpbr{\beta_{1},\partial^3_2}
    &= \tfrac12 \beta_{1} \otimes \partial^3_2,
    &
    \dpbr{\partial^3_2,\beta_{2}}
    &= \tfrac12 \beta_{2} \otimes \partial^3_2,
    \\
    \dpbr{\partial^3_2,\gamma_{1}}
    &= \tfrac12 \gamma_{1} \otimes \partial^3_2,
    &
    \dpbr{\gamma_{2},\partial^3_2}
    &= \tfrac12 \gamma_{2} \otimes \partial^3_2,
    &
    \dpbr{\partial^3_2,\mu_{1}}
    &= \tfrac12 \mu_{1} \otimes \partial^3_2,
    \\
    \dpbr{\mu_{2},\partial^3_2}
    &= \tfrac12 \mu_{2} \otimes \partial^3_2,
    &
    \dpbr{\eta_{1},\partial^3_2}
    &= \tfrac12 \eta_{1} \otimes \partial^3_2,
    &
    \dpbr{\partial^3_2,\eta_{2}}
    &= \tfrac12 \eta_{2} \otimes \partial^3_2,
    \\
    \dpbr{\partial^3_2,\zeta_{1}}
    &= \tfrac12 \zeta_{1} \otimes \partial^3_2,
    &
    \dpbr{\zeta_{2},\partial^3_2}
    &= \tfrac12 \zeta_{2} \otimes \partial^3_2,
    &
    \dpbr{\partial^3_1,\beta_{1}}
    &= \tfrac12 \partial^3_1 \otimes \beta_{1},
    \\
    \dpbr{\beta_{2},\partial^3_1}
    &= \tfrac12 \partial^3_1 \otimes \beta_{2},
    &
    \dpbr{\gamma_{1},\partial^3_1}
    &= \tfrac12 \partial^3_1 \otimes \gamma_{1},
    &
    \dpbr{\partial^3_1,\gamma_{2}}
    &= \tfrac12 \partial^3_1 \otimes \gamma_{2},
    \\
    \dpbr{\mu_{1},\partial^3_1}
    &= \tfrac12 \partial^3_1 \otimes \mu_{1},
    &
    \dpbr{\partial^3_1,\mu_{2}}
    &= \tfrac12 \partial^3_1 \otimes \mu_{2},
    &
    \dpbr{\partial^3_1,\eta_{1}}
    &= \tfrac12 \partial^3_1 \otimes \eta_{1},
    \\
    \dpbr{\eta_{2},\partial^3_1}
    &= \tfrac12 \partial^3_1 \otimes \eta_{2},
    &
    \dpbr{\zeta_{1},\partial^3_1}
    &= \tfrac12 \partial^3_1 \otimes \zeta_{1},
    &
    \dpbr{\partial^3_1, \zeta_2}
    &= \tfrac12 \partial^3_1 \otimes \zeta_2
    \\
    \dpbr{\partial^4_2,\gamma_{1}}
    &= \tfrac12 \partial^4_2 \otimes \gamma_{1},
    &
    \dpbr{\gamma_{2},\partial^4_2}
    &= \tfrac12 \partial^4_2 \otimes \gamma_{2},
    &
    \dpbr{\partial^4_2,\delta_{1}}
    &= \tfrac12 \partial^4_2 \otimes \delta_{1},
    \\
    \dpbr{\delta_{2},\partial^4_2}
    &= \tfrac12 \partial^4_2 \otimes \delta_{2},
    &
    \dpbr{\lambda_{1},\partial^4_2}
    &= \tfrac12 \partial^4_2 \otimes \lambda_{1},
    &
    \dpbr{\partial^4_2,\lambda_{2}}
    &= \tfrac12 \partial^4_2 \otimes \lambda_{2},
    \\
    \dpbr{\partial^4_2,\mu_{1}}
    &= \tfrac12 \partial^4_2 \otimes \mu_{1},
    &
    \dpbr{\mu_{2},\partial^4_2}
    &= \tfrac12 \partial^4_2 \otimes \mu_{2},
    &
    \dpbr{\eta_{1},\partial^4_2}
    &= \tfrac12 \partial^4_2 \otimes \eta_{1},
    \\
    \dpbr{\partial^4_2,\eta_{2}}
    &= \tfrac12 \partial^4_2 \otimes \eta_{2},
    &
    \dpbr{\gamma_{1},\partial^4_1}
    &= \tfrac12 \gamma_{1} \otimes \partial^4_1,
    &
    \dpbr{\partial^4_1,\gamma_{2}}
    &= \tfrac12 \gamma_{2} \otimes \partial^4_1,
    \\
    \dpbr{\delta_{1},\partial^4_1}
    &= \tfrac12 \delta_{1} \otimes \partial^4_1,
    &
    \dpbr{\partial^4_1,\delta_{2}}
    &= \tfrac12 \delta_{2} \otimes \partial^4_1,
    &
    \dpbr{\partial^4_1,\lambda_{1}}
    &= \tfrac12 \lambda_{1} \otimes \partial^4_1,
    \\
    \dpbr{\lambda_{2},\partial^4_1}
    &= \tfrac12 \lambda_{2} \otimes \partial^4_1,
    &
    \dpbr{\mu_{1},\partial^4_1}
    &= \tfrac12 \mu_{1} \otimes \partial^4_1,
    &
    \dpbr{\partial^4_1,\mu_{2}}
    &= \tfrac12 \mu_{2} \otimes \partial^4_1,
    \\
    \dpbr{\partial^4_1,\eta_{1}}
    &= \tfrac12 \eta_{1} \otimes \partial^4_1,
    &
    \dpbr{\eta_{2},\partial^4_1}
    &= \tfrac12 \eta_{2} \otimes \partial^4_1;
    \\[2mm]
    \dpbr{\beta_{1},\alpha_{1}}
    &= \tfrac12 \alpha_{1} \otimes \beta_{1},
    &
    \dpbr{\beta_{1},\gamma_{2}}
    &= \tfrac12 \beta_{1} \otimes \gamma_{2},
    \\
    \dpbr{\beta_{1},\theta_{1}}
    &= \tfrac12 \theta_{1} \otimes \beta_{1},
    &
    \dpbr{\beta_{1},\lambda_{2}}
    &= \tfrac12 \lambda_{2} \otimes \beta_{1},
    &
    \dpbr{\beta_{1},\eta_{1}}
    &= \tfrac12 \beta_{1} \otimes \eta_{1},
    \\
    \dpbr{\beta_{1},\zeta_{2}}
    &= \tfrac12 \beta_{1} \otimes \zeta_{2},
    &
    \dpbr{\beta_{2},\alpha_{2}}
    &= \tfrac12 \beta_{2} \otimes \alpha_{2},
    &
    \dpbr{\beta_{2},\gamma_{1}}
    &= \tfrac12 \gamma_{1} \otimes \beta_{2},
    \\
    \dpbr{\beta_{2},\theta_{2}}
    &= \tfrac12 \beta_{2} \otimes \theta_{2},
    &
    \dpbr{\beta_{2},\lambda_{1}}
    &= \tfrac12 \beta_{2} \otimes \lambda_{1},
    &
    \dpbr{\beta_{2},\eta_{2}}
    &= \tfrac12 \eta_{2} \otimes \beta_{2},
    \\
    \dpbr{\beta_{2},\zeta_{1}}
    &= \tfrac12 \zeta_{1} \otimes \beta_{2},
    &
    \dpbr{\delta_{1},\alpha_{2}}
    &= \tfrac12 \alpha_{2} \otimes \delta_{1},
    &
    \dpbr{\delta_{1},\gamma_{1}}
    &= \tfrac12 \delta_{1} \otimes \gamma_{1},
    \\
    \dpbr{\delta_{1},\epsilon_{1}}
    &= \tfrac12 \epsilon_{1} \otimes \delta_{1},
    &
    \dpbr{\delta_{1},\lambda_{2}}
    &= \tfrac12 \delta_{1} \otimes \lambda_{2},
    &
    \dpbr{\delta_{1},\mu_{1}}
    &= \tfrac12 \delta_{1} \otimes \mu_{1},
    \\
    \dpbr{\delta_{1},\zeta_{2}}
    &= \tfrac12 \zeta_{2} \otimes \delta_{1},
    &
    \dpbr{\delta_{2},\alpha_{1}}
    &= \tfrac12 \delta_{2} \otimes \alpha_{1},
    &
    \dpbr{\delta_{2},\gamma_{2}}
    &= \tfrac12 \gamma_{2} \otimes \delta_{2},
    \\
    \dpbr{\delta_{2},\epsilon_{2}}
    &= \tfrac12 \delta_{2} \otimes \epsilon_{2},
    &
    \dpbr{\delta_{2},\lambda_{1}}
    &= \tfrac12 \lambda_{1} \otimes \delta_{2},
    &
    \dpbr{\delta_{2},\mu_{2}}
    &= \tfrac12 \mu_{2} \otimes \delta_{2},
    \\
    \dpbr{\delta_{2},\zeta_{1}}
    &= \tfrac12 \delta_{2} \otimes \zeta_{1},
    &
    \dpbr{\theta_{1},\alpha_{1}}
    &= \tfrac12 \theta_{1} \otimes \alpha_{1} + \tfrac12 \alpha_{1} \otimes \theta_{1},
    &
    \dpbr{\theta_{1},\delta_{2}}
    &= \tfrac12 \theta_{1} \otimes \delta_{2},
    \\
    \dpbr{\theta_{1},\epsilon_{2}}
    &= \tfrac12 \theta_{1} \otimes \epsilon_{2} - \tfrac12 \epsilon_{2} \otimes \theta_{1},
    &
    \dpbr{\theta_{1},\zeta_{1}}
    &= \tfrac12 \theta_{1} \otimes \zeta_{1},
    &
    \dpbr{\theta_{2},\alpha_{2}}
    &= \tfrac12 \alpha_{2} \otimes \theta_{2} + \tfrac12 \theta_{2} \otimes \alpha_{2},
    \\
    \dpbr{\theta_{2},\delta_{1}}
    &= \tfrac12 \delta_{1} \otimes \theta_{2},
    &
    \dpbr{\theta_{2},\epsilon_{1}}
    &= \tfrac12 \epsilon_{1} \otimes \theta_{2} - \tfrac12 \theta_{2} \otimes \epsilon_{1},
    &
    \dpbr{\theta_{2},\zeta_{2}}
    &= \tfrac12 \zeta_{2} \otimes \theta_{2},
    \\
    \dpbr{\epsilon_{1},\alpha_{2}}
    &= \tfrac12 \alpha_{2} \otimes \epsilon_{1} + \tfrac12 \epsilon_{1} \otimes \alpha_{2},
    &
    \dpbr{\epsilon_{1},\beta_{2}}
    &= \tfrac12 \epsilon_{1} \otimes \beta_{2},
    &
    \dpbr{\epsilon_{1},\lambda_{1}}
    &= \tfrac12 \epsilon_{1} \otimes \lambda_{1},
    \\
    \dpbr{\epsilon_{2},\alpha_{1}}
    &= \tfrac12 \epsilon_{2} \otimes \alpha_{1} + \tfrac12 \alpha_{1} \otimes \epsilon_{2},
    &
    \dpbr{\epsilon_{2},\beta_{1}}
    &= \tfrac12 \beta_{1} \otimes \epsilon_{2},
    &
    \dpbr{\epsilon_{2},\lambda_{2}}
    &= \tfrac12 \lambda_{2} \otimes \epsilon_{2},
    \\
    \dpbr{\lambda_{1},\alpha_{2}}
    &= \tfrac12 \lambda_{1} \otimes \alpha_{2},
    &
    \dpbr{\lambda_{1},\gamma_{2}}
    &= \tfrac12 \gamma_{2} \otimes \lambda_{1},
    &
    \dpbr{\lambda_{1},\theta_{2}}
    &= \tfrac12 \lambda_{1} \otimes \theta_{2},
    \\
    \dpbr{\lambda_{1},\mu_{2}}
    &= \tfrac12 \mu_{2} \otimes \lambda_{1},
    &
    \dpbr{\lambda_{2},\alpha_{1}}
    &= \tfrac12 \alpha_{1} \otimes \lambda_{2},
    &
    \dpbr{\lambda_{2},\gamma_{1}}
    &= \tfrac12 \lambda_{2} \otimes \gamma_{1},
    \\
    \dpbr{\lambda_{2},\theta_{1}}
    &= \tfrac12 \theta_{1} \otimes \lambda_{2},
    &
    \dpbr{\lambda_{2},\mu_{1}}
    &= \tfrac12 \lambda_{2} \otimes \mu_{1},
    &
    \dpbr{\mu_{1},\beta_{2}}
    &= \tfrac12 \beta_{2} \otimes \mu_{1},
    \\
    \dpbr{\mu_{1},\gamma_{1}}
    &= \tfrac12 \gamma_{1} \otimes \mu_{1} + \tfrac12 \mu_{1} \otimes \gamma_{1},
    &
    \dpbr{\mu_{1},\eta_{2}}
    &= \tfrac12 \eta_{2} \otimes \mu_{1} - \tfrac12 \mu_{1} \otimes \eta_{2},
    &
    \dpbr{\mu_{1},\zeta_{1}}
    &= \tfrac12 \zeta_{1} \otimes \mu_{1},
    \\
    \dpbr{\mu_{2},\beta_{1}}
    &= \tfrac12 \mu_{2} \otimes \beta_{1},
    &
    \dpbr{\mu_{2},\gamma_{2}}
    &= \tfrac12 \mu_{2} \otimes \gamma_{2} + \tfrac12 \gamma_{2} \otimes \mu_{2},
    &
    \dpbr{\mu_{2},\eta_{1}}
    &= \tfrac12 \mu_{2} \otimes \eta_{1} - \tfrac12 \eta_{1} \otimes \mu_{2},
    \\
    \dpbr{\mu_{2},\zeta_{2}}
    &= \tfrac12 \mu_{2} \otimes \zeta_{2},
    &
    \dpbr{\eta_{1},\gamma_{2}}
    &= \tfrac12 \gamma_{2} \otimes \eta_{1} + \tfrac12 \eta_{1} \otimes \gamma_{2},
    &
    \dpbr{\eta_{1},\delta_{2}}
    &= \tfrac12 \delta_{2} \otimes \eta_{1},
    \\
    \dpbr{\eta_{1},\lambda_{1}}
    &= \tfrac12 \lambda_{1} \otimes \eta_{1},
    &
    \dpbr{\eta_{2},\gamma_{1}}
    &= \tfrac12 \gamma_{1} \otimes \eta_{2} + \tfrac12 \eta_{2} \otimes \gamma_{1},
    &
    \dpbr{\eta_{2},\delta_{1}}
    &= \tfrac12 \eta_{2} \otimes \delta_{1},
    \\
    \dpbr{\eta_{2},\lambda_{2}}
    &= \tfrac12 \eta_{2} \otimes \lambda_{2},
    &
    \dpbr{\zeta_{1},\alpha_{1}}
    &= \tfrac12 \zeta_{1} \otimes \alpha_{1},
    &
    \dpbr{\zeta_{1},\gamma_{1}}
    &= \tfrac12 \gamma_{1} \otimes \zeta_{1},
    \\
    \dpbr{\zeta_{1},\epsilon_{2}}
    &= \tfrac12 \zeta_{1} \otimes \epsilon_{2},
    &
    \dpbr{\zeta_{1},\eta_{2}}
    &= \tfrac12 \eta_{2} \otimes \zeta_{1},
    &
    \dpbr{\zeta_{2},\alpha_{2}}
    &= \tfrac12 \alpha_{2} \otimes \zeta_{2},
    \\
    \dpbr{\zeta_{2},\gamma_{2}}
    &= \tfrac12 \zeta_{2} \otimes \gamma_{2},
    &
    \dpbr{\zeta_{2},\epsilon_{1}}
    &= \tfrac12 \epsilon_{1} \otimes \zeta_{2},
    &
    \dpbr{\zeta_{2},\eta_{1}}
    &= \tfrac12 \zeta_{2} \otimes \eta_{1}.
\end{align}

\section{Matrix identities}
\begin{lem}
\label{thm:GL2_id}
For any matrices $A$, $B \in \GL_2\br{\CC}$ the given identities hold:
\begin{align}
    \label{eq:trxinx}
    \tr\br{A}
    &= \det\br{A} \, \tr\br{A^{-1}},
    \\[2mm]
    \label{eq:trxy}
    \tr\br{A \, B}
    &= - \det\br{B} \, \tr\br{A \, B^{-1}}
    + \tr\br{A} \, \tr\br{B},
    \\
    \label{eq:trxinvy}
    \Leftrightarrow
    &\quad \tr\br{A \, B^{-1}}
    = - \det\br{B}^{-1} \tr\br{A \, B}
    + \det\br{B}^{-1} \tr\br{A} \, \tr\br{B},
    \\[2mm]
    \label{eq:trxx}
    \tr\br{A^2}
    &= \tr\br{A}^2 
    - 2 \det\br{A}
    .
\end{align}
\end{lem}
\begin{proof}
All the identities are consequences of the Cayley-Hamilton theorem which states for any $\GL_2\br{\CC}$-matrix
\begin{align}
    \label{eq:CHGL2}
    A^2
    - \tr\br{A} \, A
    + \det\br{A} \, \mathbb{I}
    &= 0
    .
\end{align}
\textbullet \,\, The equation \eqref{eq:trxinx} can be obtained from \eqref{eq:CHGL2}, by dividing the latter by $A$ and taking the trace of the result:
\begin{align}
    A
    - \tr\br{A} \, \mathbb{I}
    + \det\br{A} \, A^{-1}
    &= 0
    &&\Rightarrow
    &
    \tr\br{A}
    - \tr\br{\tr\br{A} \, \mathbb{I}}
    + \tr\br{\det\br{A} \, A^{-1}}
    &= 0
    \\[2mm]
    &&&
    \Leftrightarrow
    &
    \tr\br{A}
    - 2 \tr\br{A}
    + \det\br{A} \, \tr\br{A^{-1}}
    &= 0
    \\[2mm]
    &&&
    \Leftrightarrow
    &
    \tr\br{A}
    = \det\br{A} \, \tr\br{A^{-1}}
    .
\end{align}
Here we used the $\CC$-linear property of the trace function: $\tr\br{A + B} = \tr\br{A} + \tr\br{B}$ and $\tr\br{\alpha \, A} = \alpha \, \tr\br{A}$ for any $A$, $B \in \Mat_n\br{\CC}$ and $\alpha \in \CC$. 
\newline
\textbullet \,\,
The identity \eqref{eq:trxy} is a result of taking trace of \eqref{eq:CHGL2} multiplied by $A^{-1} B$:
\begin{align}
    A \, B
    - \tr\br{A} \, B
    + \det\br{A} \br{A^{-1} B}
    &= 0
    &&\Rightarrow
    &
    \tr\br{A\, B}
    = \tr\br{\tr\br{A} \, B}
    - \tr\br{\det\br{A} \, A^{-1} B}
    \\[2mm]
    &&&\Leftrightarrow
    &
    \tr\br{A\, B}
    = \tr\br{A} \, \tr\br{B}
    - \det\br{A} \, \tr\br{A^{-1} B}
    \\[2mm]
    &&&\Leftrightarrow
    &
    \tr\br{B \, A}
    = \tr\br{B} \, \tr\br{A}
    - \det\br{B} \, \tr\br{B^{-1} A}
    ,
\end{align}
where in the last step, we used the change $A \leftrightarrow B$. Note also that $\tr\br{A \, B} = \tr\br{B \, A}$.
\newline
\textbullet \,\, 
Finally, the \eqref{eq:trxx} follows from \eqref{eq:trxy} for $B = A$. 
\end{proof}

For the computation of the four-holed sphere relation we need the standard Fricke--Vogt identity trace identity for three $SL_2(\mathbb C)$-matrices. We record it in the form used below.
\begin{lem}\label{lem:three-generator-fricke}
Let $A,B,C\in \SL_2(\mathbb C)$. Put
\[
  a=\tr \br{A},\qquad b=\tr \br{B},\qquad c=\tr \br{C},
\]
\[
  x=\tr(AB),\qquad y=\tr(BC),\qquad z=\tr(AC),
\]
and
\[
  u=\tr(ABC).
\]
Then
\begin{equation}\label{eq:three-generator-fricke}
\begin{aligned}
0={}&
  u^2-(ay+bz+cx-abc)u \\
&+a^2+b^2+c^2+x^2+y^2+z^2+xyz-abx-bcy-acz-4 .
\end{aligned}
\end{equation}
\end{lem}

\begin{proof}
For $M\in \SL_2(\mathbb C)$, the Cayley--Hamilton identity gives
\[
  M+M^{-1}=\tr(M) \, \mathbb{I}.
\]
Consequently, for $U,V\in \SL_2(\mathbb C)$,
\begin{equation}\label{eq:basic-trace-identity}
  \tr(UV)+\tr(UV^{-1})=\tr(U)\tr(V).
\end{equation}

Set
\[
  u' = \tr(ACB).
\]
A standard application of \eqref{eq:basic-trace-identity} gives
\begin{equation}\label{eq:u-plus-uprime}
  u+u'=ay+bz+cx-abc.
\end{equation}
We now compute $uu'$. Using \eqref{eq:basic-trace-identity} with
$U=ABC$ and $V=ACB$, we get
\begin{align*}
  uu'
  &=\tr(ABCACB)+\tr\bigl(ABC(ACB)^{-1}\bigr) \\
  &=\tr(ABCACB)+\tr(BCB^{-1}C^{-1}).
\end{align*}
The second term is the usual commutator trace:
\begin{equation}\label{eq:commutator-trace}
  \tr(BCB^{-1}C^{-1})=b^2+c^2+y^2-bcy-2.
\end{equation}
For the first term, by cyclicity of trace,
\[
  \tr(ABCACB)=\tr(CACBAB).
\]
Since
\[
  CAC=zC-A^{-1},
\]
we have
\begin{equation}\label{eq:first-term-1}
  \tr(CACBAB)=z\tr(CBAB)-\tr(A^{-1}BAB).
\end{equation}
Now
\[
  \tr(CBAB)=\tr(BCBA).
\]
Using
\[
  BCB=yB-C^{-1},
\]
we get
\begin{align}\label{eq:cbab}
  \tr(CBAB)
  &=\tr(BCBA) \\
  &=y\tr(BA)-\tr(C^{-1}A) \\
  &=xy-(ac-z) \\
  &=xy-ac+z .
\end{align}
Similarly,
\[
  \tr(A^{-1}BAB)=\tr(BABA^{-1}).
\]
Using
\[
  BAB=xB-A^{-1},
\]
we obtain
\begin{align}\label{eq:ainvbab}
  \tr(A^{-1}BAB)
  &=x\tr(BA^{-1})-\tr(A^{-2}) \\
  &=x(ab-x)-(a^2-2) \\
  &=abx-x^2-a^2+2 .
\end{align}
Combining \eqref{eq:first-term-1}, \eqref{eq:cbab}, and
\eqref{eq:ainvbab}, we find
\begin{equation}\label{eq:abcacb}
  \tr(ABCACB)
  =a^2+x^2+z^2+xyz-abx-acz-2.
\end{equation}
Therefore, by \eqref{eq:commutator-trace} and \eqref{eq:abcacb},
\begin{equation}\label{eq:u-uprime}
  uu'
  =a^2+b^2+c^2+x^2+y^2+z^2+xyz-abx-bcy-acz-4.
\end{equation}
The numbers $u$ and $u'$ are the two roots of
\[
  T^2-(u+u')T+uu'=0.
\]
Substituting \eqref{eq:u-plus-uprime} and \eqref{eq:u-uprime}, and then
setting $T=u$, gives \eqref{eq:three-generator-fricke}.
\end{proof}

\section{The \texorpdfstring{$\SL_2$}{SL2} Fricke relation}

Applying the preceding identity to $A_1,A_2,A_3$, with $A_4=(A_1A_2A_3)^{-1}$, gives the usual Fricke relation.
\begin{prop} Let
\[
  A_1,A_2,A_3,A_4\in \SL_2(\mathbb C),
  \qquad
  A_1A_2A_3A_4=\mathbb{I}.
\]
Put
\[
  a_i=\tr(A_i),\qquad i=1,2,3,4,
\]
and
\[
  x_1=\tr(A_1A_2),\qquad
  x_2=\tr(A_2A_3),\qquad
  x_3=\tr(A_1A_3).
\]
Then the seven trace functions satisfy
\begin{equation}\label{eq:sl2-fricke-new-notation}
\begin{aligned}
0={}&
  x_1^2+x_2^2+x_3^2+x_1x_2x_3 \\
&-(a_1a_2+a_3a_4)x_1
 -(a_2a_3+a_1a_4)x_2 \\
&-(a_1a_3+a_2a_4)x_3
 +a_1^2+a_2^2+a_3^2+a_4^2 \\
&+a_1a_2a_3a_4-4 .
\end{aligned}
\end{equation}
Moreover, this is the unique polynomial relation among these seven trace
functions. Equivalently,
\[
  \mathbb C[\mathcal X_{\SL_2}(\Sigma_{0,4})]
  \cong
  \mathbb C[a_1,a_2,a_3,a_4,x_1,x_2,x_3]/
  (F_{\SL_2}),
\]
where $F_{\SL_2}$ denotes the left-hand side of
\eqref{eq:sl2-fricke-new-notation}.
\end{prop}

\begin{proof}
Apply Lemma \ref{lem:three-generator-fricke} to
\[
  A=A_1,
  \qquad
  B=A_2,
  \qquad
  C=A_3.
\]
Since
\[
  A_4=(A_1A_2A_3)^{-1}
\]
and $A_1A_2A_3\in \SL_2(\mathbb C)$, we have
\[
  \tr(A_1A_2A_3)=\tr(A_4)=a_4.
\]
Thus, in Lemma \ref{lem:three-generator-fricke}, one has
\[
  a=a_1,
  \qquad
  b=a_2,
  \qquad
  c=a_3,
  \qquad
  u=a_4.
\]
Substituting these into \eqref{eq:three-generator-fricke} gives exactly
\eqref{eq:sl2-fricke-new-notation}.

The final assertion is the classical Fricke--Klein--Vogt trace theorem for
$\SL_2$: for the free group~$F_3~=~\langle A_1,A_2,A_3\rangle$, the trace
algebra is generated by
\[
  \tr(A_1),\quad \tr(A_2),\quad \tr(A_3),\quad
  \tr(A_1A_2),\quad \tr(A_2A_3),\quad \tr(A_1A_3),\quad
  \tr(A_1A_2A_3),
\]
with the single relation \eqref{eq:three-generator-fricke}. Since
\[
  \tr(A_1A_2A_3)=\tr(A_4),
\]
this gives the stated presentation of the coordinate ring.
\end{proof}
    
    \bibliographystyle{alpha}
    \bibliography{bib}
\end{document}